\documentclass[DIV=13,11pt,a4paper,abstract=true,date=false]{scrartcl}

\usepackage{amsmath,amssymb,amsfonts,amsthm,mathtools}
\usepackage{url}
\usepackage{todonotes}
\usepackage{algorithm}
\usepackage{algpseudocode}
\usepackage{subcaption}
\usepackage{wasysym}
\usepackage{csquotes}

\usepackage
[
	backend=bibtex,
	language=british,
	style=numeric,
	citestyle=numeric-comp,
	sorting=none,
    sortcites=true,
	sortlocale=en-GB,
    giveninits=true,
    maxnames=3,
    autocite=superscript,
]{biblatex}
\DeclareCiteCommand{\supercite}[\mkbibsuperscript]
  {\usebibmacro{cite:init}%
   
   \bibopenbracket}
  {\usebibmacro{citeindex}%
   \usebibmacro{cite:comp}}
  {}
  {\usebibmacro{cite:dump}\bibclosebracket}

\newcommand{\R}{\ensuremath{\mathbb{R}}} 

\newcommand{\dv}{\ensuremath{{\mathrm d}v}} 
\newcommand{\ds}{\ensuremath{{\mathrm d}s}} 

\newcommand{\ddt}{\ensuremath{\tfrac{{\mathrm d}}{{\mathrm d}t}}}

\newcommand{\xx}{\boldsymbol{x}}
\newcommand{\kk}{\boldsymbol{k}}
\newcommand{\vv}{\boldsymbol{v}}
\newcommand{\uu}{\boldsymbol{u}}

\newcommand{\EE}{\boldsymbol{E}}
\newcommand{\BB}{\boldsymbol{B}}
\newcommand{\jj}{\boldsymbol{j}}
\newcommand{\FF}{\boldsymbol{F}}

\newcommand{\jcalh}{\hat{\mathcal{J}}_h}

\newcommand{\Ekin}{\mathcal{E}_{\text{kin}}}
\newcommand{\muref}{\mu_{\mathrm{ref}}}

\newcommand{\Ham}{\ensuremath{\mathcal{H}}} 

\newcommand{\HamE}{\ensuremath{\mathcal{H}_{\EE}}} 
\newcommand{\HamB}{\ensuremath{\mathcal{H}_{\BB}}} 
\newcommand{\Hamf}{\ensuremath{\mathcal{H}_{f}}} 

\newcommand{\dxx}{\ensuremath{{\mathrm d}\xx}} 
\newcommand{\dvv}{\ensuremath{{\mathrm d}\vv}} 

\newcommand{\vmin}{v_{\min}}
\newcommand{\vmax}{v_{\max}}
\newcommand{\vth}{v_{\text{th}}}

\newtheorem{theorem}{Theorem}[section]
\newtheorem{lemma}[theorem]{Lemma}

\newtheorem{remark}[theorem]{Remark}

\begin{document}

\title{}

\title{Memory-efficient while accurate simulation of the Vlasov--Maxwell--BGK 
system}

\author{Rostislav-Paul~Wilhelm\thanks{Centre for mathematical Plasma Astrophysics, KU Leuven, Belgium} 
\and
Georgii Oblapenko\thanks{Chair of Applied and Computational Mathematics, RWTH Aachen University}
\and
Fabio Bacchini\thanks{Centre for mathematical Plasma Astrophysics, KU Leuven, Belgium}\thanks{Royal Belgian Institute for Space Aeronomy, Brussels, Belgium
}
}

\maketitle

\begin{abstract}
From the design of electric propulsion systems to the study of astrophysical phenomena, many applications require a kinetic description of gas and plasma dynamics beyond the limits of classical fluid models. 
In this work, we extend the Numerical Flow Iteration (NuFI) method to collisional rarefied gas and plasma flows modelled by the 
Bhatnagar--Gross--Krook (BGK) collision operator. The method retains the 
memory-efficient character of the collisionless formulation by storing only the 
time evolution of the electromagnetic fields and macroscopic moments, while
reconstructing the distribution function on demand through integration along 
characteristics. Second-order temporal consistency is achieved through an
exponential integration of the collision term with a trapezoidal approximation 
of the collision-frequency integral. The extension to the electromagnetic case
is realised by coupling the collision discretisation with a Hamiltonian
splitting of the Vlasov--Maxwell system. The properties of the proposed 
method are shown in theory and validated through a number of numerical 
benchmark cases. Comparisons with analytical solutions and a discrete velocity 
method demonstrate the accuracy of the proposed approach and its ability to 
employ substantially larger time steps exceeding the collisional time-scales.
\end{abstract}

\vspace{2pc}

\section{Introduction}
Rarefied gas and plasma flows arise in a variety of scientific and engineering applications, including astrophysical phenomena, micro- and nano-electro-mechanical systems (MEMS/NEMS), semiconductor manufacturing, and space propulsion~\autocite{capitelli2012fundamental, lieberman2005, intro_plasma_physics_chen}.
In rarefied flows, where the mean free path of the particles is comparable to the characteristic length scales, the assumptions of continuum mechanics no longer apply, which precludes the use of classical Navier--Stokes or magnetohydrodynamics equations~\autocite{ferziger1972mathematical}. Instead one has to model such flows on the basis of the Boltzmann equation, which describes the evolution of the probability density function due to particle advection, particle--particle and particle--surface collisions, and the action of external and self-induced forces.
A number of numerical methods have been developed to solve the Boltzmann equation~\autocite{dimarco2014numerical}, differing in terms of the assumptions and approximations made, the computational cost, and their accuracy in various regimes.

In collisionless flows, which are particularly interesting for plasmas e.g. in 
astrophysical settings, the major complication arises from resolving the 
non-linearity introduced through the coupling to the self-induced 
electromagnetic fields. In practice, simulations are often performed using the 
Particle-In-Cell (PIC) method~\autocite{myers_4th-order_2016, WILHELM2023111720, Kraus_Kormann_Morrison_Sonnendrücker_2017, pic_on_gpu, piclas, DEROUILLAT2018351, PARODI2025102244, MARKIDIS20101509, bacchini_relsim}, which approximates the distribution 
function through a collection of marker particles which carry function values 
(or weights) of the initial distribution function and move along the flow, 
while the electromagnetic fields are computed on a spatial grid after 
depositing the charge and current densities. The advantage of PIC is that 
particles automatically adapt to the flow and therefore can resolve strongly 
inhomogeneous flows with a moderate number of particles per cell, however, due
to their statistical nature they suffer from strong noise, which in turn makes
resolving fine scale structures prohibitively expensive.
When the structure of the distribution is important or the noise level of PIC 
is too high, an often employed state-of-the-art alternative are Semi-Lagrangian 
(SL) methods~\autocite{cheng_integration_1976, review_num_kin_filbet, kormann_massively_parallel, vlasiator_1, CROUSEILLES20101927, ROSSMANITH20116203, muphy_I, sl_456d_einkemmmer_moriggl}. SL discretize the 
distribution function on a grid, which eliminates noise, but introduce 
numerical diffusion as well as computational scalability issues when one is 
interested in strongly heterogeneous flows.
More recently a new class of high-accuracy, while memory-efficient solvers has 
emerged based upon the discretization of the underlying flow map: the 
iterative-in-time Numerical Flow Iteration (NuFI)~\autocite{kirchhart2023numerical, Wilhelm_2025, 
wilhelm2026extendingnumericalflowiteration, Wilhelm2025NuFILR} and the characteristic mapping 
method (CMM)~\autocite{Krah2023905, krah2026hybridsemilagrangianflowmapping, CamposPinto2026NeuralCMM, Krah2026NeuralCMM}. 
On the one hand, NuFI employs the fact that the characteristics of the 
nonlinear system are fully described through the evolution of the 
electromagnetic field, which offers a natural structure-preserving dimension 
reduction introducing a shift from storing the distribution or map to just 
storing the evolution of lower dimensional fields while reconstructing the 
distribution on demand. CMM, on the other hand, employs the semi-group property 
of the characteristic flow to only store and then compose characteristic 
submaps, which are simpler than the full flow map.

Examples of rarefied gas flows requiring a kinetic description include
hypersonic flows at high altitudes in the Earth's atmosphere, e.g. during
spacecraft re-entry,~\autocite{Boyd_2015,Schouler2020,Titarev2018}
and gas flows encountered in low-pressure semiconductor manufacturing
processes.~\autocite{HE2026110219,Ikegawa2002,Kobayashi2001}
Collisional effects in plasmas can also be relevant in specific
astrophysical settings, such as the solar corona and the young solar 
wind,~\autocite{Marsch2006,Verscharen2019} the intracluster 
medium,~\autocite{ZuHone2016} and stellar flares.~\autocite{Jeffrey2019}
When modelling collisions, additional complexity arises from the
computationally expensive evaluation of the Boltzmann collision 
integral,~\autocite{dimarco2014numerical} which has motivated the development of a 
number of approximations to reduce the computational cost. The most well-known 
is the Bhatnagar--Gross--Krook (BGK) model~\autocite{bhatnagar1954model}, which 
replaces the collision operator with a simple relaxation term.
However, it leads to an incorrect value of the Prandtl number, and as such, extensions of the model have been proposed, such as the ellipsoidal--statistical (ES-BGK)~\autocite{holway1966new} and Shakhov~\autocite{shakhov1968approximate}, that can reproduce the physics of rarefied flows more accurately~\autocite{mieussens2004numerical,pfeiffer2018particle}. Its simple structure makes it amenable to implicit integration schemes~\autocite{mieussens2000discrete,xu2010unified}, and it serves as the basis of some modern highly efficient methods for rarefied gas dynamics, such as the unified gas-kinetic scheme~\autocite{xu2010unified}.
Recent development in the area of model collision operators can be grouped according to the various directions of research. One is the extension of BGK-type models to multi-species flows, flows with internal energies, and chemically reacting flows~\autocite{haack2017conservative, pirner2018bgk, bisi2018bgk, bisi2020bgk, haack2021consistent, mathiaud2022bgk, pfeiffer2026shakhov}. The other direction is the incorporation of BGK-type models in non-Eulerian schemes. This includes models based on the Direct Simulation Monte Carlo (DSMC)~\autocite{bird1994molecular} method that replace pair-wise particle collisions with stochastic re-sampling of velocities~\autocite{pfeiffer2018particle, fei2021hybrid, pfeiffer2021multi, pfeiffer2022exponential, pfeiffer2025crank}, and semi-Lagrangian BGK models~\autocite{russo2009semilagrangian, groppi2014high, boscarino2019high, willems2026semi, yin2026characteristic}. An advantage of the latter is the absence of typical CFL constraints encountered when using Eulerian methods and their deterministic nature, meaning the results are noise-free, which is not the case for particle-based approaches.
This is especially relevant for simulations of collisional plasmas, as the stochastic noise of collisions involving charged particles leads to propagation of electromagnetic waves, which are absorbed
in the plasma and cause changes in energy~\autocite{alves2021numerical}; we refer the reader to~\autocite{turner2006kinetic,alves2021numerical,angus2022numerical,acciarri2024should} for more discussions on this topic.

In the present work, we extend NuFI to collisional gas and plasma flows by adding a collisional term modelled via the BGK equation. We verify the method by simulating several reference test cases and comparing to other numerical methods, and study the role of the numerical quadrature used in time-integrating the collisional term along the flow characteristics on the accuracy of the solution.
\section{Boltzmann equation}
\label{sec:collions_theory}

The dynamics of a gas, including plasmas, can be described by the 
Boltzmann equation
\begin{equation}
\partial_t f + \vv \cdot \partial_{\xx} f + \FF \partial_{\vv} f = Q(f,f).
\end{equation}

Here $\FF$ describes the forces acting on the gas. In the case of neutral gases
this could be an external force $\FF = \FF_{ext}$ or for plasmas this is the 
Lorentz force $\tfrac{q}{m}\left( \EE + \vv \times \BB\right)$ due to the
(self-induced) electro-magnetic fields, where $q$ is the charge and $m$ the 
mass of the gas species.
By $Q$ we denote a collision operator, which commonly is written as a 
momentum-space integral with a gas- or plasma-specific cross-section term. 
Solving the involved integral is often too expensive to be computationally 
feasible and thus is usually further simplified. As discussed in the 
introduction, a very common such simplification is the BGK 
model~\autocite{bhatnagar1954model}, where 
instead of modeling all local particle-particle interactions via the Boltzmann
integral, one assumes a relaxation rate towards equilibrium that is independent of the properties of the individual particles (but may still depend on the properties of the full particle ensemble). In its simplest
form it can be written as 
\begin{equation}
\label{eqn:const_bgk}
Q(f,f) \approx Q_{BGK} = \nu \left( M(f) - f\right),
\end{equation}
where we the desired equilibrium is a Maxwellian distribution
\begin{equation}
\label{eqn:maxwellian_1}
M(f)(t,\xx,\vv) =\frac{\rho(t,\xx)}{(2\pi T(t,\xx))^{d_v/2}}
 \exp\left(-\frac{|\vv-\uu(t,\xx)|^2}{2T(t,\xx)}\right)
\end{equation}
depending on the density $\rho$, bulk velocity $\uu$ and temperature $T$ 
of the actual distribution function $f$ defined as
\begin{align}
\label{eqn:density}
\rho(t,\xx) &= \int_{\R^d} f(t,\xx,\vv) \dvv, \\
\label{eqn:bulk_velocity}
\uu(t,\xx) &= \frac{1}{\rho(t,\xx)} \int_{\R^d} \vv f(t,\xx,\vv) \dvv, \\
\label{eqn:temperature}
T(t,\xx) &= \frac{2\Ekin(t,\xx)}{\rho(t,\xx)} 
- \frac{\vert \uu(t,\xx) \vert^2}{d},
\end{align}
where 
\begin{equation}
\label{eqn:ekin}
\Ekin(t,x) = \int_{\R^d} \vv^2 f(t,\xx,\vv) \dvv
\end{equation}
is the kinetic energy density.
The $\nu$ in equation \eqref{eqn:const_bgk} is the \emph{collision frequency}
and for the simplest BGK model can be assumed to be constant. 

While as first approximation for a relaxation process assuming the collision 
frequency to be constant can be sufficient, this is in general not true. A more 
refined model is to assume a local density and temperature dependency for the 
collision frequency in the form of 
\begin{equation}
\label{eqn:variable_collision_frequency}
\nu(t,\xx)=\frac{\rho(t,x)T(t,x)^{1-\omega}}{\muref}.
\end{equation}
Here their constant reference viscosity 
$\muref$ and the viscosity exponent $\omega$ are gas-specific model constants that can be derived from experimental measurements. 
This approximation is based on the collision rate expression obtained by assuming that intermolecular potential is modelled by the variable hard sphere (VHS) 
viscosity law.~\autocite{bird1994molecular} 

As in the present work we want to showcase how NuFI can be extended towards 
collisional dynamics, we will focus on the above definition, but we want to 
remark that there are a plethora of related BGK models which fix some 
shortcomings of the presently discussed operator. In particular, let us remark 
that the VHS approximation is likely not the appropriate model for collisional 
plasmas as it ignores core properties such as the velocity dependency of 
Coulomb collisions.~\autocite{Haack2021} 
\section{The characteristic flow map and the Numerical Flow Iteration}

In this section we briefly recapitulate the notions of the characteristic flow
map and how it can be discretized in the collisionless regime via the 
iterative-in-time NuFI.

\subsection{General solution of linear transport equations}

First we recapitulate how solutions to general transport partial differential 
equations (PDEs) look like. Consider a linear hyperbolic equation of first 
order in conservative form
\begin{equation}
\label{eqn:general_linear_transport}
\partial_t u + \nabla_x \left( a u\right) + a_0 u = g,
\end{equation}
for a function $u:[0,T) \times  \R^n \rightarrow \R$ and $t > 0$. Here we have 
$u(0,x) = u_0(x)$ as initial data and, furthermore, we have a velocity field
$a: [0,T) \times \R^n \rightarrow \R^n$, $a_0:[0,T) \times \R^n \rightarrow \R$ 
and a right-hand side $g: [0,T) \times \R^n \rightarrow \R$. 
From classical theory, see e.g. Raviart's 
analysis~\autocite{raviart_analysis_1985} and references therein, 
we know that for sufficiently smooth initial data as well as velocity field and 
right hand side a unique, classical solution exists. In fact, Raviart even 
gives an explicit solution formula for the classical solution to equation 
\eqref{eqn:general_linear_transport}
\begin{equation}
\label{eqn:general_solution_transport}
\begin{aligned}
u(t,x) &= u_0(\Phi_0^t(x)) J_0^t(x) \exp\left( -\int_0^t a_0\left(s, \Phi_s^t\left(x \right) \right) \ds\right)  \\
&+ \int_0^t g\left(s,\Phi_s^t\left(x\right)\right) J_s^t(x)
\exp \left( - \int_s^t a_0\left( \sigma,\Phi_\sigma^t\left( x\right) \right) \text{d}\sigma \right) \ds.
\end{aligned}
\end{equation}

The idea is based upon the concept of characteristics $\Phi$: The forward 
characteristics, the forward flow of equation 
\eqref{eqn:general_linear_transport}, are defined as the solution of the 
following ordinary differential equation (ODE)
\begin{equation}
\label{eqn:forward_char}
\begin{aligned}
\ddt \Phi^s_t(x) &= a(t,x), &t > s \\
\Phi_s^s(x) &= x, &t = s.
\end{aligned}
\end{equation}
In formula \eqref{eqn:general_solution_transport} we are using the backward 
characteristics, the backward flow of equation 
\eqref{eqn:general_linear_transport}, which are the inverse of the forward 
characteristics and hence we have the identity 
\begin{equation}
\label{eqn:identity_char_forward_backward}
\Phi_s^t \circ \Phi_t^s(x) = \Phi_t^s \circ \Phi_s^t(x) = x.
\end{equation}
Note that the backward flow is computed by reversing the sign of the velocity 
field in the ODE \eqref{eqn:forward_char}.

The term $J_s^t$ in \eqref{eqn:general_solution_transport} is the Jacobian 
determinant of the flow, which gives us a measure of how much volumes are 
deformed under the flow of the PDE \eqref{eqn:general_linear_transport}. It is 
defined via
\begin{equation}
\label{eqn:eqn:jacobian_determinant_def}
J_t^s(x) = \det \left( \partial_{x_j} \left( \Phi_t^s \left( x \right) 
\right)_i \right)
\end{equation}
or, more practically, it can be computed via the formula
\begin{equation}
\label{eqn:jacobian_determinant_comp}
\log\left(J_t^s(x)\right) =  \int_s^t \nabla_x \cdot a\left(\sigma,\Phi_t^s\left(x\right)\right) \text{d}\sigma.
\end{equation}

In Raviart's original work formula \eqref{eqn:general_solution_transport}
is used to show how one can construct a particle approximation to the solution
of \eqref{eqn:general_linear_transport}. This and related constructions are in 
literature often also referred to as Smoothed Particle Hydrodynamics (SPH) or 
vortex methods~\autocite{kirchhart_particle_2019}, albeit in the present work
we want to directly employ formula \eqref{eqn:general_solution_transport} for
our numerical scheme.

\subsection{The Numerical Flow Iteration in the collisionless limit}
\label{sec:nufi_vlasov_maxwell_collisionless}

In many applications, plasmas in the kinetic regime can be either assumed to be 
collisionless or at most weakly collisional, which is why it is also 
interesting to develop numerical schemes targeted to the collisionless limit. 
Before we move on to describe how we can handle collisions with the NuFI, we will first recapitulate how we can solve the 
collisionless Vlasov system, which later then can be combined with the 
treatment of collisions allowing us to also simulate collisional plasma regimes 
or collisional gases.

Recall that in the non-relativistic, collisionless limit the dynamics of plasma
are described through the Vlasov equation
\begin{equation}
\label{eqn:Vlasov-Maxwell}
\partial_t f_\alpha + \vv \cdot \nabla_{\xx} f_\alpha 
+ \frac{q_\alpha}{m_\alpha} \left( \EE + \vv \times \BB \right) \cdot \nabla_{\vv} f_\alpha = 0,
\end{equation}
where $f_\alpha:\R^d \times \R^d \rightarrow [0,\infty)$ denotes the 
distribution function of the species $\alpha$, while $q_\alpha$ and $m_\alpha$
are its respective charge and mass. The force term 
$\tfrac{q_\alpha}{m_\alpha} \left( \EE + \vv \times \BB \right)$ is the Lorentz 
force consisting of the self-induced electro-magnetic fields as well as 
possibly external fields imposed upon the plasma. In the following we will 
ignore external forces for brevity of presentation as including them does not 
change the algorithm. For the self-induced fields we solve via the Maxwell 
system of equations
\begin{gather}
\label{eqn:Faraday_law}
\nabla \times \EE + \partial_t \BB = 0, \\
\label{eqn:Amperes_circuit_law}
\nabla \times \BB - \partial_t \EE = \jj, \\
\label{eqn:Gauss_law}
\nabla \cdot \EE =  \rho, \\
\label{eqn:Gauss_law_magnetism}
\nabla \cdot \BB = 0,
\end{gather}
where the charge density $\rho$ and charge current $\jj$ appearing as source 
terms on the right-hand side are self-consistently computed as integrals of the
distribution functions
\begin{gather}
\label{eqn:rho}
\rho(t,\xx) = \sum_{\alpha} \rho_\alpha(t,\xx) 
= \sum_{\alpha} \int_{\R^d} f_\alpha(t,\xx,\vv) \dvv, \\
\label{eqn:j}
\jj(t,\xx) = \sum_{\alpha} \jj_\alpha(t,\xx) 
= \sum_{\alpha} \int_{\R^d} \vv f_\alpha(t,\xx,\vv) \dvv.
\end{gather}
Together the equations \eqref{eqn:Vlasov-Maxwell}--
\eqref{eqn:Gauss_law_magnetism} form the Vlasov--Maxwell system of equations.
In the following for the sake of readability, if not stated otherwise, we will 
drop the $\alpha$ in the notation and assume $\tfrac{q_\alpha}{m_\alpha} = -1$,
which is valid if one is only modeling the electrons while assuming all ion species to 
be stationary.

The basic idea of NuFI is already based upon formula 
\eqref{eqn:general_solution_transport}. Under sufficiently smooth initial 
conditions a unique, smooth classical solution to the Vlasov--Maxwell system 
exists~\autocite{pfaffelmoser_global_1992, BORRIN2025190}. The Vlasov equation
\eqref{eqn:Vlasov-Maxwell} itself is a linear transport equation of the form
\eqref{eqn:general_linear_transport} as can be seen by setting $a_0=0$, $g=0$ 
as well as $a = \left( \vv, \EE + \vv \times \BB \right)$. Therefore the 
solution in this case can be written as
\begin{equation}
\label{eqn:collisional_Vlasov_char_sol}
f(t,\xx,\vv) = f_0(\Phi_0^t(\xx,\vv)),
\end{equation}
where $\Phi_0^t$ is the solution of
\begin{equation}
\label{eqn:char_ode_vlasov}
\begin{aligned}
\ddt (\Phi_0^t(\xx,\vv))_{\xx} &= - \vv, \\
\ddt (\Phi_0^t(\xx,\vv))_{\vv} &= \EE + \vv \times \BB.
\end{aligned}
\end{equation}

The same idea that distribution functions do not change along the 
characteristics is already employed to construct other Vlasov solvers such as 
PIC schemes, where the characteristics coincide with the 
particle trajectories, or for Semi-Lagrangian methods, where one would 
approximate the characteristic for one time-step and then use the fact that the 
value of the distribution did not change to update values via interpolation.
The core idea of NuFI differs from this as one traces the characteristics for 
more than one time-step and instead goes all the way to the initial data 
$f_0$. For the Vlasov equation this is possible in an efficient manner due to the 
\emph{split structure} of the characteristic ODE which can be exploited using
\emph{operator splitting schemes}~\autocite{macnamara2017operator}:
Assuming for a moment that the history of the electro-magnetic fields is stored
until $t > 0$, then we can solve equation \eqref{eqn:char_ode_vlasov} and 
therefore evaluate $f$ via \eqref{eqn:collisional_Vlasov_char_sol}, which shows 
that dynamics are fully encoded in the time-evolution of the electro-magnetic 
fields.
In practice the Vlasov--Maxwell system is of course non-linear and therefore
when going from $t_{n-1}$ to $t_n$ we have to compute the right-hand side of 
the Maxwell equations for and then solve the Maxwell system to obtain the 
fields for at time $t=t_n$. This can be done efficiently and without the need 
of a non-linear iteration via a careful choice of the order of operations in 
the operator splitting.

To construct the operator splitting we use that the Vlasov--Maxwell system is 
also a Hamiltonian system with the Hamiltonian 
being~\autocite{MARSDEN1982394,MORRISON1980383,CROUSEILLES2015224}
\begin{equation}
\label{eqn:Hamiltonian_Vlasov_Maxwell}
\begin{aligned}
\Ham_{VM} 
= \underbrace{\vphantom{\sum_{\alpha}}\tfrac{1}{2} \int_{\R^d} \EE^2 \dxx}_{\displaystyle \eqqcolon \HamE} 
+ \underbrace{\vphantom{\sum_{\alpha}}\tfrac{1}{2} \int_{\R^d} \BB^2 \dxx}_{\displaystyle \eqqcolon \HamB} 
+ \underbrace{\tfrac{1}{2} \sum_{\alpha} \int_{\R^d\times \R^d} f^\alpha 
\dxx\dvv}_{\displaystyle \eqqcolon \Hamf}.
\end{aligned}
\end{equation}
Again for brevity, we presently only state the NuFI variant for the 
Vlasov--Maxwell system with periodic boundary conditions and with first order 
in time operator splitting. The reader interested in further details on both 
implementation, including extensions to higher order in phase-space and time, 
as well as the detailed theory is referred to our previous publications on the 
electro-static~\autocite{kirchhart2023numerical} and electro-magnetic 
cases~\autocite{wilhelm2026extendingnumericalflowiteration},
as well as the references therein.

If the field history for $t = 0,t_1,...,t_n$ is known, we have for the 
fields at time $t = t_{n+1}$ 
\begin{align}
\hat{\BB}(t_{n+1},\kk) &= \hat{\BB}_0(\kk) - \Delta t \kk 
\times (\hat{\EE}_0(\kk) - \jcalh + \Delta t \kk \times \hat{\BB}_0(\kk)), \label{eqn:B_final_NuFI_Ham_Lie} \\ 
\hat{\EE}(t_{n+1},\kk) &= \hat{\EE}_0(\kk) - \jcalh + \Delta t \kk \times 
\hat{\BB}_0(\kk), \label{eqn:E_final_NuFI_Ham_Lie}
\end{align}
and for $f(t_{n+1})$ we have
\begin{equation}
\label{eqn:f_final_NuFI_Ham_Lie}
\begin{aligned}
f(t_{n+1},\xx,\vv) = f(t_n,\xx - \Delta t ( \exp(- \Delta t \tfrac{q_\alpha}{m_\alpha} J_{\BB(t_n,\xx)}) ( \vv + \Delta t \EE(t_{n+1},\xx) ),  \\
\exp(+ \Delta t J_{\BB(t_n,\xx)}) ( \vv + \Delta t \EE(t_{n+1},\xx))).
\end{aligned}
\end{equation}

Note that formula \eqref{eqn:f_final_NuFI_Ham_Lie} is iteratively applied until 
we reach $f_0$ which in turn is known. Here $J_{\BB}$ is the rotational matrix 
and the $\jcalh$ in formulas \eqref{eqn:B_final_NuFI_Ham_Lie} and 
\eqref{eqn:E_final_NuFI_Ham_Lie} is an approximation to the integrated current 
density
\begin{equation}
\label{eqn:definition_j_hat}
\jcalh(\kk) \coloneqq 
\sum_{i_u=1}^{N_u} \sum_{i_v=1}^{N_v} \sum_{i_w=1}^{N_w}
\begin{cases}
\vv^{h}_{i_u,i_v,i_w} \hat{f}(t_n,\vv^{h}_{i_u,i_v,i_w})  \frac{\left( \exp(-i \vv^{h}_{i_u,i_v,i_w} \cdot \kk \Delta t) - 1 \right)}{-i \vv^{h}_{i_u,i_v,i_w} \cdot \kk} &, \vert \vv^{h}_{i_u,i_v,i_w} \vert > \epsilon \\
\Delta t \vv^{h}_{i_u,i_v,i_w} \hat{f}(t_n,\vv^{h}_{i_u,i_v,i_w}) &, \vert \vv^{h}_{i_u,i_v,i_w} \vert \le \epsilon
\end{cases} 
\end{equation}
where 
\begin{equation}
\label{eqn:definition_velocity_dof}
\vv^{h}_{i_u,i_v,i_w} = \begin{pmatrix}
\vmin^{1} + (i_u + \tfrac{1}{2}) \Delta u \\
\vmin^{2} + (i_v + \tfrac{1}{2}) \Delta v \\
\vmin^{3} + (i_w + \tfrac{1}{2}) \Delta w 
\end{pmatrix}.
\end{equation}

We chose $\vmin^{i}$ and $\vmax^{i}$ as the cut-off in 
velocity boundaries as well as $N_u, N_v$ and $N_w$ as number of quadrature 
points in velocity space. The tolerance parameter $0 < \epsilon \ll 1$ is 
introduced for numerical stability of the formula. Note that the velocity space
discretization is done via a mid-point quadrature rule.

Directly using the characteristics without intermediate discretization of 
the distribution function gives, firstly, strong, continuous conservation 
properties; secondly, a high phase-space accuracy, i.\,e., allows us to resolve 
phase-space structures to a much higher fidelity than other numerical solvers 
could achieve using the same discretization parameters; and, thirdly, reduces 
the memory complexity as one now only stores the time-history of lower 
dimensional fields as opposed to the high dimensional distribution function.
However, the numerous advantages come at cost of an increased computational 
complexity: The computational complexity of one time-step of NuFI from 
$t_{n-1}$ to $t_n$ is $\mathcal{O}(n)$ and therefore the total computational 
complexity of using NuFI to advance for $n$ time steps in total is 
$\mathcal{O}(n^2)$.~\autocite{kirchhart2023numerical, wilhelm2026extendingnumericalflowiteration}

\begin{remark}
\label{remark:restart_nufi}
The computational complexity can be reduced to linear in time again via 
\emph{restarting} the simulation periodically in time either through storing
snapshots of the distribution function or the sub-flowmaps. Through careful 
implementation of the restart process it is possible to retain many of the
favorable properties of the pure NuFI approach.~\autocite{wilhelm2026extendingnumericalflowiteration,
wilhelm2025restartingnumericalflowiteration, 
krah2026hybridsemilagrangianflowmapping}
\end{remark}

\section{NuFI for BGK collisions in the force-free case}
\label{sec:nufi_bgk_force_free}

First we want to look at the force free case, i.\,e., neglecting possible 
external or electro-magnetic forces. Consider the force-free BGK equation in normalized units,
\begin{equation}
\label{eqn:bgk-equation-force-free}
 \partial_t f+v\cdot\nabla_x f+\nu(t,x)f=\nu(t,x)M(t,x,v).
\end{equation}

We briefly recall the definitions \eqref{eqn:variable_collision_frequency} for the VHS 
\begin{equation}
\label{eqn:vhs_2}
\nu(t,\xx,\vv) = \frac{\rho(t,\xx)T(t,\xx)^{1-\omega}}{\muref}
\end{equation}
and the Maxwellian
\begin{equation}
\label{eqn:maxwellian_2}
M(t,\xx,\vv) = M(f)(t,\xx,\vv) =\frac{\rho(t,\xx)}{(2\pi T(t,\xx))^{d_v/2}}
 \exp\left(-\frac{|\vv-\uu(t,\xx)|^2}{2T(t,\xx)}\right).
\end{equation}
In the following, for simplicity we will drop the $f$-dependency in our 
notation. 

For now we assume periodic boundary conditions in space to simplify the formula 
for our characteristics. The extension to non-periodic boundaries will be 
discussed at a later point. Hence as the backward characteristic does not cross 
a boundary it has the form 
\begin{equation}
\label{eqn:force_free_characteristic}
\Phi_0^t(\xx,\vv) = (\xx-(t-s)\vv,\vv).
\end{equation}
From equation \eqref{eqn:general_solution_transport} it follows that the exact 
integral representation along characteristics is
\begin{equation}
\label{eq:exact_formula_force_free}
\begin{aligned}
 f(t,\xx,\vv)={}&f_0(\xx-t\vv,\vv)
 \exp\left(-\int_0^t \nu(s,\xx-(t-s)\vv)\ds\right)\\
 &+\int_0^t \nu(s,\xx-(t-s)\vv)M(s,\xx-(t-s)\vv,\vv)\\
 &\qquad \exp\left(-\int_s^t \nu(\sigma,\xx-(t-\sigma)\vv)\,\text{d}\sigma\right)\ds.
\end{aligned}
\end{equation}
Since both $\nu$ and $M$ are determined by $\rho,u,T$, one only needs to store 
the time evolution of these macroscopic quantities rather than that of $f$.

\subsection{Fully trapezoidal discretization}
\label{sec:fully_trapezoidal}

Since even the BGK equation is non-linear, we do not know the moments a priori 
and therefore have to discretize in time. Assume $\Delta t > 0$ and denote 
$t_i = i \Delta t$. Assume that we have already computed and stored
$\rho(t_i)$, $\uu(t_i)$ and $T(t_i)$ for $i \le n-1$, where $n > 0$, and the 
moments have been computed from $f_0$ at $t_0 = 0$. A straight forward way to 
discretize is to employ a trapezoidal rule to the involved time integrals in 
equation \eqref{eq:exact_formula_force_free}
\begin{equation}
\label{eqn:fully_trapezoidal_discretizaion}
\begin{aligned}
 f^n(\xx,\vv) &= f_0(\xx_0,\vv)
 \exp\left(-\tfrac{\Delta t}{2}\nu(0,\xx_0)
 -\Delta t\sum_{j=1}^{n-1}\nu(t_j,\xx_j)
 -\tfrac{\Delta t}{2}\nu(t_n,\xx)\right)\\
 &+\tfrac{\Delta t}{2}\nu(0,\xx_0)M(0,\xx_0,\vv) 
 \cdot\exp\left(-\tfrac{\Delta t}{2}\nu(0,\xx_0) 
 - \Delta t\sum_{j=1}^{n-1}\nu(t_j,\xx_j)
 -\tfrac{\Delta t}{2}\nu(t_n,\xx)\right) \\
 &+\Delta t\sum_{i=1}^{n-1}\nu(t_i,\xx_i)M(t_i,\xx_i,\vv) 
 \cdot\exp\left(-\tfrac{\Delta t}{2}\nu(t_i,\xx_i)
 -\Delta t\sum_{j=i+1}^{n-1}\nu(t_j,\xx_j)
 -\tfrac{\Delta t}{2}\nu(t_n,\xx)\right)\\
 &+\tfrac{\Delta t}{2}\nu(t_n,\xx)M(t_n,\xx,\vv), 
\end{aligned}
\end{equation}
where superscript $n$ denotes the numerical approximation at $t_n$. The 
exponential in the last summand is 1 because its underlying integral is 
over $[t_n,t_n]$.
The only unknown quantities on the right-hand side of \eqref{eqn:fully_trapezoidal_discretizaion} are 
$\nu(t_n,\xx)$ and $M(t_n,\xx,\vv)$, which in turn depend on the yet unknown 
moments. Hence we rewrite the equation to obtain an expression for the 
unknowns. Using $\exp(a+b)=\exp(a)\exp(b)$ on every exponential except the last 
summand gives
\begin{equation}
\label{eq:factor}
\begin{aligned}
 f^n(\xx,\vv)=&\exp\left(-\tfrac{\Delta t}{2}\nu(t_n,\xx)\right) \cdot\Bigg[ f_0(\xx_0,\vv) \exp\left(-\tfrac{\Delta t}{2}\nu(0,\xx_0)
 -\Delta t\sum_{j=1}^{n-1}\nu(t_j,\xx_j)\right)\\
 &+\tfrac{\Delta t}{2}\nu(0,\xx_0)M(0,\xx_0,\vv) 
 \cdot\exp\left(-\tfrac{\Delta t}{2}\nu(0,\xx_0)
 -\Delta t\sum_{j=1}^{n-1}\nu(t_j,\xx_j)\right)\\
 &+\Delta t\sum_{i=1}^{n-1}\nu(t_i,\xx_i)M(t_i,\xx_i,\vv)
 \cdot\exp\left(-\tfrac{\Delta t}{2}\nu(t_i,\xx_i)
 -\Delta t\sum_{j=i+1}^{n-1}\nu(t_j,\xx_j)\right)\Bigg]\\
 &+\tfrac{\Delta t}{2}\nu(t_n,\xx)M(t_n,\xx,\vv).
\end{aligned}
\end{equation}
Everything inside the square brackets is known from the initial distribution and the previously computed moment history. Denoting this entire expression by $A^n(\xx,\vv)$, we obtain
\begin{equation}
\label{eq:result_fn_A}
f^n(\xx,\vv)=\exp\left(-\frac{\Delta t}{2}\nu(t_n,\xx)\right)A^n(\xx,\vv)
 +\frac{\Delta t}{2}\nu(t_n,x)M(t_n,\xx,\vv).
\end{equation}

Integrating \eqref{eq:result_fn_A} over velocity gives
\begin{equation}
 \rho(t_n,\xx)=\int_{\mathbb R^{d}}\exp\left(-\frac{\Delta t}{2}\nu(t_n,\xx)\right)A^n(\xx,\vv)\dvv
+\int_{\mathbb R^{d}}\frac{\Delta t}{2}\nu(t_n,\xx)M(t_n,\xx,\vv)\dvv.
\end{equation}
Since $\nu(t_n,\xx)$ is independent of $\vv$ we can pull it outside of 
both integrals:
\begin{equation}
 \rho(t_n,\xx)=\exp\left(-\frac{\Delta t}{2}\nu(t_n,\xx)\right)\int_{\mathbb R^{d}}A^n(\xx,\vv)\dvv
+\frac{\Delta t}{2}\nu(t_n,\xx)\underbrace{\int_{\mathbb R^{d}}M(t_n,\xx,\vv)\dvv}_{=\rho(t_n,\xx)}.
\end{equation}
Using that a velocity integral over the Maxwellian is simply the density
and moving the last term to the left-hand side yields
\begin{equation}
 \left(1-\frac{\Delta t}{2}\nu(t_n,x)\right)\rho(t_n,\xx)
 =\exp\left(-\frac{\Delta t}{2}\nu(t_n,\xx)\right)\int_{\mathbb R^{d_v}}A^n(\xx,\vv)\dvv.
\end{equation}
Provided the denominator is nonzero, we obtain
\begin{equation}
\label{eq:density_fully_trapezoidal}
 \rho(t_n,\xx)=\frac{\exp\left(-\frac{\Delta t}{2}\nu(t_n,\xx)\right)}{1-\frac{\Delta t}{2}\nu(t_n,\xx)}\int_{\mathbb R^{d_v}}A^n(\xx,\vv)\dvv.
\end{equation}
The unknown Maxwellian has been eliminated, but the collision frequency is 
still unknown. We proceed analogously for the bulk velocity by multiplying 
\eqref{eq:result_fn_A} by $\vv$ and integrating over velocity which yields
\begin{equation}
 \rho(t_n,\xx)u(t_n,\xx)=\exp\left(-\frac{\Delta t}{2}\nu(t_n,\xx)\right)\int_{\mathbb R^{d}}\vv A^n(\xx,\vv)\dvv +\frac{\Delta t}{2}\nu(t_n,\xx)\underbrace{\int_{\mathbb R^{d}}\vv M(t_n,\xx,\vv)\dvv}_{=\rho(t_n,\xx)\uu(t_n,\xx)}.
\end{equation}
Rearranging as for the density, we obtain
\begin{equation}
\label{eq:momentum_fully_trapezoidal}
 \rho(t_n,\xx)\uu(t_n,\xx)=\frac{\exp\left(-\frac{\Delta t}{2}\nu(t_n,\xx)\right)}{1-\frac{\Delta t}{2}\nu(t_n,\xx)}\int_{\mathbb R^{d}}\vv A^n(\xx,\vv)\dvv.
\end{equation}
Dividing \eqref{eq:momentum_fully_trapezoidal} by 
\eqref{eq:density_fully_trapezoidal}, the common factor cancels:
\begin{equation}
\label{eq:velocity_fully_trapezoidal}
\uu(t_n,\xx)=\frac{\int_{\mathbb R^{d}}\vv A^n(\xx,\vv)\dvv}{\int_{\R^{d}}A^n(\xx,\vv)\dvv}.
\end{equation}
Thus, the bulk velocity can be determined explicitly from the known history, without knowing the new collision frequency.

Finally, multiplying \eqref{eq:result_fn_A} by $\tfrac12 \vv^2$ and integrating 
over velocity gives
\begin{equation}
\begin{aligned}
 \mathcal E_{\mathrm{kin}}(t_n,\xx)&=\exp\left(-\frac{\Delta t}{2}\nu(t_n,\xx)\right)\int_{\R^d}\frac12 \vv^2 A^n(\xx,\vv)\dvv \\ 
 &+\frac{\Delta t}{2}\nu(t_n,\xx)\underbrace{\int_{\R^d}\frac12 \vv^2
 M(t_n,\xx,\vv)\dvv}_{=\Ekin(t_n,\xx)}.
\end{aligned}
\end{equation}
Using conservation of kinetic energy by the Maxwellian and rearranging yields
\begin{equation}\label{eq:energy_fully_trapezoidal}
 \Ekin(t_n,\xx)=\frac{\exp\left(-\frac{\Delta t}{2}\nu(t_n,\xx)\right)}{1-\frac{\Delta t}{2}\nu(t_n,\xx)}\int_{\R^d}\frac12 \vv^2 A^n(\xx,\vv)\dvv.
\end{equation}
Inserting in \eqref{eqn:temperature}, substituting \eqref{eq:energy_fully_trapezoidal} and 
\eqref{eq:density_fully_trapezoidal}, the common factor cancels once again:
\begin{equation}\label{eq:temperature}
T(t_n,\xx)=\frac{1}{d}\left(\frac{\int_{\R^d} \vv^2 A^n(\xx,\vv)\dvv}{\int_{\R^d}A^n(\xx,\vv)\dvv}-|u(t_n,\xx)|^2\right).
\end{equation}
The temperature is therefore also known and only the density at $t_n$ remains
to be computed. We insert the known form of $T(t_n)$ into 
\eqref{eq:density_fully_trapezoidal} to obtain
\begin{equation}
\label{eqn:density_scalar_nonlinear_equation_scalar}
\rho(t_n,x)=
 \frac{\exp\left(-\frac{\Delta t}{2}\frac{\rho(t_n,\xx)T(t_n,\xx)^{1-\omega}}{\mu_{\mathrm{ref}}}\right)}{1-\frac{\Delta t}{2}\frac{\rho(t_n,\xx)T(t_n,\xx)^{1-\omega}}{\mu_{\mathrm{ref}}}}
 \int_{\R^d}A^n(\xx,\vv)\dvv.
\end{equation}
This is a scalar but non-linear equation for the local value of 
$\rho(t_n,\xx)$, which can be solved for via a fixed-point iteration if the 
solution exists and is unique. 

\begin{lemma}[Well-posedness of fully trapezoidal discretization]
The equation \eqref{eqn:density_scalar_nonlinear_equation_scalar} admits a 
unique, physically admissable solution if 
\begin{equation}
\label{eqn:dt_existence_and_uniqueness_fully_trapezoidal}
\Delta t < \frac{2(\sqrt{5}-2)e^{(\sqrt{5}-1)/2}\muref}{\Vert A_0^n(\cdot) T(t_n,\cdot)^{1-\omega}\Vert_{L^\infty} }.
\end{equation}
\end{lemma}
\begin{proof}
To understand under which conditions this 
equation admits a unique physically meaningful solution, we have to take 
a closer look. First, by definition the charge density and temperature are non-
negative and as a consequence $A^n$ is also non-negative. Hence for $\xx$, 
where $\rho(t_n,\xx) > 0$ we have to ensure that 
\begin{equation}
\label{eqn:condition_1_fully_trapezoidal}
0 < 1 - \tfrac{\Delta t}{2} \nu(t_n,\xx) 
\Rightarrow \Delta t < \frac{2}{\nu(t_n,\xx)} \le \frac{2}{\Vert \nu(t_n,\cdot) \Vert_{L^\infty}}
\end{equation}
i.\,e., there is a time-step restriction depending on the largest 
collision frequency.

To establish existence and convergence using Banach's fixed-point
theorem, we introduce
\begin{equation}
a=\frac{\Delta t\,T^{1-\omega}}{2\mu_{\mathrm{ref}}},
\qquad z=a\rho,
\qquad b=aA_0 = a \int_{\R^d} A^n(\xx,\vv) \dvv,
\end{equation}
where we drop the time and space dependency in our notation for readability.
The nonlinear density equation then reads
\begin{equation}
z=G(z)=b\frac{e^{-z}}{1-z}.
\end{equation}
Since $G$ is positive and monotonically increasing on $[0,1)$,
the self-mapping property $G(I)\subseteq I$ for $I=[0,r]$,
$r\in(0,1)$, is equivalent to
\begin{equation}
G(r)\leq r
\quad\Longleftrightarrow\quad
b\leq r(1-r)e^r.
\end{equation}
Furthermore, under this condition,
\[
|G'(z)|=G(z)\frac{z}{1-z}
\leq\frac{r^2}{1-r}
\qquad\forall z\in I.
\]
Hence, $G$ is a contraction whenever $r^2+r-1<0$, i.e.,
$r<z_*:=(\sqrt{5}-1)/2$. Thus
\begin{equation}
\max_{z\in I}|G'(z)|
=G(z_*)\frac{z_*}{1-z_*}
<\frac{z_*^2}{1-z_*}=1.
\end{equation}
Consequently, substituting the definitions of $b$ and $z_*$
and imposing the condition at all spatial points yields
\begin{equation}
\label{eqn:dt_existence_and_uniqueness_fully_trapezoidal_1}
\Delta t < \frac{2(\sqrt{5}-2)e^{(\sqrt{5}-1)/2}\muref}{\Vert A_0^n(\cdot) T(t_n,\cdot)^{1-\omega}\Vert_{L^\infty} }.
\end{equation}
By Banach's fixed-point theorem, this condition guarantees the existence of a 
unique fixed point of $G$ in $[0,z_*]$ and convergence of the fixed-point 
iteration for any initial value in this interval.
Note that the condition \eqref{eqn:dt_existence_and_uniqueness_fully_trapezoidal_1} is more restrictive 
than the positivity-ensuring condition \eqref{eqn:condition_1_fully_trapezoidal} and thus our time-step choice 
has to satisfy \eqref{eqn:dt_existence_and_uniqueness_fully_trapezoidal_1}.
\end{proof}

In the algorithm \ref{alg:nufi_bgk_fully_trapezoidal} we summarize the first 
NuFI approach to solve the force-free BGK equation. For storing and evaluating 
the moments we employ a B-Spline basis. If not stated otherwise we opt for 
cubic splines.

\begin{algorithm}[h!]
\caption{NuFI-BGK with fully trapezoidal time discretization}
\label{alg:nufi_bgk_fully_trapezoidal}
\begin{algorithmic}[1]
\Require Initial distribution $f_0$, time step $\Delta t$
and number of time steps $N$.
\State Compute and store the initial moments $\rho(0)$,
$\uu(0)$ and $T(0)$.
\For{$n=1,\ldots,N$}
    \For{each spatial grid point $\xx$}
        \State Evaluate $A^n(\xx,\vv)$, defined in
        \eqref{eq:factor}, at the velocity quadrature nodes.
        \State Compute the moments of $A^n$ up to second order.
        \State Compute $\uu(t_n,\xx)$ and $T(t_n,\xx)$
        using \eqref{eq:velocity_fully_trapezoidal}
        and \eqref{eq:temperature}.
    \EndFor
    \eqref{eqn:dt_existence_and_uniqueness_fully_trapezoidal}.
    \For{each spatial grid point $\xx$}
        \State Solve \eqref{eqn:density_scalar_nonlinear_equation_scalar}
        by fixed-point iteration, initialized with
        $\rho^{(0)}=A_0^n(\xx)$.
    \EndFor
    \State Store $\rho(t_n)$, $\uu(t_n)$ and $T(t_n)$.
\EndFor
\end{algorithmic}
\end{algorithm}

\subsection{Exponential integration with a right-endpoint collision frequency}
\label{sec:right_endpoint_collision_frequency}

While the previous approach is not restricted by a conventional 
transport-induced CFL condition, it still suffers from a noticeable time-step
restriction depending on the collision frequency and temperature. To circumvent 
such a stability restriction, however, we propose to introduce a further 
approximation to \eqref{eqn:fully_trapezoidal_discretizaion}.

Consider the last time interval $[t_{n-1},t_n]$ and freeze the collision frequency along a characteristic to its right endpoint value
\begin{equation}
 \nu(s,\xx-(t_n-s)\vv)\approx\nu(t_n,\xx),\qquad t_{n-1}\leq s\leq t_n.
\end{equation}
At fixed $\xx$, this approximation is independent of $v$. 
\begin{equation}
\label{eq:f_tn_nu_right_endpoint}
\begin{aligned}
 f(t_n,\xx,\vv)\approx{}&e^{-\Delta t\,\nu(t_n,\xx)}f(t_{n-1},\xx-\Delta t\,\vv,
 \vv)\\
 &+\nu(t_n,\xx)\int_{t_{n-1}}^{t_n}M(s,\xx-(t_n-s)\vv)e^{-(t_n-s)\nu(t_n,\xx)}\ds,
\end{aligned}
\end{equation}
A further 
simplification is a linear interpolation of the Maxwellian itself along the 
characteristic:
\begin{equation}
\label{eqn:linear_approx_Maxwellian}
 M(s,\xx-(t_n-s)
 \vv,\vv)\approx \frac{t_n-s}{\Delta t}M(t_{n-1},\xx-\Delta t\vv,\vv)
 +\frac{s-t_{n-1}}{\Delta t}M(t_n,\xx,\vv).
\end{equation}
Inserting the linearization into \eqref{eq:f_tn_nu_right_endpoint} gives
\begin{equation}
\label{eq:exp_coeff_integrals}
\begin{aligned}
 f(t_n,\xx,\vv)\approx{}&e^{-\Delta t\,\nu(t_n,\xx)}f(t_{n-1},\xx-\Delta t\vv,\vv)\\
 &+\underbrace{\nu(t_n,\xx)\int_{t_{n-1}}^{t_n}\frac{t_n-s}{\Delta t}
 e^{-(t_n-s)\nu(t_n,\xx)}\ds}_{=:c^n_0}\,M(t_{n-1},x-\Delta t\vv,\vv)\\
 &+\underbrace{\nu(t_n,\xx)\int_{t_{n-1}}^{t_n}\frac{s-t_{n-1}}{\Delta t}
 e^{-(t_n-s)\nu(t_n,\xx)}\ds}_{=:c^n_1}\,M(t_n,\xx,\vv).
\end{aligned}
\end{equation}

\begin{remark}
The right end-point approximation introduces an error in the order of 
$\mathcal{O}(\Delta t^2)$ in a single time-step. The linear approximation of 
the Maxwellian along a characteristic introduces another 
$\mathcal{O}(\Delta t^2)$ error, but as we integrate over the Maxwellian, this 
is lifted to $\mathcal{O}(\Delta t^3)$. Hence both approximations together 
introduce a $\mathcal{O}(\Delta t^2)$ error in each step and thus over duration 
of the full simulation the error is $\mathcal{O}(\Delta t)$, i.\,e., first 
order in time.
\end{remark}

The coefficients $c^n_0$ and $c^n_1$ depend on the chosen time interval and 
the moments at $t_n$ through $\nu(t_n,\xx)$. They multiply the Maxwellians at 
the previous and current endpoints, respectively. The two remaining integrals 
can therefore be evaluated analytically. For $c_0^n$ we get
\begin{equation}
\label{eq:exp_c0}
c^n_0=\frac{1-e^{-\Delta t\,\nu(t_n,\xx)}}{\Delta t\,\nu(t_n,\xx)}-e^{-\Delta t\,\nu(t_n,\xx)}.
\end{equation}
The two linear interpolation weights sum to one, since
\begin{equation}
\frac{t_n-s}{\Delta t}+\frac{s-t_{n-1}}{\Delta t}=\frac{t_n-t_{n-1}}{\Delta t}=1.
\end{equation}
Adding the two coefficient integrals in \eqref{eq:exp_coeff_integrals}, we therefore obtain
\begin{equation}
 c^n_0+c^n_1 =\nu(t_n,x)\int_{t_{n-1}}^{t_n}e^{-(t_n-s)\nu(t_n,\xx)}\ds
 =\left[e^{-(t_n-s)\nu(t_n,\xx)}\right]_{t_{n-1}}^{t_n}=1-e^{-\Delta t\,\nu(t_n,\xx)},
\end{equation}
which in turn gives
\begin{equation}\label{eq:exp_c1}
c^n_1=1-\frac{1-e^{-\Delta t\,\nu(t_n,x)}}{\Delta t\,\nu(t_n,x)}.
\end{equation}
Note that for zero collision frequency both coefficients are zero, as is 
apparent directly from their integral definitions and thus the coefficients 
are well defined.
\begin{equation}\label{eq:exp_update}
 f(t_n,\xx,\vv)= e^{-\Delta t\,\nu(t_n,\xx)}f(t_{n-1},\xx-\Delta t\vv,\vv)
+c^n_0M(t_{n-1},\xx-\Delta t\vv,\vv)+c^n_1M(t_n,\xx,\vv).
\end{equation}
The unknowns on the right-hand side are the current collision frequency and the 
current Maxwellian. The coefficients depend on $x$ but not on $v$, because the 
collision frequency is frozen at the current endpoint $(t_n,x)$.
For $\nu(t_n,x)\geq0$, both $c_0$ and $c_1$ are non-negative by their integral 
definitions: their integrands consist only of non-negative factors on the 
interval of integration. The coefficient $e^{-\Delta t\,\nu(t_n,x)}$ is also 
positive. Moreover,
\begin{equation}
 e^{-\Delta t\,\nu(t_n,\xx)}+c^n_0+c^n_1=1.
\end{equation}
The update is thus a convex combination of the transported distribution and the 
two Maxwellians, hence it preserves non-negativity whenever these three 
functions are non-negative.
Integrating \eqref{eq:exp_update} over velocity and using equality of the current Maxwellian and distribution densities gives
\begin{equation}
 \rho(t_n,\xx)= e^{-\Delta t\,\nu(t_n,\xx)}\int_{\R^d}f^{n-1}(\xx-\Delta t\vv,\vv)\dvv +c^n_0\int_{\R^d}M(t_{n-1},\xx-\Delta t\vv,\vv)\dvv+c^n_1\rho(t_n,\xx).
\end{equation}
The coefficients have been moved outside the velocity integrals because they 
are independent of $v$. Rearranging yields
\begin{equation}
 (1-c^n_1)\rho(t_n,\xx)= e^{-\Delta t\,\nu(t_n,\xx)}\int_{\R^d}f^{n-1}(\xx-\Delta t\vv,\vv)\dvv
+c^n_0\int_{\R^d}M(t_{n-1},\xx-\Delta t\vv,\vv)\dvv.
\end{equation}
The coefficient on the left-hand side is
\begin{equation}\label{eq:exp_denom}
 1-c^n_1=\frac{1-e^{-\Delta t\,\nu(t_n,\xx)}}{\Delta t\,\nu(t_n,\xx)}.
\end{equation}
The time-step is positive and the collision frequency is non-negative, and
since $\lim_{\nu(t_n,\xx) \rightarrow 0} c^n_1 = 1$ the above expression is 
well-defined and $1-c_1$ never vanishes for a finite non-negative collision 
frequency and a singularity as for the direct trapezoidal formulation is absent.
Dividing by $1-c_1$ and substituting the coefficients, we obtain
\begin{equation}
\label{eq:exp_rho}
\begin{aligned}
 \rho(t_n,\xx)={}&\frac{\Delta t\,\nu(t_n,\xx)}{e^{\Delta t\,\nu(t_n,\xx)}-1}\int_{\R^d}f^{n-1}(\xx-\Delta t\vv,
 \vv)\dvv\\
 &+\left(1-\frac{\Delta t\,\nu(t_n,\xx)}{e^{\Delta t\,\nu(t_n,\xx)}-1}\right)
 \int_{\R^d}M(t_{n-1},\xx-\Delta t\vv,\vv)\dvv.
\end{aligned}
\end{equation}
The density remains implicit through the collision frequency, but both integrals are independent of the unknown moments at $t_n$.

Multiplying \eqref{eq:exp_update} by $v$ and integrating over velocity gives 
\begin{equation}
\begin{aligned}
 (1-c_1)\rho(t_n,x)u(t_n,x)={}&e^{-\Delta t\,\nu(t_n,x)}\int_{\mathbb R^{d_v}}v f^{n-1}(x-\Delta t\,v,v)\dv \\
 &+c_0\int_{\mathbb R^{d_v}}v M(t_{n-1},x-\Delta t\,v,v)\dv.
\end{aligned}
\end{equation}
Similarly, multiplying by $\tfrac12| \vv |^2$ and integrating, the kinetic energy equation is
\begin{equation}
\begin{aligned}
 (1-c_1)\mathcal E_{\mathrm{kin}}(t_n,\xx)={}&e^{-\Delta t\,\nu(t_n,\xx)}\int_{\R^d}\tfrac12|\vv |^2 f^{n-1}(\xx-\Delta t\vv,\vv)\dvv\\
 &+c_0\int_{\R^d}\tfrac12|\vv |^2 M(t_{n-1},\xx-\Delta t\vv,\vv)\dvv.
\end{aligned}
\end{equation}
Dividing both equations by $1-c_1$ yields exactly the same weights as in the density equation \eqref{eq:exp_rho}. To avoid repeatedly writing the six velocity integrals, we now collect them in two moment vectors:
\begin{equation}
\label{eqn:definition_R_S}
\begin{aligned}
 R(\xx)&=\int_{\R^d}\begin{pmatrix}1\\ \vv \\\tfrac12|\vv |^2\end{pmatrix}f^{n-1}(\xx-\Delta t\vv,\vv)\dvv,\\
 S(x)&=\int_{\R^d}\begin{pmatrix}1\\ \vv \\\tfrac12|\vv |^2\end{pmatrix}M(t_{n-1},\xx-\Delta t\vv,\vv)\dvv.
\end{aligned}
\end{equation}
The vector $R(\xx)$ contains the moments of the transported previous 
distribution, whereas $S(\xx)$ contains the moments of the transported previous 
Maxwellian. Both are known before starting the nonlinear solve. 
The density, momentum and kinetic energy equations can now be written together 
\begin{equation}
\label{eqn:exp_moment_combination}
 \begin{pmatrix}\rho(t_n,\xx)\\\rho(t_n,\xx)\uu(t_n,\xx)\\\mathcal E_{\mathrm{kin}}(t_n,\xx)\end{pmatrix}
 =\frac{\Delta t\,\nu(t_n,\xx)}{e^{\Delta t\,\nu(t_n,\xx)}-1}R(\xx)
 +\left(1-\frac{\Delta t\,\nu(t_n,\xx)}{e^{\Delta t\,\nu(t_n,\xx)}-1}\right)S(\xx).
\end{equation}
The temperature is related to these moments by
\begin{equation}
\label{eq:exp_temperature}
 T(t_n,\xx)=\frac1{d}\left(\frac{2\mathcal E_{\mathrm{kin}}(t_n,\xx)}{\rho(t_n,\xx)}-|\uu(t_n,\xx)|^2\right).
\end{equation}
Together with the collision frequency law, these equations determine the current moments. In contrast to the direct trapezoidal approximation, the two known moment vectors generally differ, so the velocity and temperature cannot in general be determined before solving for the collision frequency.

At each spatial position $x$, the unknowns must satisfy both the moment equations \eqref{eqn:exp_moment_combination}--\eqref{eq:exp_temperature} and the collision frequency law
\begin{equation}
\label{eqn:exp_scalar}
\nu(t_n,\xx)=\frac{\rho(t_n,\xx)T(t_n,\xx)^{1-\omega}}{\muref}.
\end{equation}

\begin{lemma}[Well-posedness of right endpoint approximation]
The system of equations \eqref{eqn:exp_moment_combination}--\eqref{eqn:exp_scalar} admits a unique solution for any $\Delta t > 0$ and if 
$0 \le \omega \le 1$.
\end{lemma}
\begin{proof}
First note that the moment equation \eqref{eqn:exp_moment_combination} 
determines the density, momentum and kinetic energy density uniquely once a 
collision frequency is specified. Further, $\uu$ and $T$ follow provided the 
density is positive. Therefore it is sufficient to solve for the collision 
frequency alone and recover all three macroscopic quantities from it. Fix $x$, dropping it from our notation, and choose a trial collision frequency 
$\widehat\nu\geq0$. Then from \eqref{eqn:exp_moment_combination} follows
\begin{equation}
\label{eq:exp_trial_moments}
 \begin{pmatrix}\widehat\rho(\widehat\nu)\\\widehat\rho(\widehat\nu)\,\widehat u(\widehat\nu)\\ \widehat{\mathcal E}_{\mathrm{kin}}(\widehat\nu)\end{pmatrix}
 = \frac{\Delta t\,\widehat\nu}{e^{\Delta t\,\widehat\nu}-1} R
 +\left(1-\frac{\Delta t\,\widehat\nu}{e^{\Delta t\,\widehat\nu}-1}\right)S.
\end{equation}
We defined the residual as the difference between the trial collision 
frequency and the collision frequency calculated from the trial moments:
\begin{equation}
\label{eq:exp_residual}
 \mathcal{R}(\widehat\nu)=\widehat\nu-\frac{\widehat\rho(\widehat\nu) \,\widehat T(\widehat\nu)^{1-\omega}}{\muref} \overset{!}{=} 0.
\end{equation}
Since the trial moment vector is a convex combination of the moment vectors 
$R$ and $S$, see \eqref{eqn:definition_R_S}, the trial density and temperature 
are strictly positive and continuous in $\widehat{\nu}$. Consequently, 
the residual $\mathcal{R}$ is also continuous on $[0,\infty)$ and 
\begin{equation}
\mathcal{R}(0) = 
-\frac{\widehat{\rho}(0)\widehat{T}(0)^{1-\omega}}{\mu_{\mathrm{ref}}}<0.
\end{equation}
Furthermore, because
\begin{align}
\lim_{\widehat{\nu}\to\infty}   \begin{pmatrix}\widehat\rho(\widehat\nu)\\\widehat\rho(\widehat\nu)\,\widehat u(\widehat\nu)\\ \widehat{\mathcal E}_{\mathrm{kin}}(\widehat\nu)\end{pmatrix}
 = \lim_{\widehat{\nu}\to\infty} \left( \frac{\Delta t\,\widehat\nu}{e^{\Delta t\,\widehat\nu}-1} R
 +\left(1-\frac{\Delta t\,\widehat\nu}{e^{\Delta t\,\widehat\nu}-1}\right)S \right) = S
\end{align}
it follows that $\lim_{\widehat{\nu}\to\infty} \mathcal{R}(\widehat{\nu})=+\infty$. Thus by the intermediate value theorem, there exists at least one
$\widehat{\nu}>0$ satisfying $\mathcal{R}(\widehat{\nu})=0$.

To establish uniqueness, we assume that two distinct solutions with collision 
frequencies $0<\nu_1<\nu_2$ exist. By the collision frequency law, both
solutions must satisfy
\begin{equation}
\label{eqn:coll_freq_law_proof}
\frac{\widehat\rho_1 \widehat T_1^{1-\omega}}{\widehat\nu_1}
= \frac{\widehat\rho_2 \widehat T_2^{1-\omega}}{\widehat\nu_2}
= \mu_{\mathrm{ref}}.
\end{equation}
Dividing the moment equation of each solution by $\nu_i$ yields
\begin{equation}
\frac{1}{\nu_i}
\begin{pmatrix}
\widehat\rho_i\\
\widehat\rho_i \widehat u_i\\
E_{\mathrm{kin},i}
\end{pmatrix}
=a(\widehat\nu_i)R+b(\widehat\nu_i)S,
\end{equation}
where
\begin{equation}
a(\widehat\nu)=\frac{\Delta t}{e^{\Delta t\widehat\nu}-1},
\qquad
b(\widehat\nu)=\frac{1}{\widehat\nu}-a(\widehat\nu).
\end{equation}
Both coefficients are positive and strictly decreasing for
$\widehat\nu>0$. While this is immediately apparent for $a$, for $b$
we obtain
\begin{equation}
b'(\nu)
=-\frac{1}{\nu^2}
+\frac{\Delta t^2}{4\sinh^2(\Delta t\nu/2)}<0,
\end{equation}
since $\sinh(y)>y$ for $y>0$.
Consequently, $a(\nu_1)>a(\nu_2)$ and $b(\nu_1)>b(\nu_2)$.
Considering the density component of the moment equation,
we immediately obtain
\begin{equation}
\frac{\widehat\rho_1}{\widehat\nu_1}>\frac{\widehat\rho_2}{\widehat\nu_2}.
\end{equation}
To establish an analogous inequality for the scaled pressure,
we introduce the distributions
\begin{equation}
G_i(\xx,\vv)=a(\nu_i)f^{n-1}(x-\Delta t v,v)
+b(\nu_i)M(t_{n-1},x-\Delta t v,v),
\end{equation}
whose moment vectors are precisely the scaled moment vectors
above. In particular, $G_i$ has density $\widehat\rho_i/\widehat\nu_i$,
bulk velocity $u_i$ and temperature $\widehat T_i$. By the monotonicity of the 
coefficients and non-negativity of the transported distributions, we have 
$G_1(v)\geq G_2(v)$. Hence,
\begin{equation}
\begin{aligned}
\frac{\widehat\rho_1 \widehat T_1}{\widehat\nu_1}
&=\frac{1}{d}\int_{\R^d}
    |v-\widehat u_1|^2 G_1(v)\dvv 
>\frac{1}{d}\int_{\R^d}
    |v-\widehat u_1|^2 G_2(v) \dvv \\
&\geq\frac{1}{d}\int_{\R^d}
    |v-\widehat u_2|^2 G_2(v) \dvv 
=\frac{\widehat\rho_2 \widehat T_2}{\widehat\nu_2}.
\end{aligned}
\end{equation}
The first inequality is strict due to the strict inequalities
between the coefficients and the positive second central
moments of the transported distributions. The second inequality
follows from the fact that the bulk velocity $\widehat u_2$ minimizes
the second moment of $G_2$ about an arbitrary reference
velocity $w$, as
\begin{equation}
\int_{\mathbb R^{d_v}} |v-w|^2 G_2(v)\dvv
= \int_{\mathbb R^{d_v}} |v-u_2|^2 G_2(v)\dvv
+\frac{\widehat\rho_2}{\widehat\nu_2}|w-\widehat u_2|^2.
\end{equation}
Combining the inequalities for the scaled density and pressure,
and using $0\leq\omega\leq1$, we obtain
\begin{align}
\muref =\frac{\widehat\rho_1 \widehat T_1^{1-\omega}}{\widehat \nu_1}
=\left(\frac{\widehat\rho_1}{\widehat\nu_1}\right)^\omega
  \left(\frac{\widehat\rho_1 \widehat T_1}{\widehat\nu_1}\right)^{1-\omega}
>\left(\frac{\widehat\rho_2}{\widehat\nu_2}\right)^\omega
  \left(\frac{\widehat\rho_2 \widehat T_2}{\widehat\nu_2}\right)^{1-\omega}
=\frac{\widehat\rho_2 \widehat T_2^{1-\omega}}{\widehat\nu_2} = \muref,
\end{align}
which contradicts the collision frequency law \eqref{eqn:coll_freq_law_proof}.
The collision frequency is therefore unique, and consequently so are the 
density, bulk velocity and temperature determined by the moment equations.
\end{proof}

In algorithm \ref{alg:nufi_bgk_right_endpoint} we summarize NuFI with the 
right-endpoint approximation approach.

\begin{remark}
\begin{enumerate}
\item The stability of the scheme no longer depends on the time-step choice as 
for the scheme presented in the previous section \ref{sec:fully_trapezoidal},
i.\,e., arbitrary large time steps are admissible. This is enabled through the
implicit, non-linear solve for the moments at the next stage.
\item Note that no additional velocity integration is needed to evaluate the 
residual $\mathcal{R}$ after $R$ and $S$ have been computed. Furthermore, the 
scalar problems at different spatial positions are independent. 
\item The above well-posedness proof of our scheme only holds under the 
assumption that $0 \le \omega \le 1$. In cases where $\omega > 1$, such as for 
soft potentials~\autocite{WU201327}, we have to revisit the above argument.
\item A good initial guess for the upper bound $\nu_{\mathrm{max}}$, in 
algorithm \ref{alg:nufi_bgk_right_endpoint}, such that 
$\mathcal{R}(\nu_{\mathrm{max}})\geq0$ is simply $\nu_{\mathrm{max}} = 1$.
\end{enumerate}
\end{remark}

\begin{algorithm}[h!]
\caption{NuFI-BGK with right-endpoint collision frequency}
\label{alg:nufi_bgk_right_endpoint}
\begin{algorithmic}[1]
\Require Initial distribution $f_0$, time step $\Delta t$
and number of time steps $N$.
\State Compute and store the initial moments $\rho(0)$,
$\uu(0)$ and $T(0)$.
\For{$n=1,\ldots,N$}
    \For{each spatial grid point $\xx$}
        \State Reconstruct $f^{n-1}(\xx-\Delta t\vv,\vv)$
        at the velocity quadrature nodes using
        \eqref{eq:exp_update} recursively.
        \State Evaluate $M(t_{n-1},\xx-\Delta t\vv,\vv)$.
        \State Compute the moment vectors $R(\xx)$ and $S(\xx)$
        using \eqref{eqn:definition_R_S}.
        \State Find an upper bound $\nu_{\mathrm{max}}$
        such that $\mathcal{R}(\nu_{\mathrm{max}})\geq0$.
        \State Solve \eqref{eq:exp_residual} by bisection
        on $[0,\nu_{\mathrm{max}}]$, computing the trial
        moments using \eqref{eq:exp_trial_moments}.
        \State Recover $\rho(t_n,\xx)$, $\uu(t_n,\xx)$
        and $T(t_n,\xx)$ using
        \eqref{eqn:exp_moment_combination}
        and \eqref{eq:exp_temperature}.
    \EndFor
    \State Store $\rho(t_n)$, $\uu(t_n)$ and $T(t_n)$.
\EndFor
\end{algorithmic}
\end{algorithm}

\subsection{Exponential integration with a trapezoidal collision-frequency integral}
\label{sec:trapezoidal_frequency}

On the one hand, the first approach, presented in section 
\ref{sec:fully_trapezoidal}, is second-order accurate in time but requires a 
time-step restriction to ensure solvability of the nonlinear moment equations.
On the other hand, the second approach, presented in section 
\ref{sec:right_endpoint_collision_frequency}, is only first-order accurate in 
time but does not require such a time-step restriction.
Hence in this section we revisit the trapezoidal approximation to see if we can 
lift the time-step restriction.
In the previous scheme, the collision frequency on the characteristic segment 
was replaced by $\nu(t_n,\xx)$. This permits the analytical integration 
coefficients to be taken outside the velocity integrals. However, the 
approximation generally gives only first-order temporal accuracy for non-
constant collision frequencies.

We now use a trapezoidal approximation to the integral of the collision frequency, i.\,e.,  we approximate the collision frequency throughout the 
segment by an average 
\begin{equation}
\label{eq:average}
\nu(s,X(s))\approx\frac{\nu(t_{n-1},\xx-\Delta t\vv)+\nu(t_n,\xx)}{2}
\end{equation}
for $t_{n-1}\le s\le t_n$. This is the trapezoidal approximation to the 
integrated frequency divided by $\Delta t$. The right-hand side is constant 
with respect to $s$, but depends on $\vv$ through the previous characteristic 
endpoint. It is non-negative whenever both endpoint frequencies are 
non-negative.

The core approximation in the previous section was to linearize the 
Maxwellian's time-dependence within a characteristic:
\begin{equation}\label{eq:linearM}
 M(s,X(s),\vv)\approx \frac{t_n-s}{\Delta t}M(t_{n-1},\xx - \Delta \vv,\vv)
+\frac{s-t_{n-1}}{\Delta t}M(t_n,\xx,\vv).
\end{equation}
Recall that this approximation is 3rd order in time locally due to the 
additional time-integration performed over the Maxwellian and thus does not
break the global 2nd order convergence order of a trapezoidal approximation.
Substituting the constant frequency approximation into \eqref{eq:exact_formula_force_free} gives
\begin{equation}
\begin{aligned}
 f(t_n,x,v)\approx{}& \exp({-\frac{\Delta t}{2}[\nu(t_{n-1},\xx - \Delta \vv)+\nu(t_n,x)]})f(t_{n-1},\xx - \Delta \vv,v)\\
 &+\frac{\nu(t_{n-1},\xx - \Delta \vv)+\nu(t_n,\xx)}{2}\int_{t_{n-1}}^{t_n}M(s,X(s),\vv)\\
 &\qquad\cdot e^{-\frac{t_n-s}{2}[\nu(t_{n-1},\xx - \Delta \vv)+\nu(t_n,\xx)]}\ds.
\end{aligned}
\end{equation}
Now insert the linear interpolation \eqref{eq:linearM}. Both endpoint Maxwellians are independent of $s$ and can be taken outside the time integrals. We obtain the numerical update in the form
\begin{equation}
\label{eq:avg-coeff-form}
\begin{aligned}
 f(t_n,\xx,\vv)={}&q(t_n,\xx,\vv)f(t_{n-1},\xx - \Delta \vv,\vv)  
 +c_0(t_n,\xx,\vv)M(t_{n-1},\xx - \Delta \vv,\vv) \\
 &+c_1(t_n,\xx,\vv)M(t_n,\xx,\vv)
\end{aligned}
\end{equation}
The coefficient multiplying $f(t_{n-1},\cdot,\cdot)$ is 
\begin{equation}
 q(t_n,\xx,\vv)=\exp\left(-\frac{\Delta t}{2}\left[\nu(t_{n-1},\xx - \Delta \vv)+\nu(t_n,x)\right]\right).
\end{equation}
For the coefficient multiplying the previous Maxwellian, we obtain
\begin{align}
 c_0(t_n,x,v)=\frac{\nu(t_{n-1},\xx - \Delta \vv)+\nu(t_n,\xx)}{2\Delta t}
 \cdot\int_{t_{n-1}}^{t_n}(t_n-s)
 e^{-\frac{t_n-s}{2}[\nu(t_{n-1},\xx - \Delta \vv)+\nu(t_n,\xx)]}\ds.
\end{align}
Since the endpoint collision frequencies are independent of $s$, we have
\begin{equation}
\label{eq:trapezoidal_frequency_c0}
 c_0(t_n,x,v)= \frac{1-e^{-\frac{\Delta t}{2}[\nu(t_{n-1},\xx - \Delta \vv)+\nu(t_n,x)]}}
 {\frac{\Delta t}{2}[\nu(t_{n-1},\xx - \Delta \vv)+\nu(t_n,\xx)]}
 -e^{-\frac{\Delta t}{2}[\nu(t_{n-1},\xx - \Delta \vv)+\nu(t_n,\xx)]}.
\end{equation}
The coefficient multiplying the current Maxwellian is
\begin{align}
 c_1(t_n,\xx,\vv)&=\frac{\nu(t_{n-1},\xx - \Delta \vv)+\nu(t_n,\xx)}{2}
 \cdot\int_{t_{n-1}}^{t_n}\frac{s-t_{n-1}}{\Delta t}
 e^{-\frac{t_n-s}{2}[\nu(t_{n-1},\xx - \Delta \vv)+\nu(t_n,\xx)]}\ds. \\
 &=1-\frac{1-e^{-\frac{\Delta t}{2}[\nu(t_{n-1},\xx - \Delta \vv)+\nu(t_n,\xx)]}}
 {\frac{\Delta t}{2}[\nu(t_{n-1},\xx - \Delta \vv)+\nu(t_n,\xx)]}
\end{align}
When both endpoint collision frequencies are zero, the coefficients are defined 
by their continuous limits $q=1$ and $c_0=c_1=0$. Both integral expressions for 
$c_0$ and $c_1$ are non-negative, and $q+c_0+c_1=1$. Thus, any solution is 
again non-negative. 
To obtain the formulas for the next time-step moments, we again multiply the 
update \eqref{eq:avg-coeff-form} by the respective velocity weights and 
integrate over velocity. 
\begin{equation}\label{eq:trapexp-moments-initial}
\begin{aligned}
 \begin{pmatrix}\rho(t_n,x)\\ \rho(t_n,\xx)\uu(t_n,\xx)  \\\mathcal E_{\mathrm{kin}}(t_n,\xx)\end{pmatrix}
 ={}&\int\begin{pmatrix}1\\ \vv \\\tfrac12|\vv |^2\end{pmatrix}q(t_n,x,v)f(t_{n-1},\xx - \Delta \vv,\vv)\dvv\\
 &+\int\begin{pmatrix}1\\v\\\tfrac12|\vv |^2\end{pmatrix}c_0(t_n,\xx,\vv)M(t_{n-1},\xx - \Delta \vv,\vv)\dvv\\
 &+\int\begin{pmatrix}1\\ \vv \\\tfrac12|\vv |^2\end{pmatrix}c_1(t_n,x,v)M(t_n,\xx,\vv)\dvv.
\end{aligned}
\end{equation}
Since $q+c_0+c_1=1$, we can write
\begin{equation}
 c_0(t_n,\xx,\vv)=1-q(t_n,\xx,\vv)-c_1(t_n,\xx,\vv).
\end{equation}
Inserting this expression and collecting terms with the same coefficient yields
\begin{equation}\label{eq:trapexp-moments-regrouped}
\begin{aligned}
 \begin{pmatrix}\rho(t_n,x)\\ \rho(t_n,\xx)\uu(t_n,\xx) \\\mathcal E_{\mathrm{kin}}(t_n,\xx)\end{pmatrix}
 ={}&\int\begin{pmatrix}1\\ \vv \\\tfrac12|\vv |^2\end{pmatrix}M(t_{n-1},\xx - \Delta \vv,\vv)\dvv\\
 &+\int\begin{pmatrix}1\\ \vv \\\tfrac12|\vv |^2\end{pmatrix}q(t_n,\xx,\vv)\\
 &\qquad\cdot[f(t_{n-1},\xx - \Delta \vv,\vv)-M(t_{n-1},\xx - \Delta \vv,\vv)]\dvv\\
 &+\int\begin{pmatrix}1\\ \vv \\\tfrac12|\vv |^2\end{pmatrix}c_1(t_n,\xx,\vv)\\
 &\qquad\cdot[M(t_n,x,v)-M(t_{n-1},\xx - \Delta \vv,\vv)]\dvv .
\end{aligned}
\end{equation}
The first integral is already known. The second contains the expensive distribution reconstruction, so we examine whether it can also be precomputed. The exponential coefficient factorizes as
\begin{equation}
 q(t_n,\xx,\vv)=e^{-\frac{\Delta t}{2}\nu(t_n,\xx)}e^{-\frac{\Delta t}{2}\nu(t_{n-1},\xx - \Delta \vv)}.
\end{equation}
The first factor is independent of velocity. The second integral in \eqref{eq:trapexp-moments-regrouped} therefore equals
\begin{equation}
e^{-\frac{\Delta t}{2}\nu(t_n,x)} 
\int \begin{pmatrix}1 \\ \vv \\ \tfrac12| \vv |^2\end{pmatrix}
e^{-\frac{\Delta t}{2}\nu(t_{n-1},\xx - \Delta \vv)} 
\cdot[f(t_{n-1},\xx - \Delta \vv,v)-M(t_{n-1},\xx - \Delta \vv,v)]\dv.
\end{equation}
The integral is independent of the current unknowns. Thus we precompute the two moment vectors for this scheme,
\begin{equation}\label{eq:trapexp-RS}
\begin{aligned}
 S(x)={}&\int\begin{pmatrix}1\\ \vv \\\tfrac12| \vv |^2\end{pmatrix}M(t_{n-1},\xx - \Delta \vv,v)\dv,\\
 R(x)={}&\int\begin{pmatrix}1\\ \vv \\\tfrac12|\vv |^2\end{pmatrix}e^{-\frac{\Delta t}{2}\nu(t_{n-1},\xx - \Delta \vv)} \cdot[f(t_{n-1},\xx - \Delta \vv,v)-M(t_{n-1},\xx - \Delta \vv,\vv)]\dvv.
\end{aligned}
\end{equation}
Here $R(\xx)$ is specific to this scheme and differs from the right-endpoint 
moment vector in \eqref{eqn:definition_R_S} while $S(\xx)$ is unchanged. 
Substitution into \eqref{eq:trapexp-moments-regrouped} yields the final system 
for the moments
\begin{equation}\label{eq:avgsystem}
\begin{aligned}
\begin{pmatrix}\rho(t_n,\xx)\\ \rho(t_n,\xx) \uu(t_n,\xx) \\ \Ekin(t_n,\xx) \end{pmatrix} 
 ={ }&S(\xx)+e^{-\frac{\Delta t}{2}\nu(t_n,\xx)}R(\xx) \\
&+\int\begin{pmatrix}1\\ \vv\\\tfrac12|\vv|^2\end{pmatrix}c_1(t_n,\xx,\vv)
\cdot[M(t_n,\xx,\vv)-M(t_{n-1},\xx - \Delta \vv,\vv)]\dvv.
\end{aligned}
\end{equation}
In contrast to the previous scheme, here the non-linear coupling between 
density, bulk velocity and temperature is again present due to the 
multiplication of the velocity dependent $c_1$ and Maxwellian at $t_n$ inside 
the velocity integral. Hence we again have to resort to a fixed-point iteration. However, only the last velocity integral in \eqref{eq:avgsystem} needs 
to be recomputed in each nonlinear iteration, which is merely an integration 
over a Maxwellian without a backwards-in-time iteration and therefore 
computationally cheap.

\begin{lemma}
\label{lemma:existence_trapezoidal_frequency}
Assume that the transported distribution has bounded moments up to the 2nd 
order and collision frequency is finite. Then the nonlinear moment system 
\eqref{eq:avgsystem} has a solution for every $\Delta t>0$.
\end{lemma}
\begin{proof}
At a fixed spatial point $\xx$, we introduce the moment vector
\begin{equation}
U=(\rho,j,\mathcal E_{\mathrm{kin}})^\top,
\qquad j=\rho u,
\end{equation}
and the pressure
\begin{equation}
p(U)=\rho T
=\frac{1}{d_v}\left(
2\mathcal E_{\mathrm{kin}}-\frac{|j|^2}{\rho}
\right).
\end{equation}
For brevity, we denote the distribution and Maxwellian at
the previous characteristic endpoint by
\begin{equation}
f_{n-1}(\vv)=f(t_{n-1},
\xx-\Delta t\vv,
\vv),
\qquad
M_{n-1}(\vv)=M(t_{n-1},\xx-\Delta t\vv,\vv).
\end{equation}
We define the fixed-point map associated with \eqref{eq:avgsystem} by
\begin{equation}
G(U)=\int_{\R^{d_v}}
\begin{pmatrix}
1\\ \vv\\ \tfrac12|\vv|^2
\end{pmatrix}
\left[qf_{n-1}+c_0M_{n-1}+c_1M(U;\vv)\right]\dvv,
\end{equation}
where $M(U;\vv)$ denotes the Maxwellian associated with $U$. Our goal is to apply 
apply Brouwer's fixed-point theorem. To this end we construct a non-empty, 
compact and convex set which is mapped into itself by $G$. 
Note that we explicitly assume $\rho_n > 0$ here to simplify the following 
argument. The vacuum case where the density vanishes is trivial as then all 
other moments can also be defined to be 0.
Using the identity $q+c_0+c_1=1$, we observe that
\begin{equation}
w(U,\vv):=1-c_1(U,\vv)
=\int_0^1
\exp\left(
-\frac{s\Delta t}{2}
\left[\nu(t_{n-1},\xx-\Delta t\vv)+\nu(U)\right]
\right)\ds.
\end{equation}
Consequently,
\begin{equation}
\sup_v w(U,\vv)\leq C\inf_v w(U,\vv),
\qquad
C=\exp\left(
\frac{\Delta t}{2}
\|\nu(t_{n-1},\cdot)\|_{L^\infty}
\right).
\end{equation}
Since $0\leq q,c_0\leq w$, the density satisfies
\begin{equation}
\begin{aligned}
\rho(G(U))
&\leq \sup_{\vv} w(U,\vv)
\int_{\R^{d_v}}(f_{n-1}+M_{n-1})\dvv
+\bigl(1-\inf_v w(U,\vv)\bigr)\rho\\
&\leq \inf_v w(U,\vv)\rho_{\max}
+\bigl(1-\inf_v w(U,\vv)\bigr)\rho,
\end{aligned}
\end{equation}
where
\begin{equation}
\rho_{\max}
=C\int_{\mathbb R^{d_v}}(f_{n-1}+M_{n-1})\dvv.
\end{equation}
Hence, $\rho\leq\rho_{\max}$ implies
$\rho(G(U))\leq\rho_{\max}$.

Analogously, exploiting the non-negativity of the kinetic
energy weight $\tfrac12|\vv |^2$, we obtain
\begin{equation}
\mathcal E_{\mathrm{kin}}(G(U))
\leq \inf_{\vv} w(U,\vv)\mathcal E_{\max}
+\bigl(1-\inf_{\vv} w(U,\vv)\bigr)\mathcal E_{\mathrm{kin}},
\end{equation}
where
\begin{equation}
\mathcal E_{\max}
=C\int_{\R^{d_v}}
\frac{|\vv|^2}{2}(f_{n-1}+M_{n-1})\dvv.
\end{equation}
Thus, $\mathcal E_{\mathrm{kin}}\leq\mathcal E_{\max}$
implies $\mathcal E_{\mathrm{kin}}(G(U))
\leq\mathcal E_{\max}$.
The momentum is consequently bounded by
\begin{equation}
|j|^2\leq 2\rho\mathcal E_{\mathrm{kin}}
\leq 2\rho_{\max}\mathcal E_{\max}.
\end{equation}
To establish positive lower bounds on density and pressure, we define 
$g(\vv)=\min\{f_{n-1}(\vv),M_{n-1}(\vv)\}$. By the assumptions on $f_{n-1}$ and 
$M_{n-1}$, the function $g$ has positive density $\rho(g)$ and positive 
pressure $p(g)$. Using $q+c_0=w$ and $c_1=1-w$, we obtain
\begin{equation}
qf_{n-1}+c_0M_{n-1}+c_1M(U;\vv)
\geq 
\inf_v w(U,\vv)\,g(\vv) 
+\bigl(1-\sup_{\vv} w(U,\vv)\bigr)M(U;\vv).
\end{equation}
Integrating over velocity yields
\begin{equation}
\rho(G(U))
\geq \inf_{\vv} w(U,\vv)\rho(g)
+\bigl(1-\sup_{\vv} w(U,\vv)\bigr)\rho.
\end{equation}
Since $\sup_{\vv} w(U,\vv)\leq C\inf_{\vv} w(U,\vv)$,
the choice
\begin{equation}
\rho_{\min}=\frac{\rho(g)}{C}>0
\end{equation}
ensures that $\rho\geq\rho_{\min}$ implies $\rho(G(U))\geq\rho_{\min}$.
Furthermore, the pressure associated with a non-negative
distribution $h$ can be expressed as
\begin{equation}
p(h)=\frac{1}{d_v}\min_{a\in\R^{d_v}}
\int_{\R^{d_v}}|\vv-a|^2h(\vv)\dvv.
\end{equation}
Consequently, the above pointwise lower bound implies
\begin{equation}
p(G(U))
\geq \inf_v w(U,v)p(g)
+\bigl(1-\sup_v w(U,v)\bigr)p(U).
\end{equation}
Analogously to the density estimate, choosing $p_{\min}=\frac{p(g)}{C}>0$
ensures that $p(U)\geq p_{\min}$ implies $p(G(U))\geq p_{\min}$. We now define 
the set
\begin{equation}
\mathcal K=
\left\{
U:
\rho_{\min}\leq\rho\leq\rho_{\max},\quad
\mathcal E_{\mathrm{kin}}\leq\mathcal E_{\max},\quad
p(U)\geq p_{\min}
\right\}.
\end{equation}
This set is non-empty, as it contains the moment vector associated with 
$f_{n-1}$. It is closed and bounded, and hence compact. Furthermore, it is 
convex since $|j|^2/\rho$ is convex for $\rho>0$ and, consequently, $p(U)$ is 
concave. On $\mathcal K$, both density and temperature are bounded
away from zero, since
\begin{equation}
\rho\geq\rho_{\min}>0,
\qquad
T=\frac{p(U)}{\rho}
\geq\frac{p_{\min}}{\rho_{\max}}>0.
\end{equation}
Consequently, the collision frequency
$\nu(U)=\rho T^{1-\omega}/\mu_{\mathrm{ref}}$ is continuous and bounded on 
$\mathcal K$ for any $\omega\in\R$. Since the Maxwellian parameters are 
uniformly bounded, continuity of $G$ follows by dominated convergence. 
Moreover, the above estimates establish that $G:\mathcal K\longrightarrow\mathcal K$ and therefore Brouwer's fixed-point theorem 
guarantees the existence of a fixed point $U^*\in\mathcal K$, which is an
admissible solution of \eqref{eq:avgsystem}.
\end{proof}

\begin{lemma}
\label{lemma:uniqueness_trapezoidal_frequency}
Let the assumptions of Lemma \ref{lemma:existence_trapezoidal_frequency} hold,
let $0\leq\omega\leq1$ and let $\nu_{\min}$ and $\nu_{\max}$ denote the infimum
and supremum of $\nu(t_{n-1},\cdot)$. Then the nonlinear moment system
\eqref{eq:avgsystem} admits exactly one admissible solution provided that
\begin{equation}\label{eq:avg_uniqueness}
\Delta t\left(\nu_{\max}-\nu_{\min}\right)\leq8\kappa_\omega
\qquad\text{or}\qquad
\frac{\nu_{\max}-\nu_{\min}}{\nu_{\max}+\nu_{\min}}\leq\kappa_\omega,
\end{equation}
where
\begin{equation}
\kappa_\omega=\frac{\sqrt{2d_v}}{d_v+2}\,\min\{\omega,1-\omega\}.
\end{equation}
\end{lemma}
\begin{proof}
By Lemma \ref{lemma:existence_trapezoidal_frequency} a solution exists, so only
uniqueness has to be shown. As for the right-endpoint approximation, we first
reduce the system to a scalar equation for the collision frequency. Fix $x$ and
let $f_{n-1}$ and $M_{n-1}$ be defined as in the previous proof. For a trial
collision frequency $\widehat\nu>0$ we introduce
\begin{equation}
z(v)=\frac{\Delta t}{2}
\left[\nu(t_{n-1},x-\Delta t\,v)+\widehat\nu\right].
\end{equation}
If $\nu(t_n,x)$ is replaced by $\widehat\nu$, the coefficients of $f_{n-1}$,
$M_{n-1}$ and $M(U;\cdot)$ in \eqref{eq:avg-coeff-form} read
\begin{equation}
e^{-z},
\qquad
\frac{1-e^{-z}}{z}-e^{-z}
\qquad\text{and}\qquad
1-\frac{1-e^{-z}}{z}.
\end{equation}
Let $V$ denote the space spanned by $1$, $|v|^2$ and the components of $v$.
Since the three coefficients add up to one, a moment vector $U$ solves
\eqref{eq:avgsystem} if and only if $\widehat\nu=\nu(U)$ and
$\widehat M=M(U;\cdot)$ satisfy
\begin{equation}\label{eq:avg_frozen}
\int_{\mathbb R^{d_v}}\phi\,\frac{1-e^{-z}}{z}\,\widehat M\dv
=\int_{\mathbb R^{d_v}}\phi
\left[e^{-z}f_{n-1}
+\left(\frac{1-e^{-z}}{z}-e^{-z}\right)M_{n-1}\right]dv
\end{equation}
for all $\phi\in V$.

In the right-endpoint approximation, the trial moments are given explicitly by
\eqref{eq:exp_trial_moments}. Here, they are only defined implicitly as the
moments of $\widehat M$ in \eqref{eq:avg_frozen}. We therefore first verify that
for every fixed $\widehat\nu$, which at this point does not have to be the
collision frequency of $\widehat M$, equation \eqref{eq:avg_frozen} determines a
unique Maxwellian $\widehat M$, which depends smoothly on $\widehat\nu$. The
trial moments are then well-defined and differentiable functions of
$\widehat\nu$.

Existence of $\widehat M$ follows from the proof of Lemma
\ref{lemma:existence_trapezoidal_frequency}, which remains valid if $\nu(U)$ is
replaced by the constant $\widehat\nu$ in the coefficients. If $\widehat M_1$
and $\widehat M_2$ both satisfy \eqref{eq:avg_frozen} for the same
$\widehat\nu$, we may choose $\phi=\log(\widehat M_1/\widehat M_2)\in V$ and
obtain
\begin{equation}
\int_{\mathbb R^{d_v}}\frac{1-e^{-z}}{z}\,
\big(\widehat M_1-\widehat M_2\big)
\log\frac{\widehat M_1}{\widehat M_2}\dv=0.
\end{equation}
As the integrand is non-negative, it follows that $\widehat M_1=\widehat M_2$.
In particular, two different solutions of \eqref{eq:avgsystem} cannot have the
same collision frequency. Finally, $\widehat M$ depends smoothly on
$\widehat\nu$ by the implicit function theorem, because the bilinear form
$(\phi,\chi)\mapsto\int\phi\,\chi\,\frac{1-e^{-z}}{z}\,\widehat M\dv$ is
positive definite on $V$.

Let $\widehat\rho(\widehat\nu)$, $\widehat u(\widehat\nu)$ and
$\widehat T(\widehat\nu)$ denote the density, bulk velocity and temperature of
$\widehat M$. As in \eqref{eq:exp_residual}, the trial collision frequency
$\widehat\nu$ yields a solution of \eqref{eq:avgsystem} if and only if it
coincides with the collision frequency calculated from these trial moments,
i.\,e.,
\begin{equation}\label{eq:avg_scalar}
\widehat\nu
=\frac{\widehat\rho(\widehat\nu)\,\widehat T(\widehat\nu)^{1-\omega}}{\muref}.
\end{equation}
Since $\widehat\nu$ determines $\widehat M$ and therefore all moments, it is
sufficient to show that \eqref{eq:avg_scalar} has at most one solution.
Equivalently to \eqref{eq:avg_scalar}, we have
$\widehat\rho(\widehat\nu)\,\widehat T(\widehat\nu)^{1-\omega}/\widehat\nu
=\muref$. If the left-hand side is strictly decreasing in $\widehat\nu$, it
attains the value $\muref$ at most once and uniqueness follows. This is the case
if its logarithmic derivative is negative, i.\,e.,
\begin{equation}\label{eq:avg_monotone}
\widehat\nu\,\partial_{\widehat\nu}
\log\big(\widehat\rho\,\widehat T^{1-\omega}\big)<1
\qquad\text{for all }\widehat\nu>0.
\end{equation}

To compute this derivative, we use that the density $\widehat\rho$ and the
pressure $\widehat\rho\,\widehat T$ are moments of $\widehat M$. Writing
$\widehat\rho\,\widehat T^{1-\omega}
=\widehat\rho^{\,\omega}(\widehat\rho\,\widehat T)^{1-\omega}$, we obtain
\begin{equation}\label{eq:avg_logderivative}
\partial_{\widehat\nu}\log\big(\widehat\rho\,\widehat T^{1-\omega}\big)
=\frac{1}{\widehat\rho}\int_{\mathbb R^{d_v}}
\left(\omega+(1-\omega)\frac{|v-\widehat u|^2}{d_v\widehat T}\right)
\partial_{\widehat\nu}\widehat M\dv.
\end{equation}
Let $P\in V$ be the unique polynomial satisfying
\begin{equation}\label{eq:avg_P}
\int_{\mathbb R^{d_v}}\phi\,P\,\frac{1-e^{-z}}{z}\,\widehat M\dv
=\int_{\mathbb R^{d_v}}\phi
\left(\omega+(1-\omega)\frac{|v-\widehat u|^2}{d_v\widehat T}\right)
\widehat M\dv
\qquad\text{for all }\phi\in V.
\end{equation}
Since $\partial_{\widehat\nu}\widehat M
=\widehat M\,\partial_{\widehat\nu}\log\widehat M$ with
$\partial_{\widehat\nu}\log\widehat M\in V$, we may choose
$\phi=\partial_{\widehat\nu}\log\widehat M$ in \eqref{eq:avg_P}, such that
\eqref{eq:avg_logderivative} becomes
\begin{equation}
\widehat\rho\,
\partial_{\widehat\nu}\log\big(\widehat\rho\,\widehat T^{1-\omega}\big)
=\int_{\mathbb R^{d_v}}P\,\frac{1-e^{-z}}{z}\,
\partial_{\widehat\nu}\widehat M\dv.
\end{equation}
Let $\zeta=\tfrac{\Delta t}{2}\widehat\nu$. We then have that
$\widehat\nu\,\partial_{\widehat\nu}z=\zeta$. Differentiating
\eqref{eq:avg_frozen} for the fixed test function $\phi=P$ then yields
\begin{equation}\label{eq:avg_derivative}
\begin{aligned}
\widehat\rho\,\widehat\nu\,
\partial_{\widehat\nu}\log\big(\widehat\rho\,\widehat T^{1-\omega}\big)
=\int_{\mathbb R^{d_v}}P\,\zeta
\bigg[
&f_{n-1}\,\partial_ze^{-z}
+M_{n-1}\,\partial_z\!\left(\frac{1-e^{-z}}{z}-e^{-z}\right)\\
&-\widehat M\,\partial_z\frac{1-e^{-z}}{z}
\bigg]\dv,
\end{aligned}
\end{equation}
while choosing $\phi=1$ in \eqref{eq:avg_P} and $\phi=P$ in
\eqref{eq:avg_frozen} gives
\begin{equation}\label{eq:avg_density}
\widehat\rho
=\int_{\mathbb R^{d_v}}P\,\frac{1-e^{-z}}{z}\,\widehat M\dv
=\int_{\mathbb R^{d_v}}P
\left[e^{-z}f_{n-1}
+\left(\frac{1-e^{-z}}{z}-e^{-z}\right)M_{n-1}\right]dv.
\end{equation}

We now compare the coefficients in \eqref{eq:avg_derivative} and
\eqref{eq:avg_density}. Let $\beta=\zeta/(e^\zeta-1)\in(0,1)$. We claim that for
all $z\geq\zeta$
\begin{equation}\label{eq:avg_coefficients}
\begin{aligned}
\zeta\,\partial_ze^{-z}
&<\beta\,e^{-z},\\
\zeta\,\partial_z\!\left(\frac{1-e^{-z}}{z}-e^{-z}\right)
&\leq\beta\left(\frac{1-e^{-z}}{z}-e^{-z}\right),\\
-\zeta\,\partial_z\frac{1-e^{-z}}{z}
&\leq(1-\beta)\,\frac{1-e^{-z}}{z}.
\end{aligned}
\end{equation}
The first inequality holds because its left-hand side is negative. The second
one follows from $\zeta/(e^z-1)\leq\beta$ (since $z\geq\zeta$) and
\begin{equation}
\frac{1}{e^z-1}\left(\frac{1-e^{-z}}{z}-e^{-z}\right)
-\partial_z\!\left(\frac{1-e^{-z}}{z}-e^{-z}\right)
=\frac{4\sinh^2(z/2)-z^2}{z^2(e^z-1)}\geq0.
\end{equation}
For the third one we compute
\begin{equation}
-\partial_z\frac{1-e^{-z}}{z}
=\left(\frac1z-\frac1{e^z-1}\right)\frac{1-e^{-z}}{z}.
\end{equation}
The first factor is decreasing in $z$, since its derivative is
$-1/z^2+1/(4\sinh^2(z/2))<0$, and is thus bounded by its value
$(1-\beta)/\zeta$ at $z=\zeta$. Consequently, if $P\geq0$, inserting
\eqref{eq:avg_coefficients} into \eqref{eq:avg_derivative} and using
\eqref{eq:avg_density} gives
\begin{equation}
\widehat\rho\,\widehat\nu\,
\partial_{\widehat\nu}\log\big(\widehat\rho\,\widehat T^{1-\omega}\big)
<\beta\,\widehat\rho+(1-\beta)\,\widehat\rho
=\widehat\rho,
\end{equation}
which is \eqref{eq:avg_monotone}. The inequality is strict, since $f_{n-1}$ does
not vanish identically and $P$, which is non-zero by \eqref{eq:avg_density}, is
positive almost everywhere.

It remains to show that \eqref{eq:avg_uniqueness} implies $P\geq0$. Let
$z_-=\tfrac{\Delta t}{2}(\nu_{\min}+\widehat\nu)$ and
$z_+=\tfrac{\Delta t}{2}(\nu_{\max}+\widehat\nu)$, so that $z_-\leq z\leq z_+$.
Since $1/(1-e^{-z})$ and $z\,e^{-z/2}/(1-e^{-z})=(z/2)/\sinh(z/2)$ are both
decreasing in $z$, we have
\begin{equation}\label{eq:avg_ratio}
\frac{z_+}{1-e^{-z_+}}
\leq\min\left\{\frac{z_+}{z_-},\,e^{(z_+-z_-)/2}\right\}
\frac{z_-}{1-e^{-z_-}}
\leq\frac{1+\kappa_\omega}{1-\kappa_\omega}\,\frac{z_-}{1-e^{-z_-}}.
\end{equation}
For the last step, note that the first condition in \eqref{eq:avg_uniqueness}
yields $e^{(z_+-z_-)/2}\leq e^{2\kappa_\omega}
\leq(1+\kappa_\omega)/(1-\kappa_\omega)$, while the second one yields
$z_+/z_-\leq\nu_{\max}/\nu_{\min}\leq(1+\kappa_\omega)/(1-\kappa_\omega)$.

We now set $y=(v-\widehat u)/\widehat T^{1/2}$. The polynomials
$1,y_1,\ldots,y_{d_v}$ and $(|y|^2-d_v)/\sqrt{2d_v}$ form an orthonormal basis of
$V$ with respect to the inner product
$\widehat\rho^{\,-1}\int\phi\,\chi\,\widehat M\dv$, and their squares add up to
\begin{equation}
1+|y|^2+\frac{(|y|^2-d_v)^2}{2d_v}
=\frac{d_v+2}{2}+\frac{|y|^4}{2d_v}
\leq\frac{d_v+2}{2}\left(1+\frac{|y|^2}{d_v}\right)^2.
\end{equation}
In this basis, \eqref{eq:avg_P} is a linear system for the coefficients of $P$.
Its right-hand side consists of the coefficients of
$\omega+(1-\omega)|y|^2/d_v$, the squares of which add up to
$1+2(1-\omega)^2/d_v\leq(d_v+2)/d_v$. Its matrix has the entries
$\widehat\rho^{\,-1}\int\phi\,\chi\,\frac{1-e^{-z}}{z}\,\widehat M\dv$, where
$\phi$ and $\chi$ run through the basis, and is thus symmetric. Its Rayleigh
quotient for the coefficients of a non-zero $\phi\in V$ is a weighted average of
$(1-e^{-z})/z$. Since this function is decreasing in $z$ and
$z_-\leq z\leq z_+$, we have
\begin{equation}
\frac{1-e^{-z_+}}{z_+}
\leq\frac{\int\phi^2\,\frac{1-e^{-z}}{z}\,\widehat M\dv}
{\int\phi^2\,\widehat M\dv}
\leq\frac{1-e^{-z_-}}{z_-}.
\end{equation}
Therefore, all eigenvalues of the matrix lie between these two bounds. The
eigenvalues of the inverse matrix lie between the reciprocal values
$z_-/(1-e^{-z_-})$ and $z_+/(1-e^{-z_+})$. They thus deviate from the mean of
these two values by at most half of their difference. Hence, $P$ equals this mean
times $\omega+(1-\omega)|y|^2/d_v$ plus a remainder, which is the scalar product
of its coefficients with the basis polynomials. Applying the Cauchy--Schwarz
inequality to this scalar product and using the two sums of squares above yields
\begin{equation}
\begin{aligned}
2P
&\geq\left(\frac{z_+}{1-e^{-z_+}}+\frac{z_-}{1-e^{-z_-}}\right)
\left(\omega+(1-\omega)\frac{|y|^2}{d_v}\right)\\
&\qquad-\left(\frac{z_+}{1-e^{-z_+}}-\frac{z_-}{1-e^{-z_-}}\right)
\frac{d_v+2}{\sqrt{2d_v}}\left(1+\frac{|y|^2}{d_v}\right)\\
&\geq\left[(1+\kappa_\omega)\frac{z_-}{1-e^{-z_-}}
-(1-\kappa_\omega)\frac{z_+}{1-e^{-z_+}}\right]
\frac{d_v+2}{\sqrt{2d_v}}\left(1+\frac{|y|^2}{d_v}\right)
\geq0.
\end{aligned}
\end{equation}
Here, the second step uses
$\omega+(1-\omega)|y|^2/d_v\geq\min\{\omega,1-\omega\}\,(1+|y|^2/d_v)$ and the
definition of $\kappa_\omega$, and the last step uses \eqref{eq:avg_ratio}. This
completes the proof.
\end{proof}

\begin{remark}[Time step choice for trapezoidal frequency approximation]
While Lemma \ref{lemma:existence_trapezoidal_frequency} guarantees that a
solution exists for every $\Delta t>0$, Lemma
\ref{lemma:uniqueness_trapezoidal_frequency} ensures its uniqueness as long as
the collision frequency at the previous time step does not vary too strongly.
Condition \eqref{eq:avg_uniqueness} depends only on $\nu(t_{n-1},\cdot)$ and can
therefore be checked before solving the nonlinear system. We distinguish
two cases:
\begin{itemize}
\item[(a)] If the relative variation of $\nu(t_{n-1},\cdot)$ is at most
$\kappa_\omega$, the solution is unique for every $\Delta t>0$, as for the right
endpoint approximation. For hard spheres, $\omega=\tfrac12$, and $d_v\leq3$ this
is the case if $\nu_{\max}\leq1.6\,\nu_{\min}$. For a constant collision
frequency it holds for all $0\leq\omega\leq1$.
\item[(b)] Otherwise, the time step has to resolve the variation of the
collision frequency, but not the collision frequency itself. For hard spheres
and $d_v\leq3$, the condition $\Delta t\,(\nu_{\max}-\nu_{\min})\leq1.8$ is
sufficient.
\end{itemize}
Note that condition \eqref{eq:avg_uniqueness} is sufficient but not necessary.
Furthermore, $\kappa_\omega$ vanishes for $\omega\to0$ and $\omega\to1$, such
that for Maxwell molecules, $\omega=1$, only a constant $\nu(t_{n-1},\cdot)$ is
covered. Our numerical experiments, see section \ref{sec:num_tests}, show no
perceivable difference in well-posedness between the trapezoidal frequency and
right endpoint approximation for the considered benchmark cases.
\end{remark}

Finally, in algorithm \ref{alg:nufi_bgk_trapezoidal_frequency} we summarize
NuFI with the trapezoidal collision-frequency approximation.

\begin{algorithm}[h!]
\caption{NuFI-BGK with trapezoidal collision-frequency approximation}
\label{alg:nufi_bgk_trapezoidal_frequency}
\begin{algorithmic}[1]
\Require Initial distribution $f_0$, time step $\Delta t$
and number of time steps $N$.
\State Compute and store the initial moments $\rho(0)$,
$\uu(0)$ and $T(0)$.
\For{$n=1,\ldots,N$}
    \For{each spatial grid point $\xx$}
        \State Reconstruct $f^{n-1}(\xx-\Delta t\vv,\vv)$
        at the velocity quadrature nodes using
        \eqref{eq:avg-coeff-form} recursively.
        \State Evaluate $M(t_{n-1},\xx-\Delta t\vv,\vv)$
        and $\nu(t_{n-1},\xx-\Delta t\vv)$.
        \State Compute the moment vectors $R(\xx)$ and $S(\xx)$
        using \eqref{eq:trapexp-RS}.
        \State Initialize the moment vector with the moments of
        the transported distribution.
        \Repeat
            \State Compute the collision frequency and Maxwellian
            from the current moment iterate.
            \State Evaluate the coefficient $c_1$ at the velocity
            quadrature nodes.
            \State Update the moment vector using
            the right-hand side of \eqref{eq:avgsystem}.
        \Until{the prescribed convergence tolerance is reached}
        \State Recover $\rho(t_n,\xx)$, $\uu(t_n,\xx)$
        and $T(t_n,\xx)$.
    \EndFor
    \State Store $\rho(t_n)$, $\uu(t_n)$ and $T(t_n)$.
\EndFor
\end{algorithmic}
\end{algorithm}

\section{NuFI for BGK collisions with electromagnetic forces}

The extension to the electromagnetic case consists of coupling the previously 
derived collision discretizations with the 2nd order Hamiltonian splitting 
variant of NuFI-HAM, see section \ref{sec:nufi_vlasov_maxwell_collisionless},
where the electromagnetic field update is performed using the
symmetric composition of the three NuFI-HAM subflows,
\begin{equation}
\HamE(\Delta t/2)
\longrightarrow \HamB(\Delta t/2)
\longrightarrow \Hamf(\Delta t)
\longrightarrow \HamB(\Delta t/2)
\longrightarrow \HamE(\Delta t/2),
\end{equation}
where $\HamE$, $\HamB$ and $\Hamf$ denote the electric acceleration, magnetic 
rotation and free-transport subflows, including their respective contributions 
to Maxwell's equations. At each time step, we first compute the electromagnetic 
fields and subsequently solve the BGK moment equations along the resulting 
numerical characteristics.

Although collisions are neglected during this field update, the resulting 
fields remain second-order consistent with the collisional evolution. To 
establish second-order consistency of the field update, we consider the 
collisional and collisionless evolutions starting from the same state at 
$t_{n-1}$. By Maxwell's equations,
\begin{equation}
\partial_t E=\nabla_x\times B-J,
\qquad
\partial_t B=-\nabla_x\times E,
\end{equation}
their first time derivatives coincide at $t_{n-1}$.
Differentiating once more yields
\begin{equation}
\partial_t^2 E
=\nabla_x\times\partial_t B-\partial_t J,
\qquad
\partial_t^2 B=-\nabla_x\times\partial_t E.
\end{equation}
Taking the first velocity moment of the Vlasov--BGK equation
and exploiting conservation of momentum by the species-wise
BGK collision operator, we obtain
\begin{equation}
\partial_t J=
-\sum_\alpha q_\alpha\nabla_x\cdot
\int_{\mathbb R^{d_v}}v\otimes v\,f^\alpha\,dv 
+\sum_\alpha\frac{q_\alpha^2}{m_\alpha}
\left(\rho^\alpha E+j^\alpha\times B\right).
\end{equation}
Since the distributions and electromagnetic fields coincide
at $t_{n-1}$, so do $\partial_t J$ and, consequently, the
second time derivatives of the fields. By Taylor expansion,
the collisional and collisionless electromagnetic fields
therefore differ by $\mathcal O(\Delta t^3)$ over one time
step. Hence, the second-order NuFI-HAM field update remains
second-order consistent with the collisional evolution.

Once the fields have been computed, the numerical backward
characteristics are determined by reversing the NuFI-HAM
subflows. Denoting the resulting characteristic departure
point by $(X_{n-1},V_{n-1})$, the collision discretizations
derived above carry over by replacing
\begin{equation}
(x-\Delta t\,v,v)
\quad\longrightarrow\quad
(X_{n-1},V_{n-1}).
\end{equation}
In particular, the previous distribution and Maxwellian
are evaluated at both the transported position and velocity.
Since the characteristic departure points are already known,
the nonlinear moment equations remain local in $x$ and their
algebraic structure is unchanged.

This staggered procedure avoids a coupled nonlinear solve
for the electromagnetic fields and macroscopic moments,
without introducing an additional splitting between transport
and collisions. The temporal consistency orders established
for the force-free collision discretizations are thereby
retained.
\section{Numerical Tests}
\label{sec:num_tests}

In the following section we use NuFI with the 3 presented BGK 
approximations for a number of classic benchmark cases comparing accuracy and
stability. The first 3 cases are force-free where to focus on the properties of
the BGK discretization. The final test case will also include electro-magnetic 
fields.

As a baseline we also compare to a solution computed with a
\emph{discrete velocity method} (DVM) combining a second-order finite-volume 
discretization with a minmod slope limiter and a second-order strong 
stability-preserving Runge--Kutta time integrator for the transport term. 
The transport and BGK relaxation are coupled via Strang splitting~\autocite{strang1968construction}, with the 
collision substeps integrated analytically using the exponential relaxation 
formula. For NuFI, if not stated otherwise, we are using cubic spline 
interpolation to store and evaluate the moments and fields.

\subsection{Homogeneous Relaxation}

\begin{figure}[h!]
\centering
\begin{subfigure}{0.49\textwidth}
\includegraphics[width=0.99\textwidth]{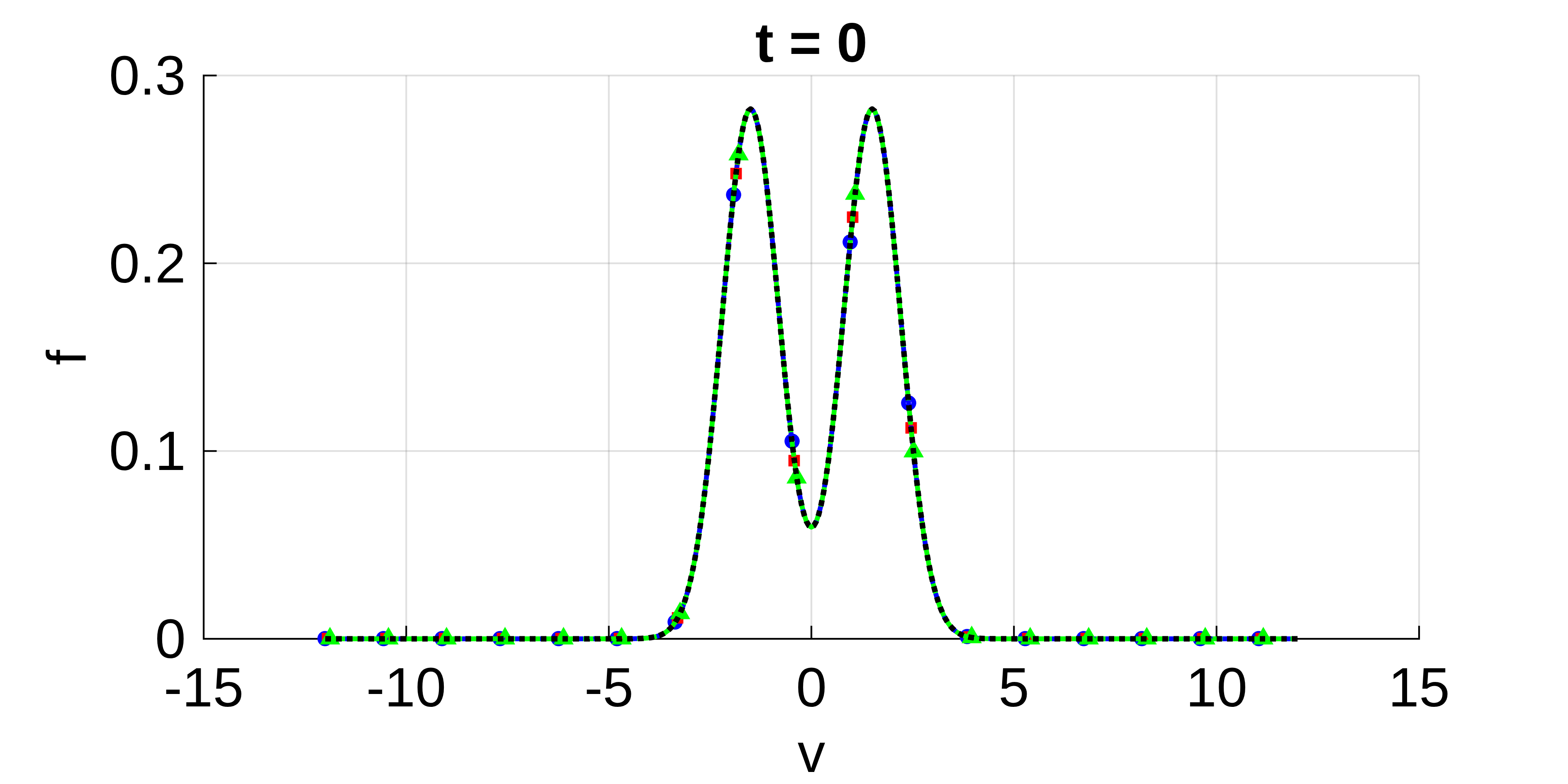}
\subcaption{ \label{fig:relaxation_distribution_t_0} }
\end{subfigure}
\begin{subfigure}{0.49\textwidth}
\includegraphics[width=0.99\textwidth]{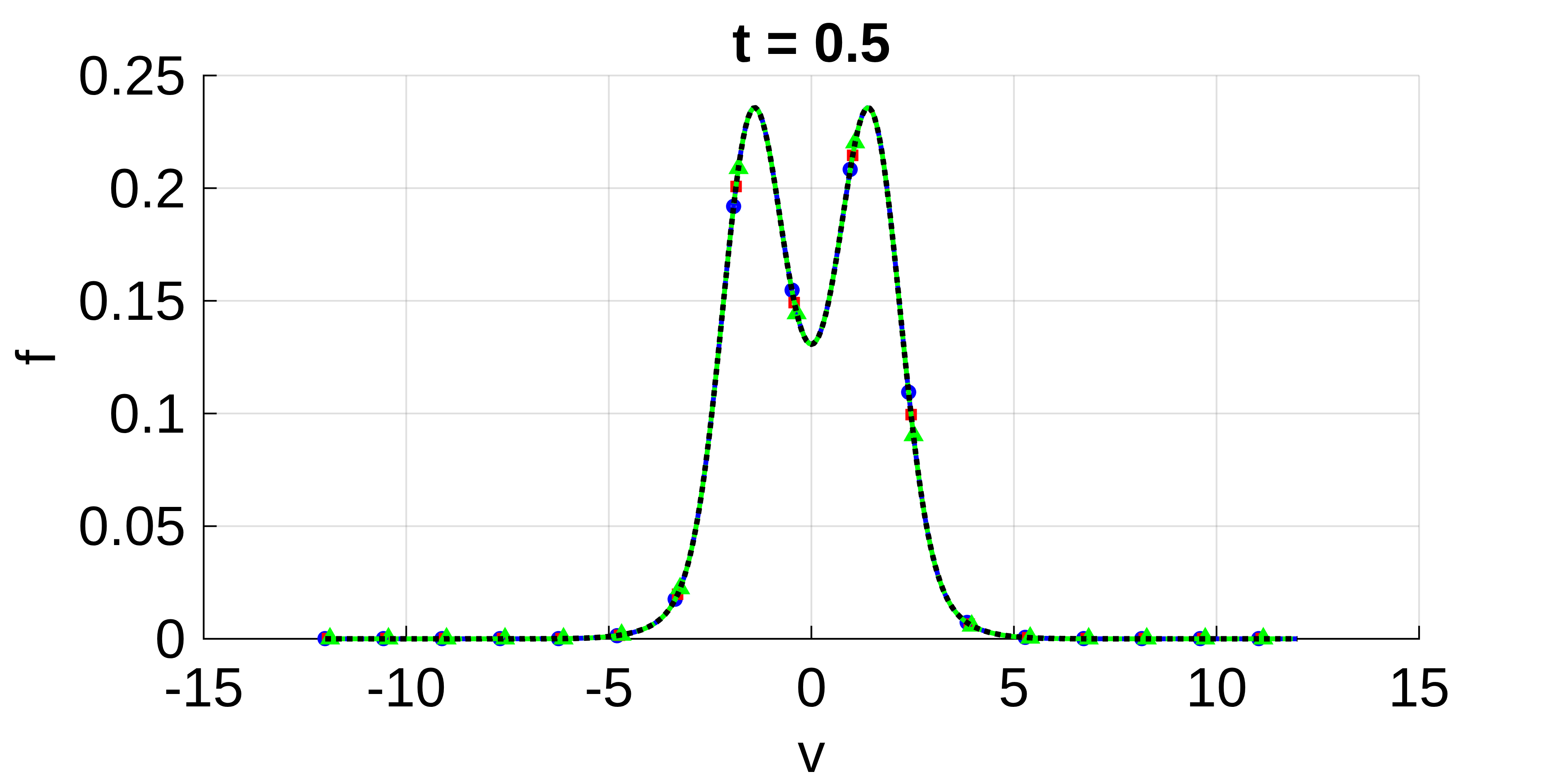}
\subcaption{ \label{fig:relaxation_distribution_t_0p5} }
\end{subfigure}
\begin{subfigure}{0.49\textwidth}
\includegraphics[width=0.99\textwidth]{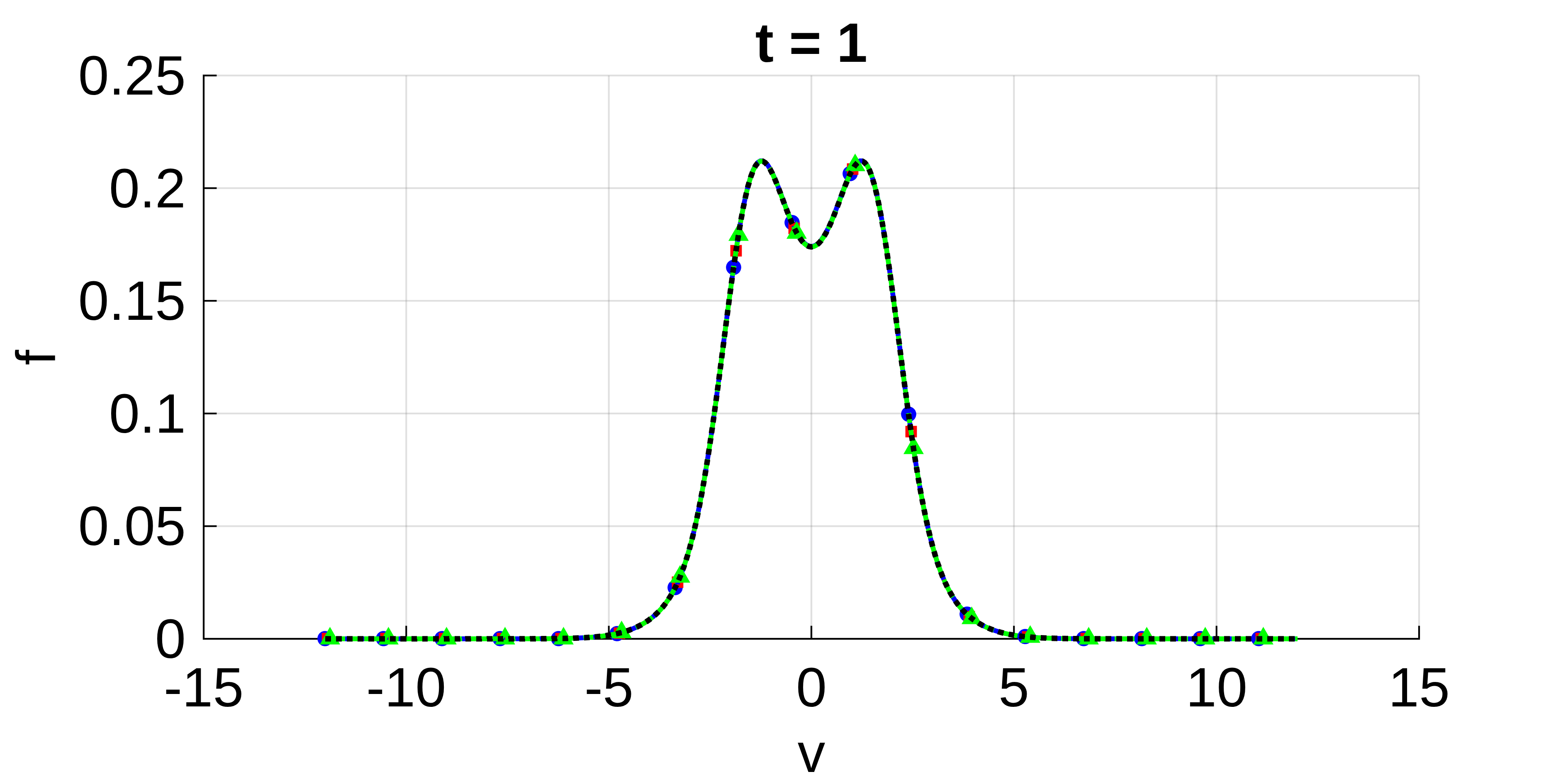}
\subcaption{ \label{fig:relaxation_distribution_t_1} }
\end{subfigure}
\begin{subfigure}{0.49\textwidth}
\includegraphics[width=0.99\textwidth]{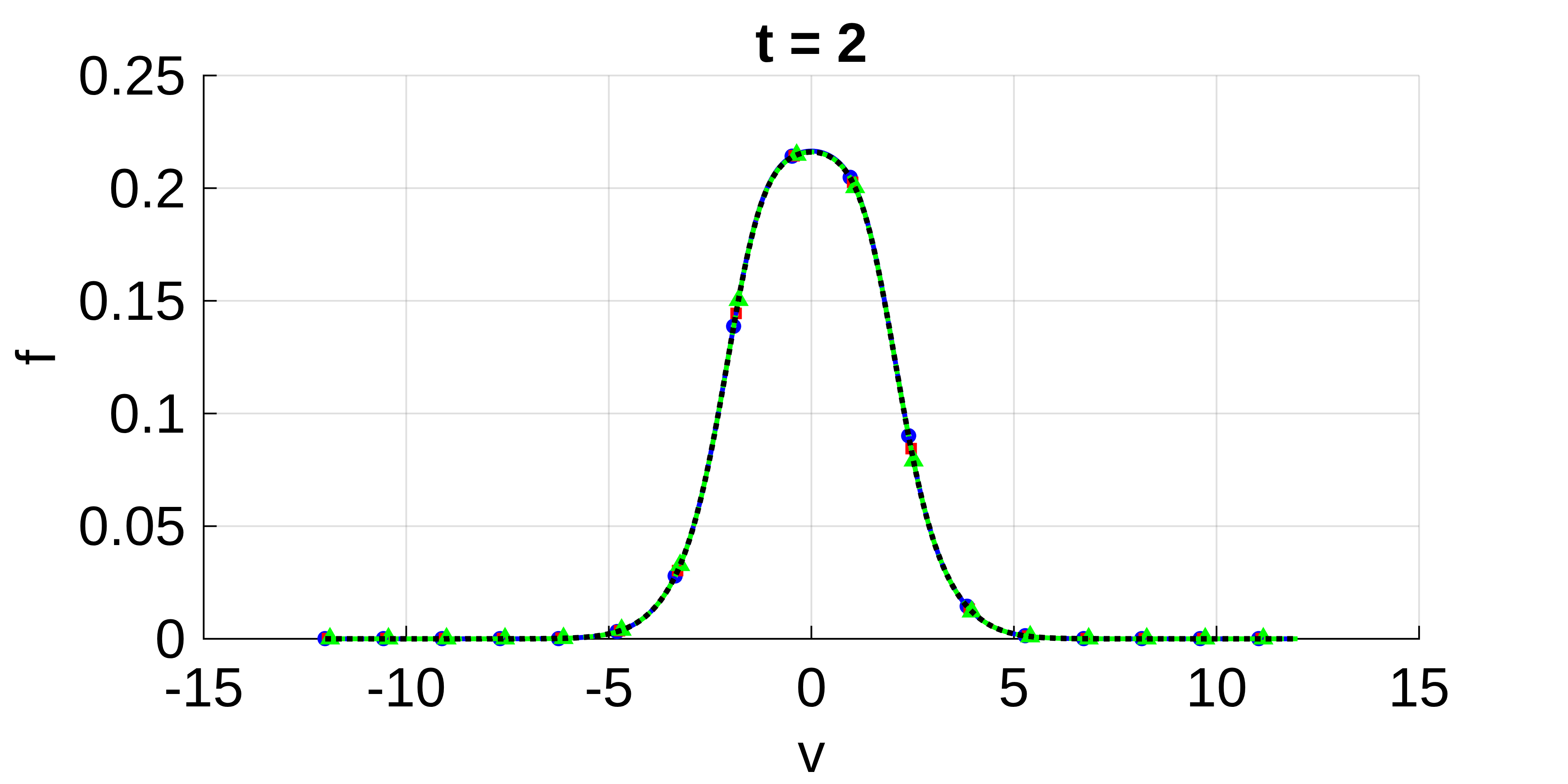}
\subcaption{ \label{fig:relaxation_distribution_t_2} }
\end{subfigure}
\begin{subfigure}{0.49\textwidth}
\includegraphics[width=0.99\textwidth]{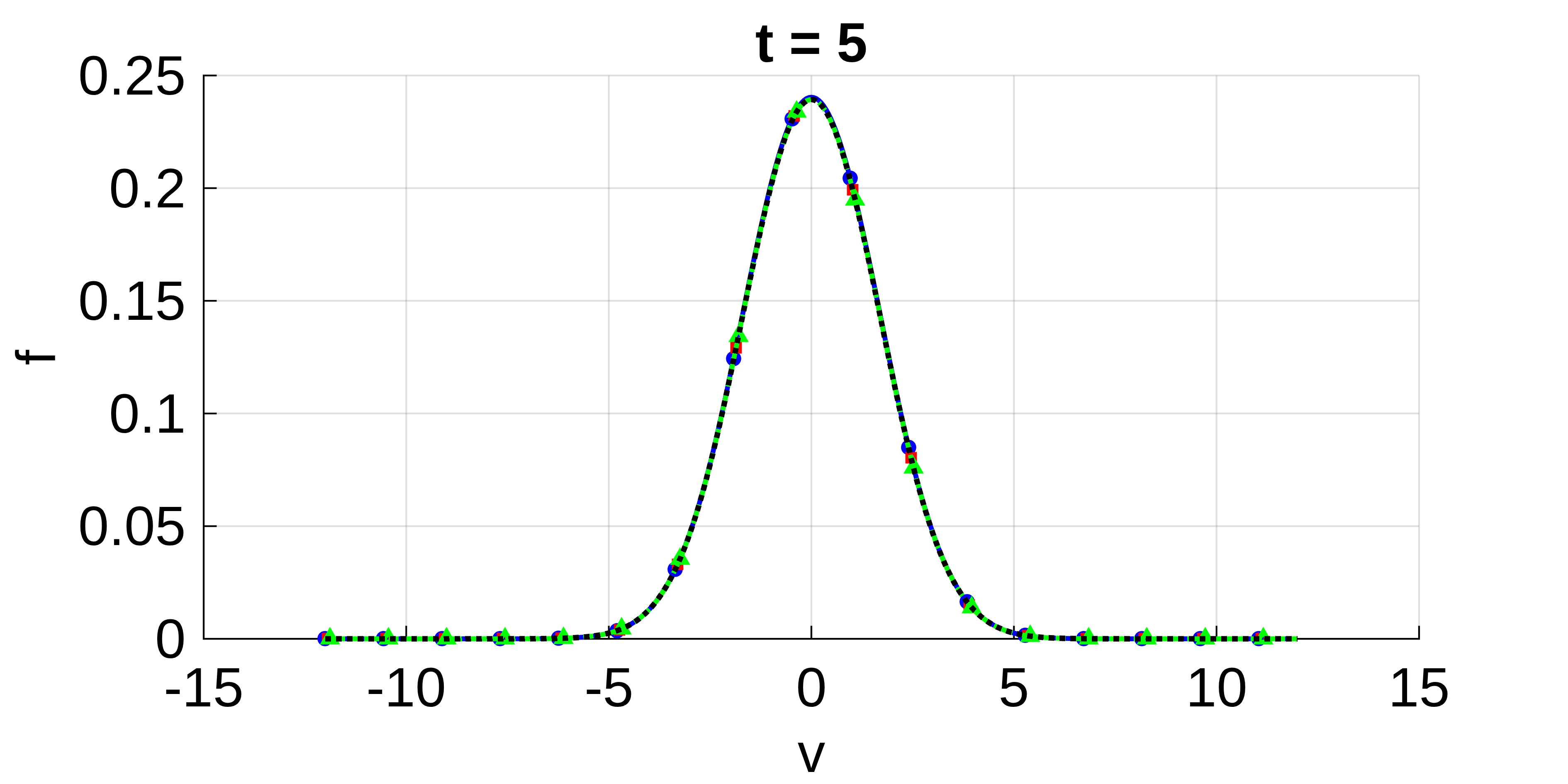}
\subcaption{ \label{fig:relaxation_distribution_t_5} }
\end{subfigure}
\begin{subfigure}{0.49\textwidth}
\includegraphics[width=0.99\textwidth]{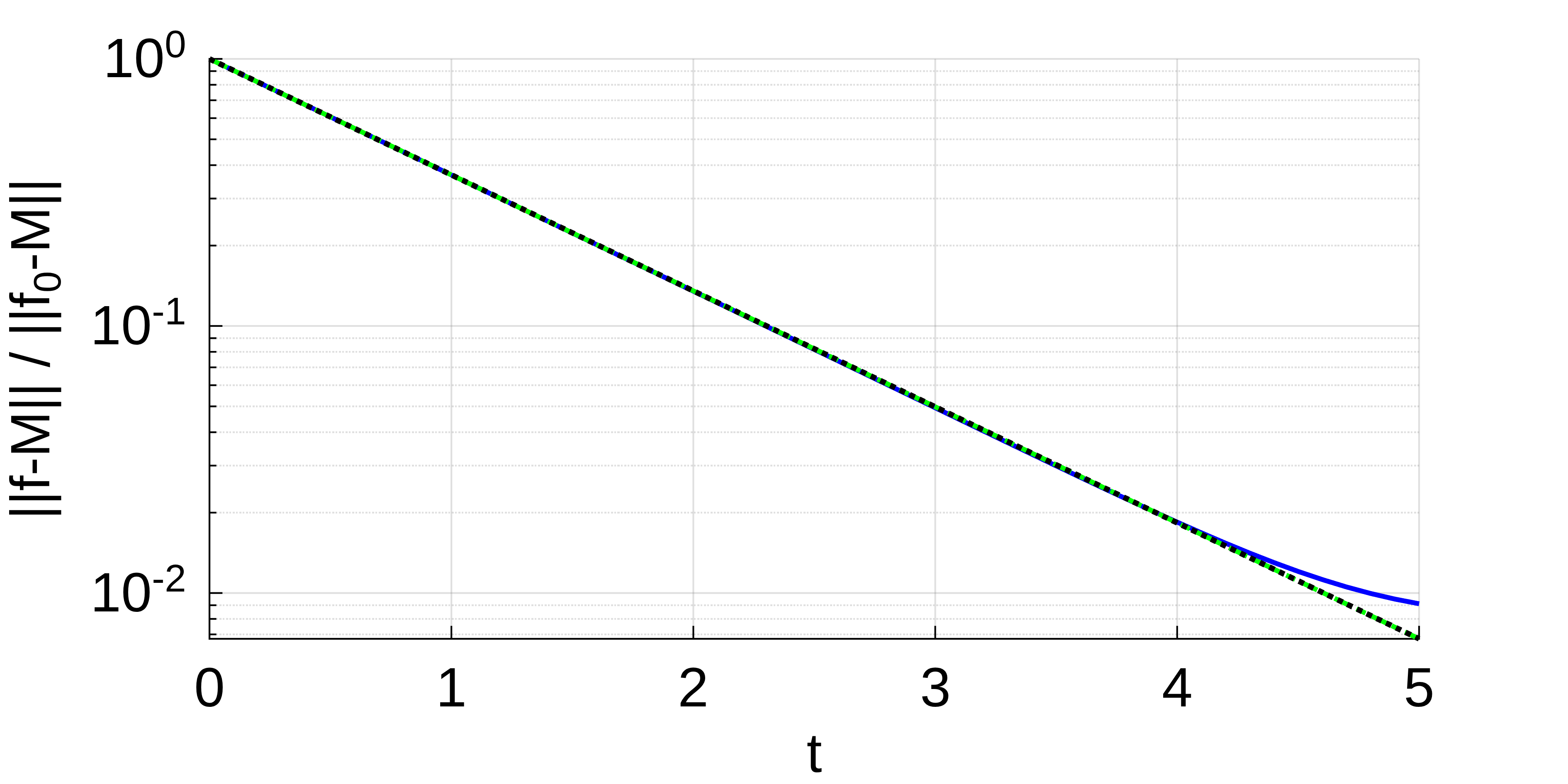}
\subcaption{ \label{fig:relaxation_rate} }
\end{subfigure}
\begin{subfigure}{0.69\textwidth}
\includegraphics[width=0.99\textwidth]{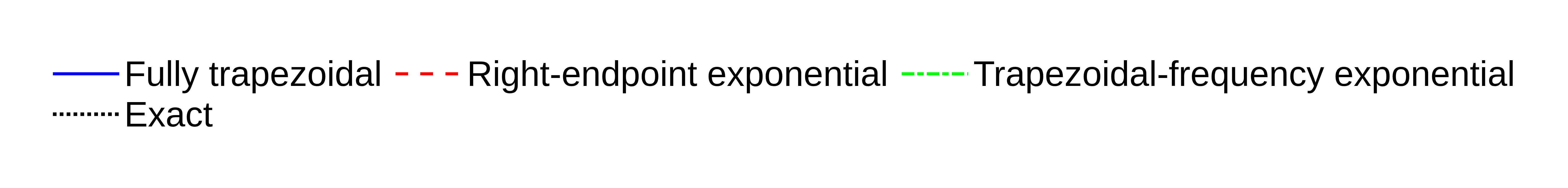}
\end{subfigure}
\caption{\label{fig:homogeneous_relaxation_distribution}
Velocity distribution function profiles at different times (a)--(d) for the spatially homogeneous relaxation case, and the corresponding relaxation rates (e) computed using various time discretizations of the BGK operator.
}
\end{figure}

The first test-case for our proposed approaches is a \emph{homogeneous 
relaxation} with a constant collision frequency and no electro-magnetic forces to 
showcase that the basic mechanism of the BGK operator is correctly represented. 
To this end we assume $\nu = 1$ and take as initial condition two counter-
streaming beams
\begin{equation}
f_0(v) = \frac{1}{2} \left( M(\rho,v-v_b,T_b) + M(\rho,v+v_b,T_b)\right),
\end{equation}
where we take $\rho=1$, $v_b = 1.5$ and $T=0.5$. As this is a force-free case
the BGK operator forces the distribution function $f$ back towards equilibrium.
We compare the 3 NuFI discretizations using fully trapezoidal, 
trapezoidal-frequency and right-end point approximation with each other and the
analytic solution of this test case. All 3 approaches used a phase-space 
resolution of $32 \times 32$ and $\Delta t = 0.1$, while we truncated the 
velocity space to $\vmax = 12$. Note that while a larger time-step is possible 
we opted for the smaller choice to improve the plot of the evolution. 
In Figure \ref{fig:homogeneous_relaxation_distribution}, we see 
that all 3 approaches are capable to qualitatively match the expected 
relaxation back to equilibrium. Only the the fully trapezoidal approach fails 
to match the exact rate after $t\approx 4.5$, when the relative deviation is 
around $1 \%$.

\begin{figure}[h!]
\centering
\begin{subfigure}{0.495\textwidth}
\includegraphics[width=0.99\textwidth]{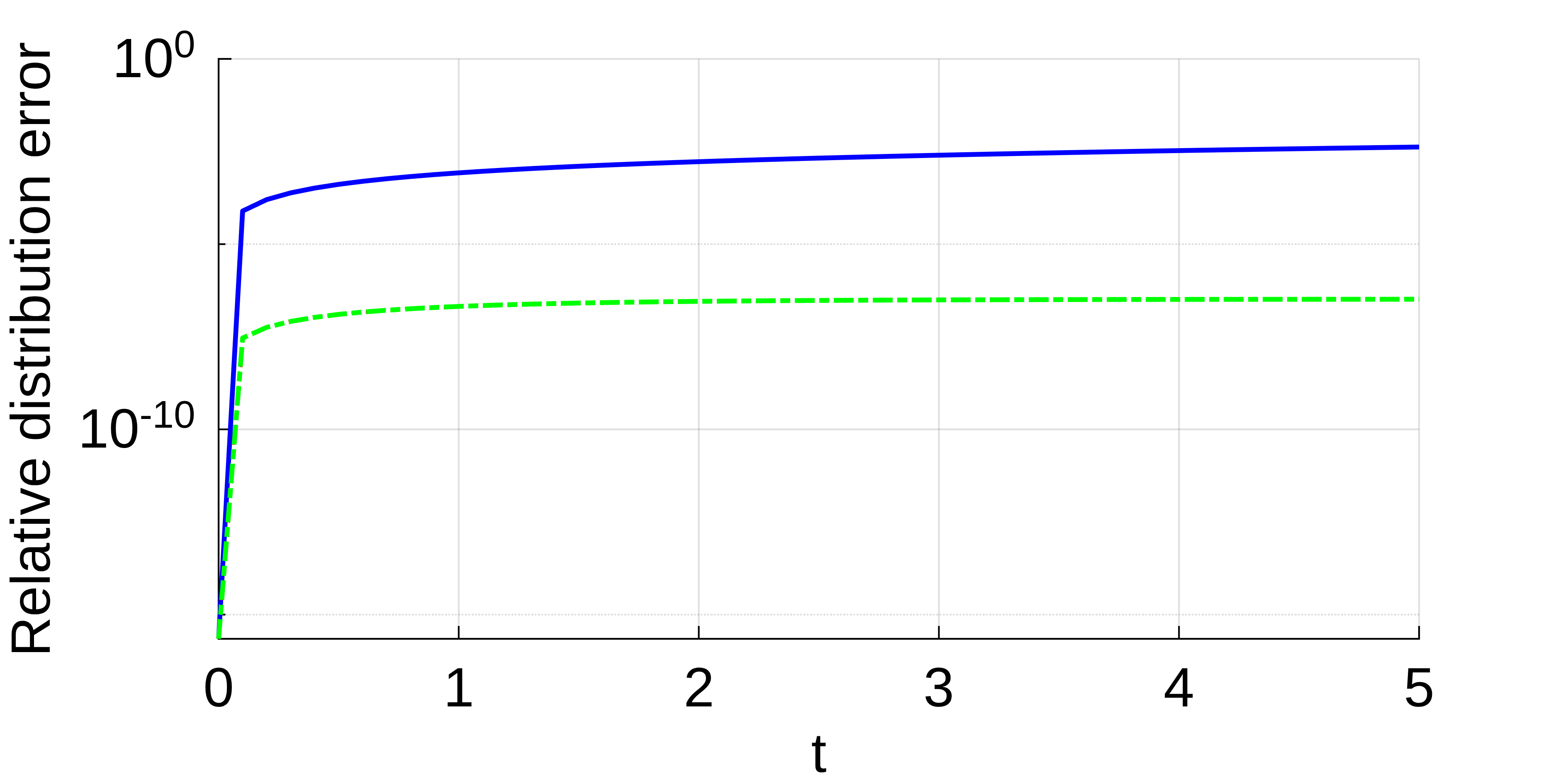}
\subcaption{ \label{fig:relaxation_distribution_error} }
\end{subfigure}
\begin{subfigure}{0.495\textwidth}
\includegraphics[width=0.99\textwidth]{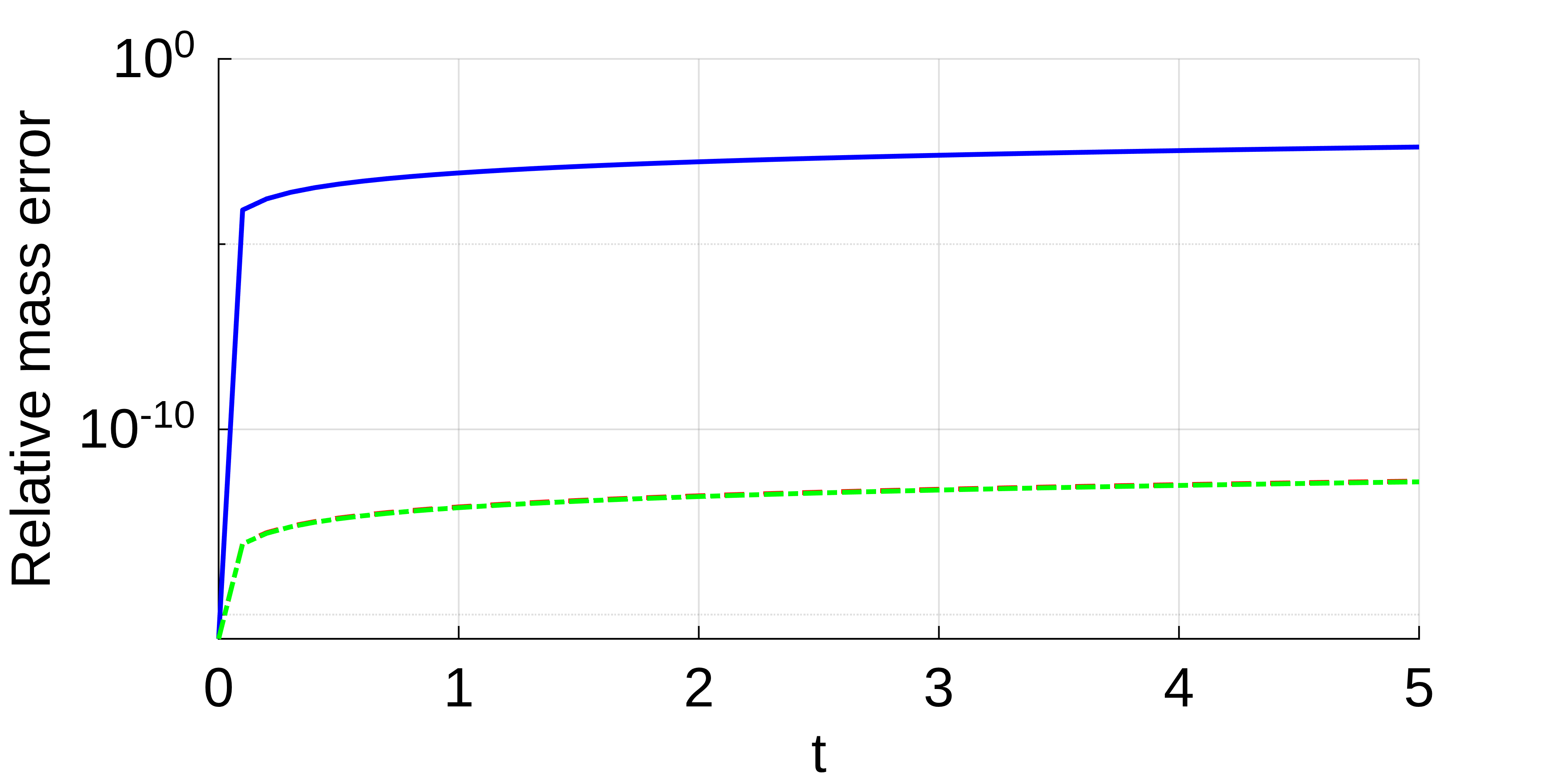}
\subcaption{ \label{fig:relaxation_mass_error} }
\end{subfigure}
\begin{subfigure}{0.495\textwidth}
\includegraphics[width=0.99\textwidth]{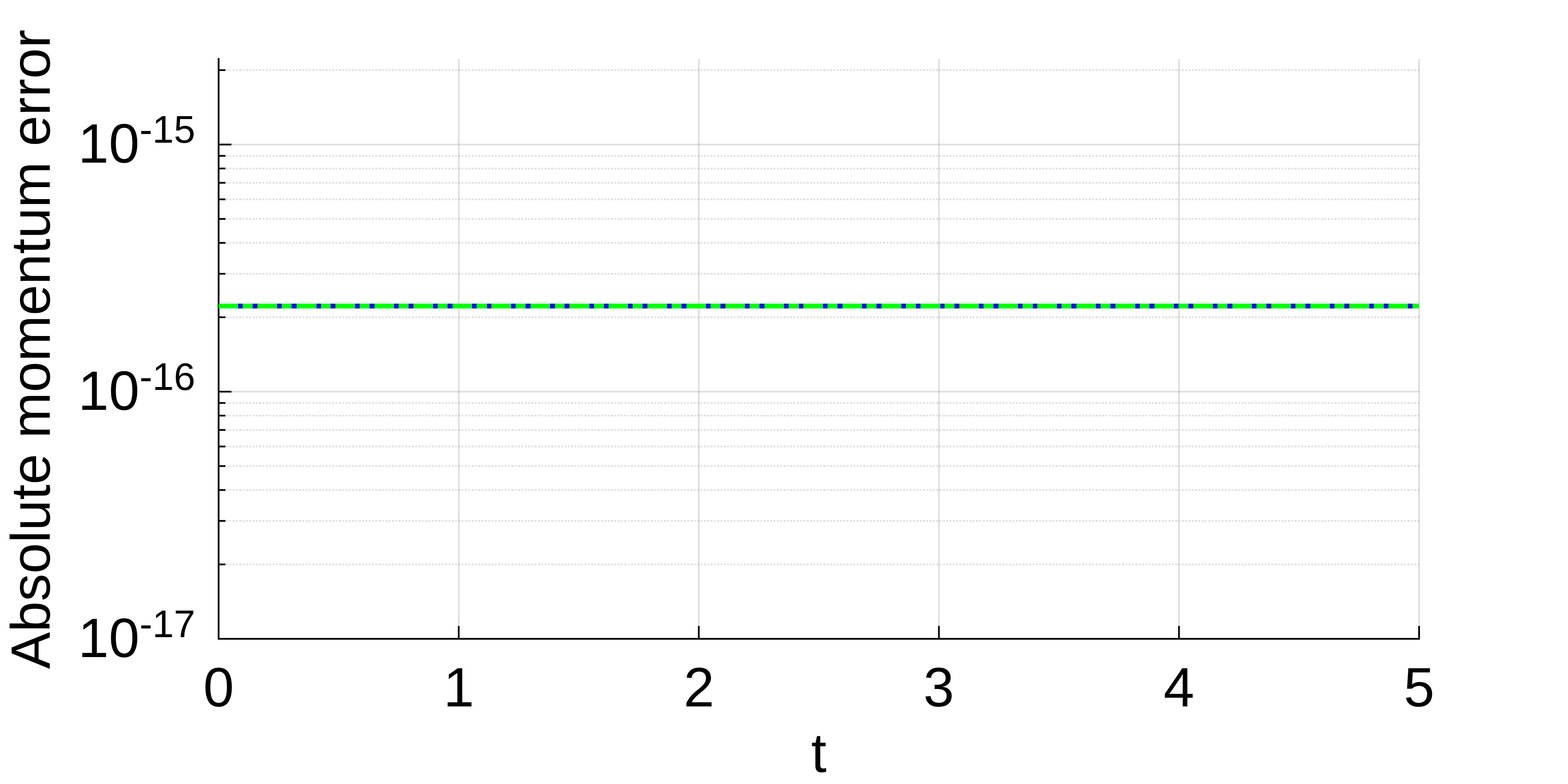}
\subcaption{ \label{fig:relaxation_momentum_error} }
\end{subfigure}
\begin{subfigure}{0.99\textwidth}
\includegraphics[width=0.99\textwidth]{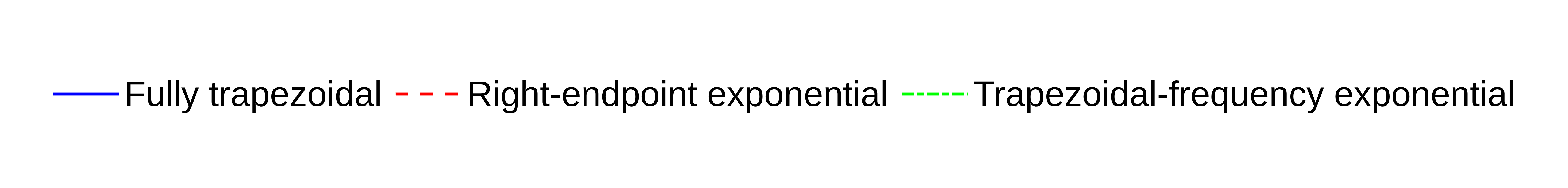}
\end{subfigure}
\caption{\label{fig:homogeneous_relaxation_errors}
Relative errors of the first moments over time for the \emph{homogeneous 
relaxtion} case compared between the different NuFI approximation approaches.
}
\end{figure}

This discrepancy between the different discretizations can be also observed 
when taking a closer look at the errors, see Figure 
\ref{fig:homogeneous_relaxation_errors}. Here we observe that while the mass 
defects and distribution errors closely agree between the trapezoidal-frequency
and right-endpoint approximation, these errors are several orders of magnitude
larger for the fully trapezoidal approximation.

\subsection{Sod Shock Tube}

Next we look at the \emph{Sod shock tube} test case.~\autocite{oblapenko2026} 
Here we let two gases with different density and temperature meet in the middle 
of the spatial domain $[0,1]$. The initial condition is
\begin{equation}
f_0(v) = \begin{cases}
M(\rho_l,v,T_l), & x < 0.5 \\
M(\rho_r,v,T_r), & x \ge 0.5 \\
\end{cases},
\end{equation}
where $\rho_l = 1$, $\rho_r = \tfrac{1}{8}$, $T_l=1$ and $T_r=\tfrac{4}{5}$. 
The boundary is set as a constant extension of the moments at the wall. The 
final time for the simulation is set to $T_{end} = 0.08$. In the following we 
again compare the three NuFI approaches with each other and, additionally, also
to a solution computed via DVM. We choose a baseline resolution of 
$128\times 128$ in phase-space for all approaches and vary the time-step for 
NuFI. Note that the time-step for DVM is restricted by a CFL condition. The 
velocity space is truncated to $\vmax = 8$. 

\begin{figure}[h!]
\centering
\begin{subfigure}{0.49\textwidth}
\includegraphics[width=0.99\textwidth]{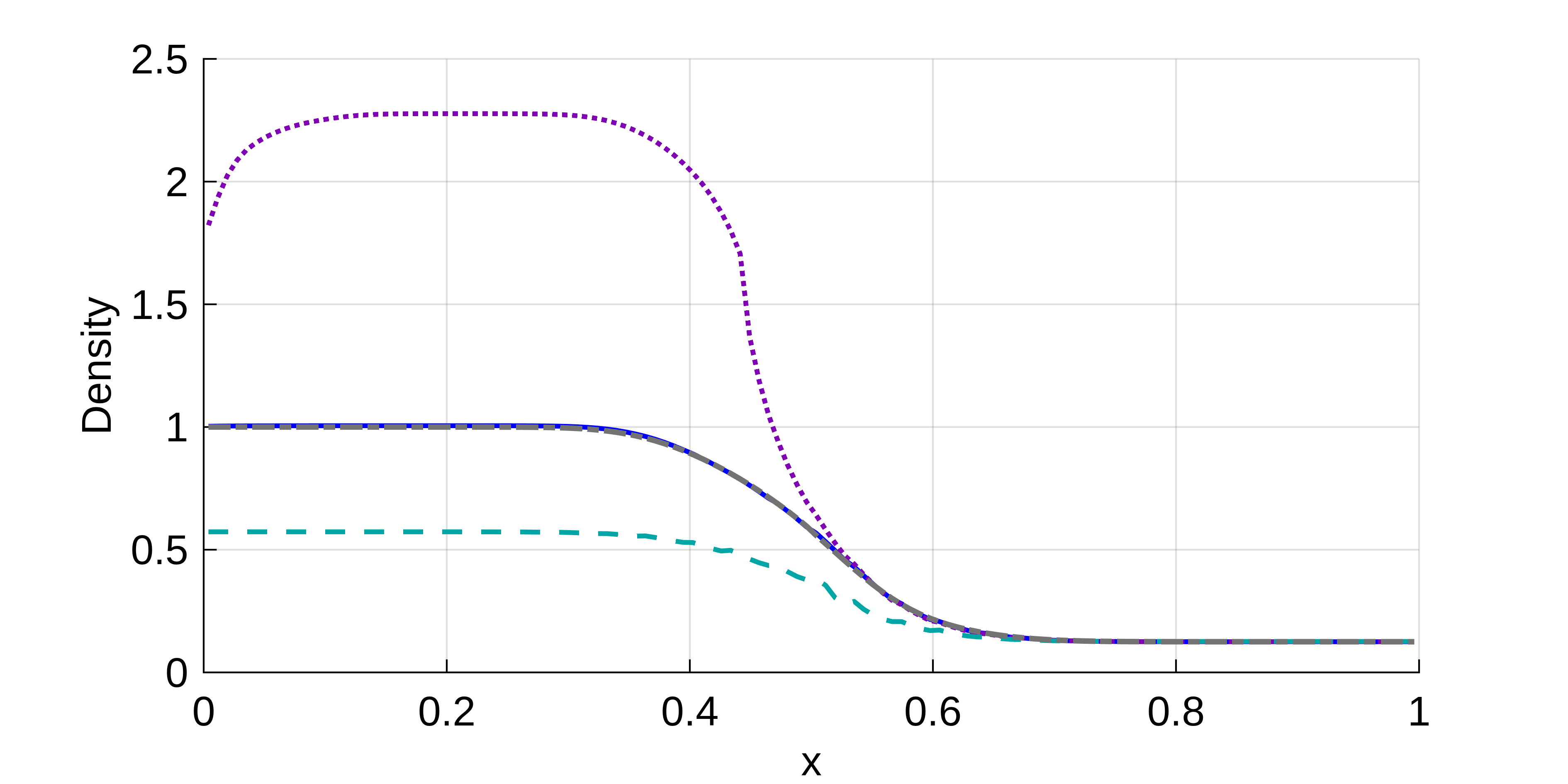}
\subcaption{
\label{fig:shock_fully_trapezoidal_density_Nx128_Nv128}
}
\end{subfigure}
\begin{subfigure}{0.49\textwidth}
\includegraphics[width=0.99\textwidth]{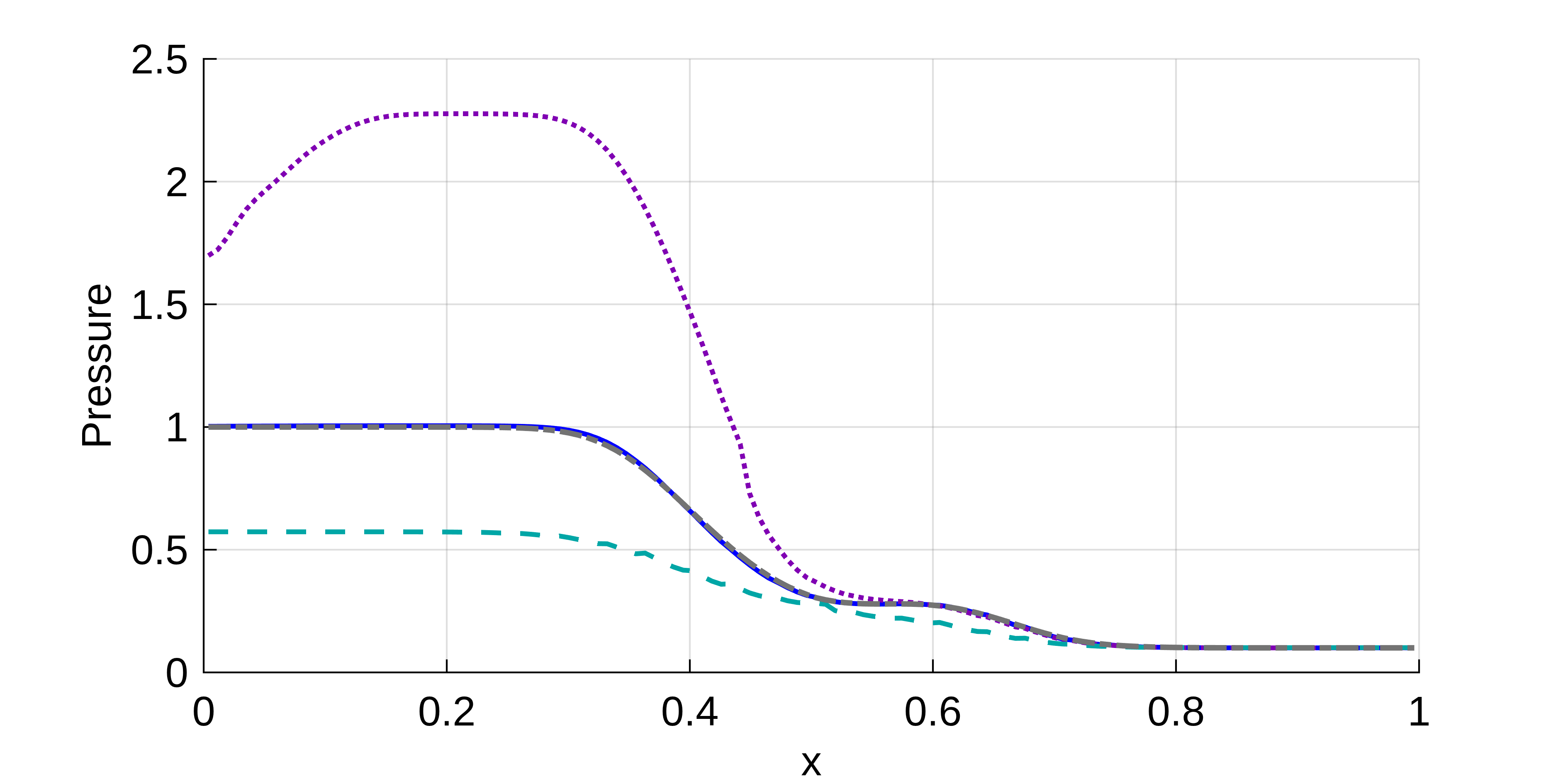}
\subcaption{
\label{fig:shock_fully_trapezoidal_pressure_Nx128_Nv128}
}
\end{subfigure}
\begin{subfigure}{0.49\textwidth}
\includegraphics[width=0.99\textwidth]{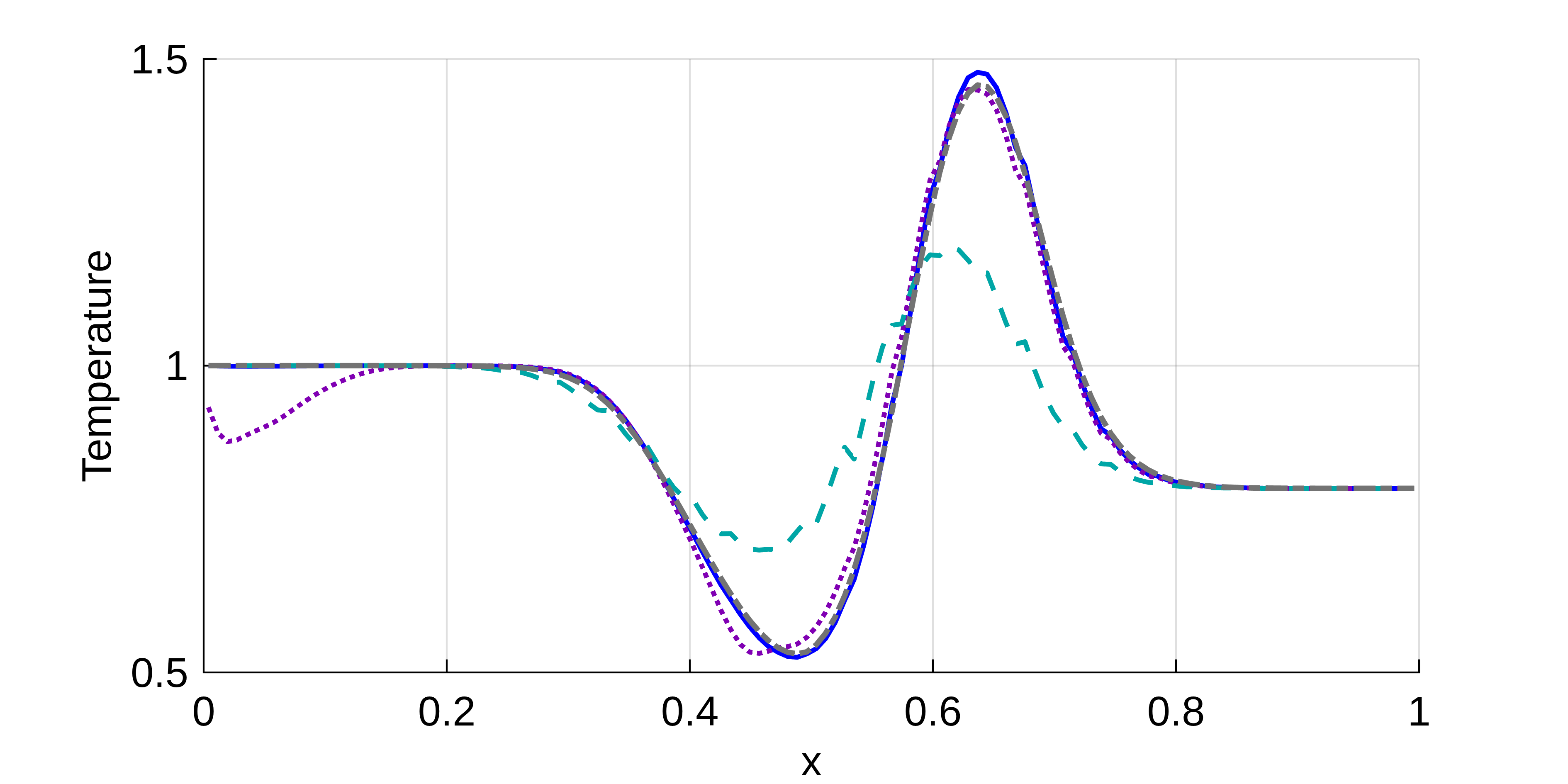}
\subcaption{
\label{fig:shock_fully_trapezoidal_temperature_Nx128_Nv128}
}
\end{subfigure}
\begin{subfigure}{0.49\textwidth}
\includegraphics[width=0.99\textwidth]{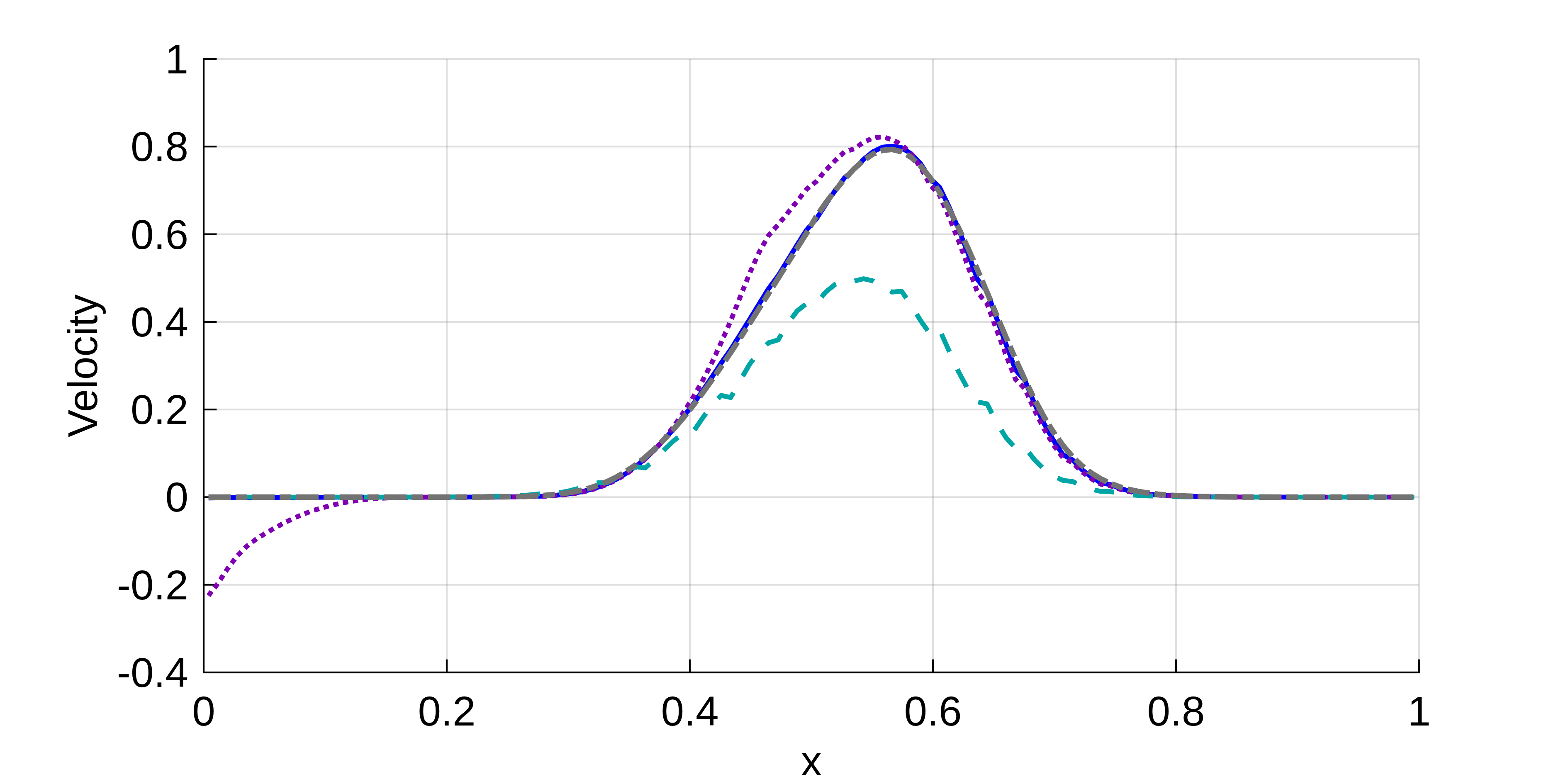}
\subcaption{
\label{fig:shock_fully_trapezoidal_velocity_Nx128_Nv128}
}
\end{subfigure}
\begin{subfigure}{0.89\textwidth}
\includegraphics[width=0.99\textwidth]{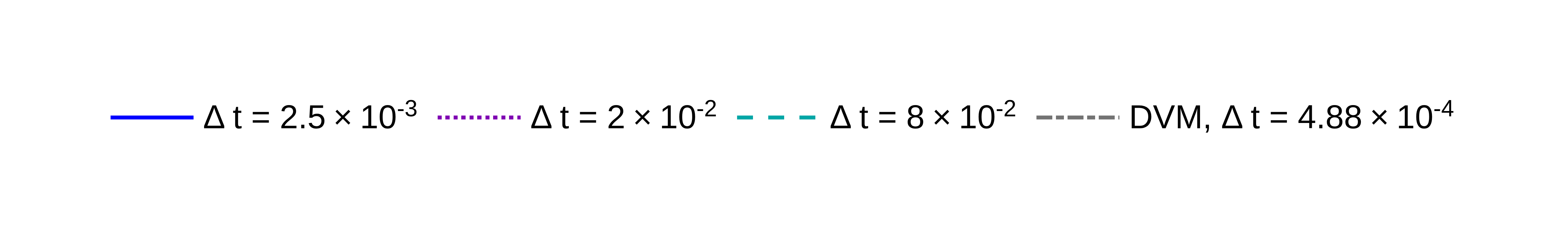}
\end{subfigure}
\caption{ \label{fig:shock_fully_trapezoidal}
Profiles of density (a), pressure (b), temperature (c), and velocity (d) for the Sod shock test case, computed at $t=T_{end}$ using the fully trapezoidal discretization with different values of the time-step.
}
\end{figure}

First we look at the results for the fully trapezoidal NuFI approximation, as 
shown on Figure \ref{fig:shock_fully_trapezoidal}. Here we observe that for 
very large time-steps, exceeding the stability condition discussed in 
Section~\ref{sec:fully_trapezoidal}, we see strong deviations from the correct 
solution. However, the two largest steps correspond 
to a total of 1 or 4 time-steps. For $\Delta t = 2.5 \cdot 10^{-3}$, which is 
still about 5 times larger than the DVM time-step, we see convergence though.

\begin{figure}[h!]
\centering
\begin{subfigure}{0.49\textwidth}
\includegraphics[width=0.99\textwidth]{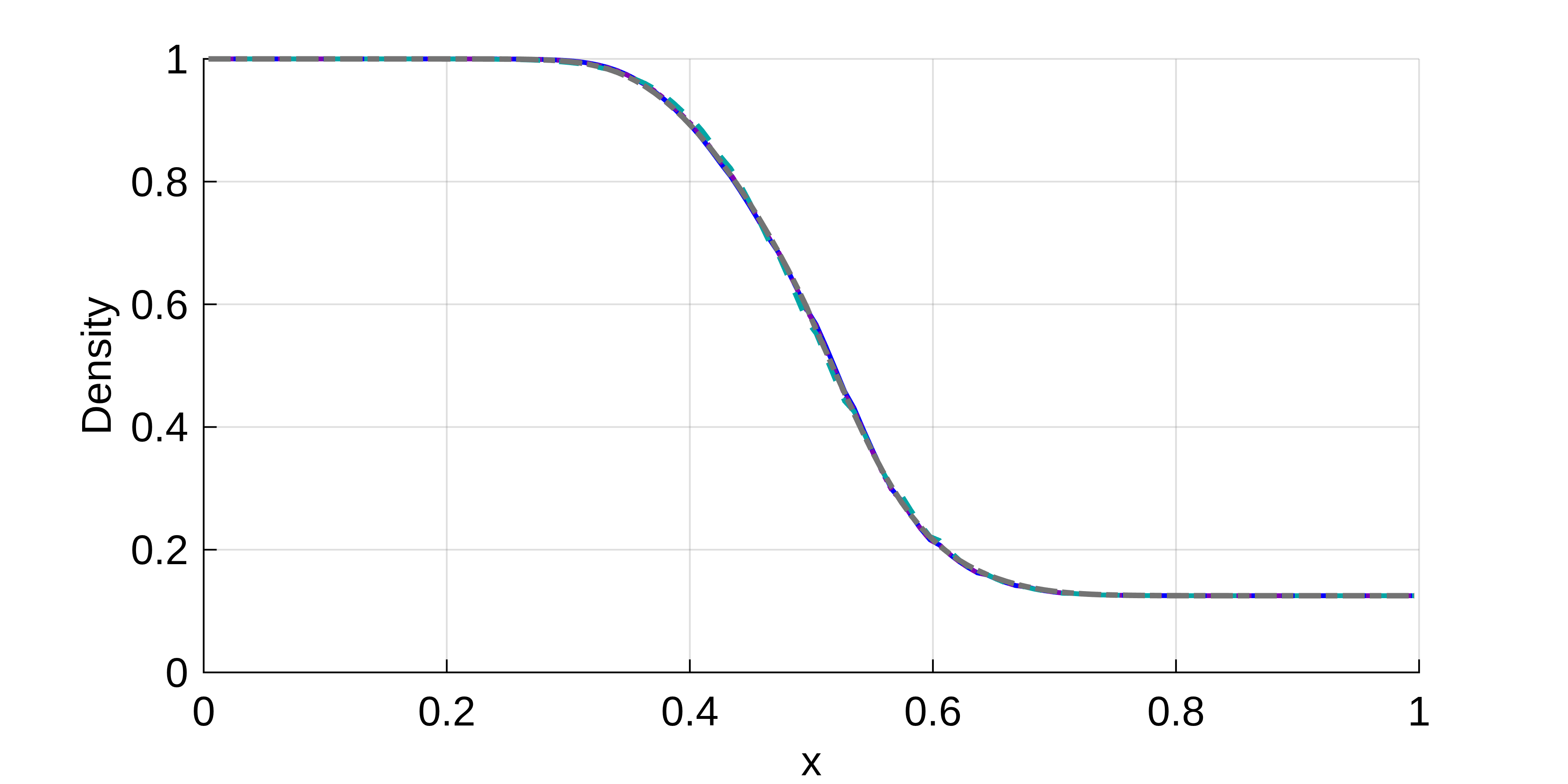}
\subcaption{
\label{fig:shock_right_endpoint_density_Nx128_Nv128}
}
\end{subfigure}
\begin{subfigure}{0.49\textwidth}
\includegraphics[width=0.99\textwidth]{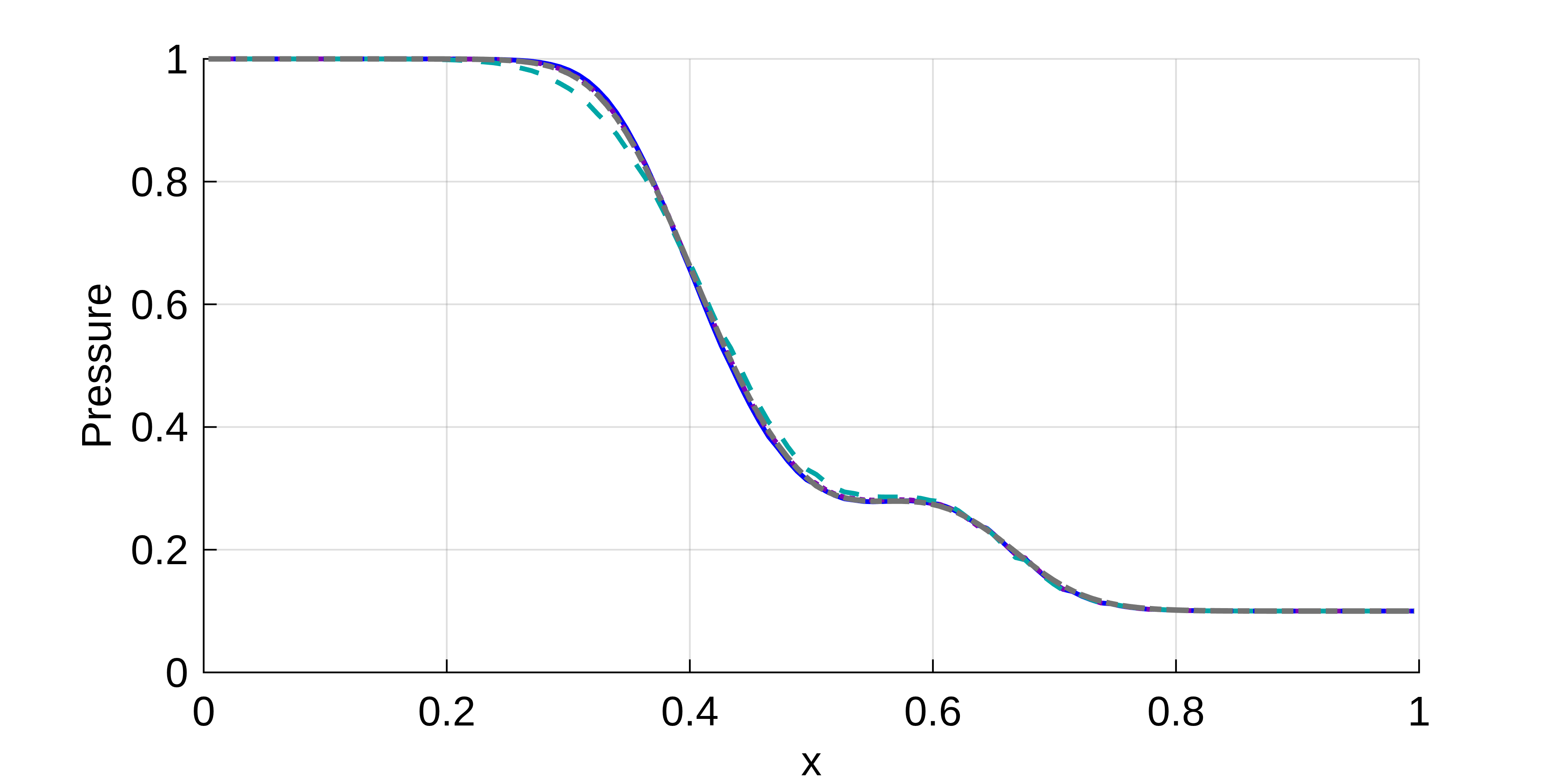}
\subcaption{
\label{fig:shock_right_endpoint_pressure_Nx128_Nv128}
}
\end{subfigure}
\begin{subfigure}{0.49\textwidth}
\includegraphics[width=0.99\textwidth]{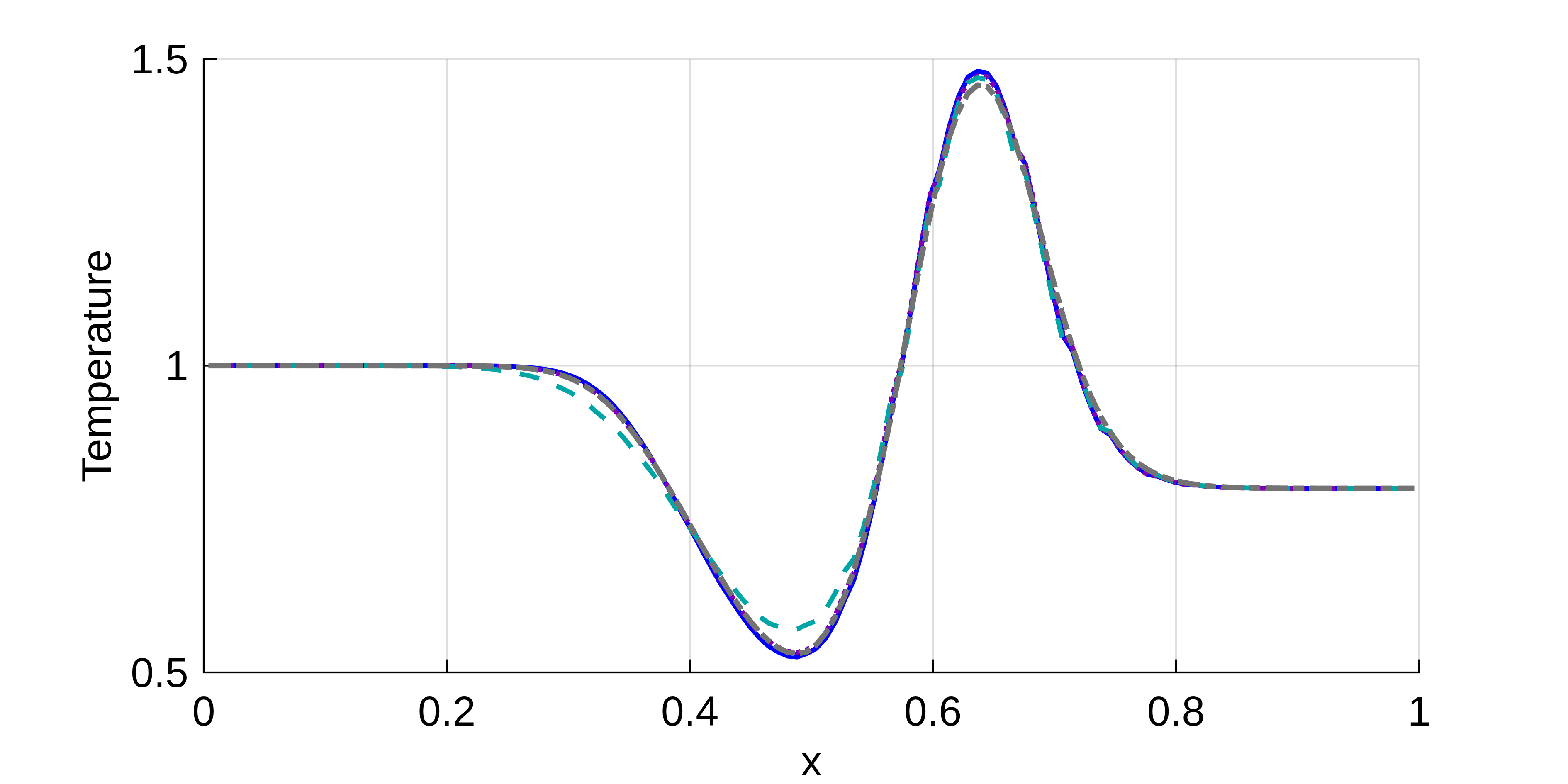}
\subcaption{
\label{fig:shock_right_endpoint_temperature_Nx128_Nv128}
}
\end{subfigure}
\begin{subfigure}{0.49\textwidth}
\includegraphics[width=0.99\textwidth]{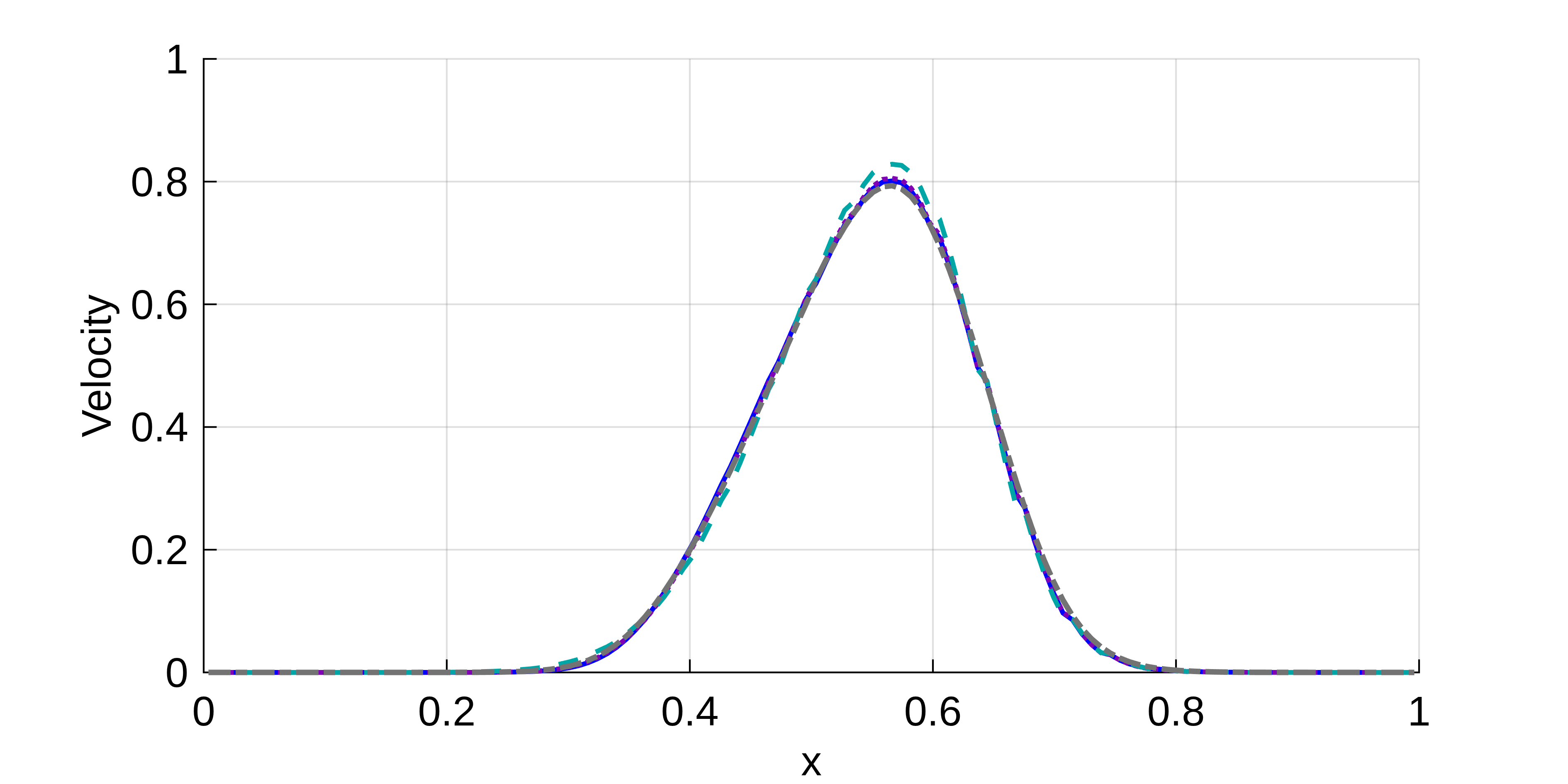}
\subcaption{
\label{fig:shock_right_endpoint_velocity_Nx128_Nv128}
}
\end{subfigure}
\begin{subfigure}{0.89\textwidth}
\includegraphics[width=0.99\textwidth]{Figures/Shock/shock_legend_time_steps_Nx128_Nv128}
\end{subfigure}
\caption{ \label{fig:shock_right_endpoint}
Profiles of density (a), pressure (b), temperature (c), and velocity (d) for the Sod shock test case, computed at $t=T_{end}$ using the right end-point discretization with different values of the time-step.
}
\end{figure}

\begin{figure}[h!]
\centering
\begin{subfigure}{0.49\textwidth}
\includegraphics[width=0.99\textwidth]{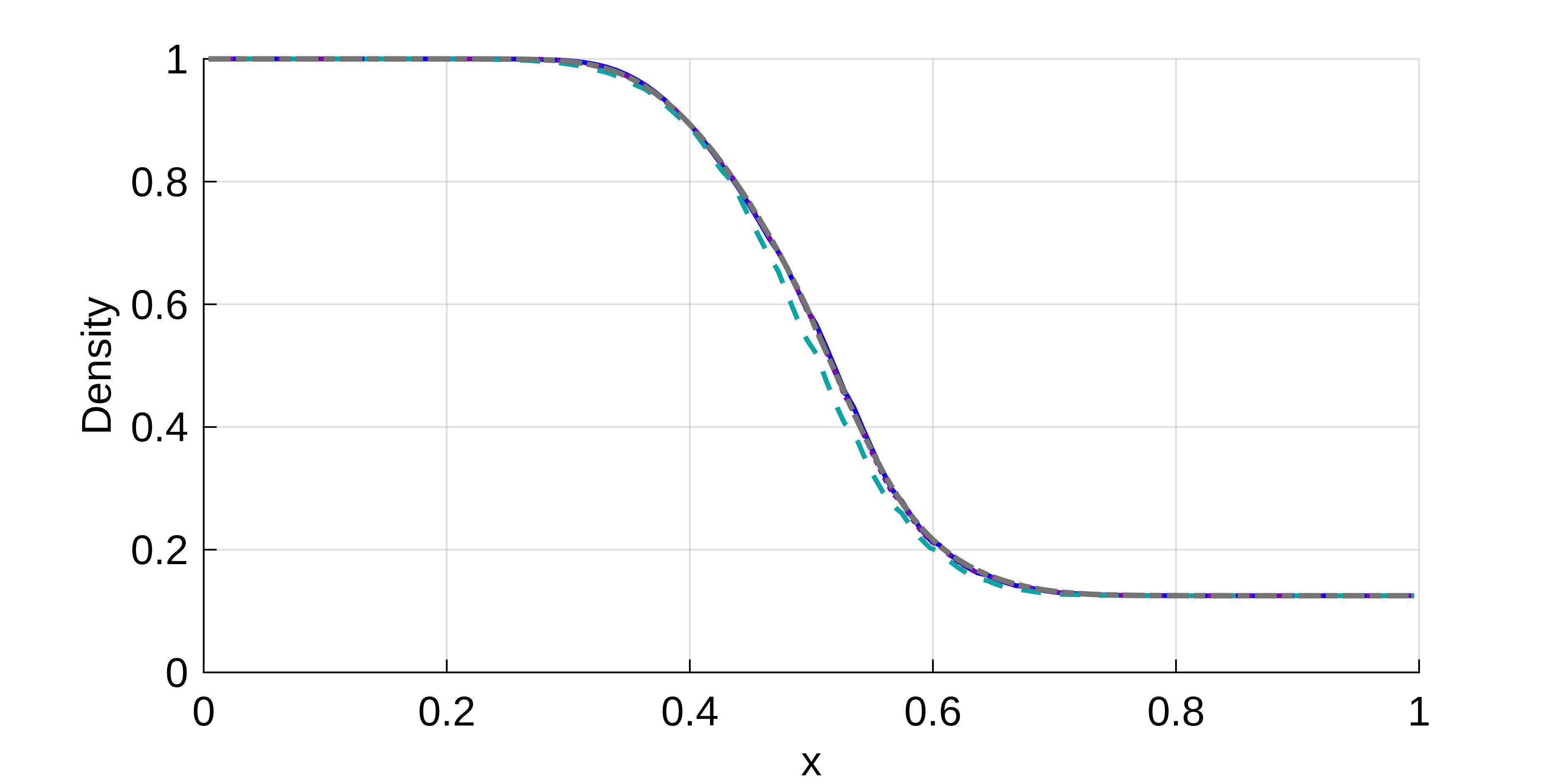}
\subcaption{
\label{fig:shock_trapezoidal_frequency_density_Nx128_Nv128}
}
\end{subfigure}
\begin{subfigure}{0.49\textwidth}
\includegraphics[width=0.99\textwidth]{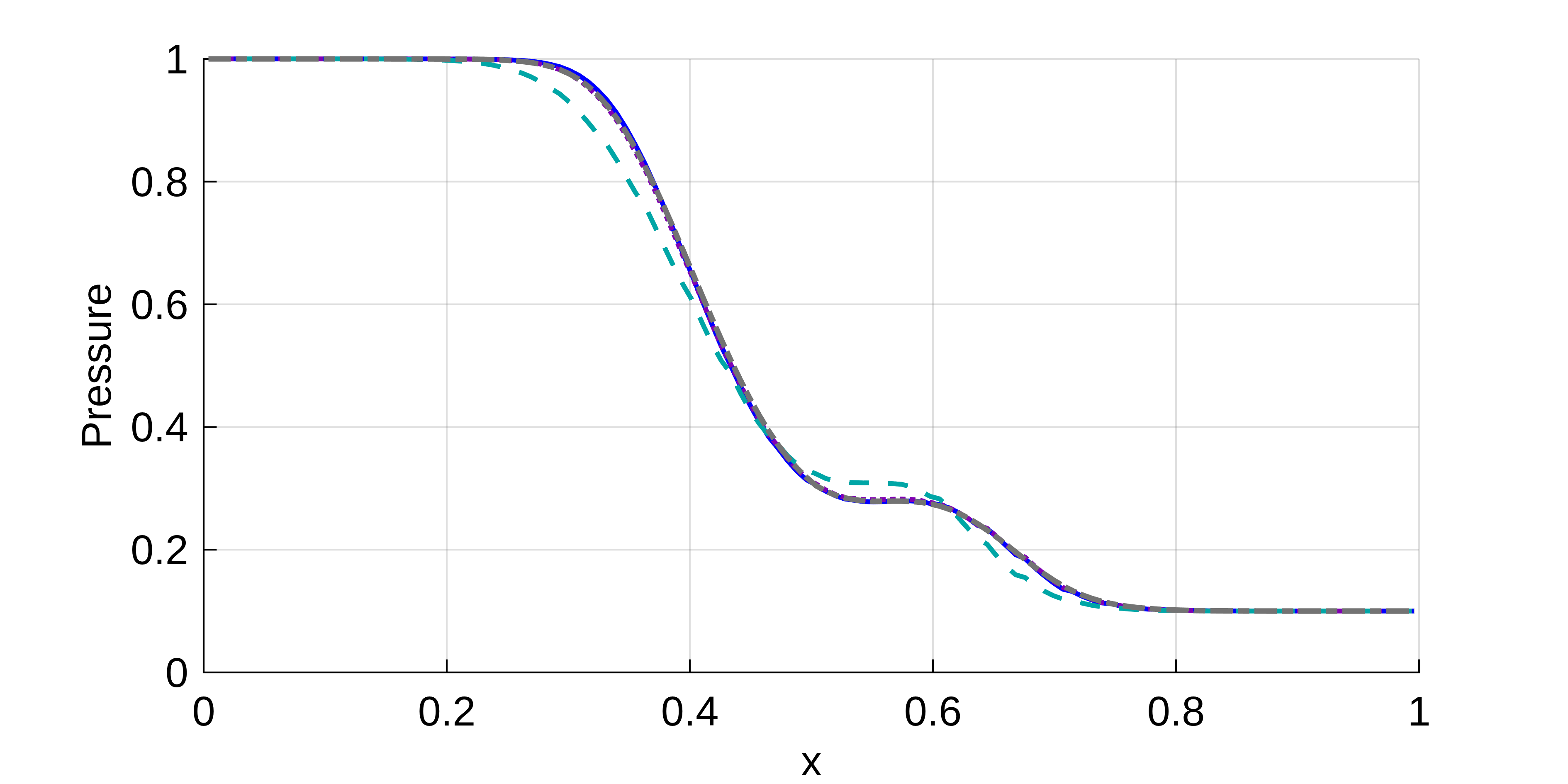}
\subcaption{
\label{fig:shock_trapezoidal_frequency_pressure_Nx128_Nv128}
}
\end{subfigure}
\begin{subfigure}{0.49\textwidth}
\includegraphics[width=0.99\textwidth]{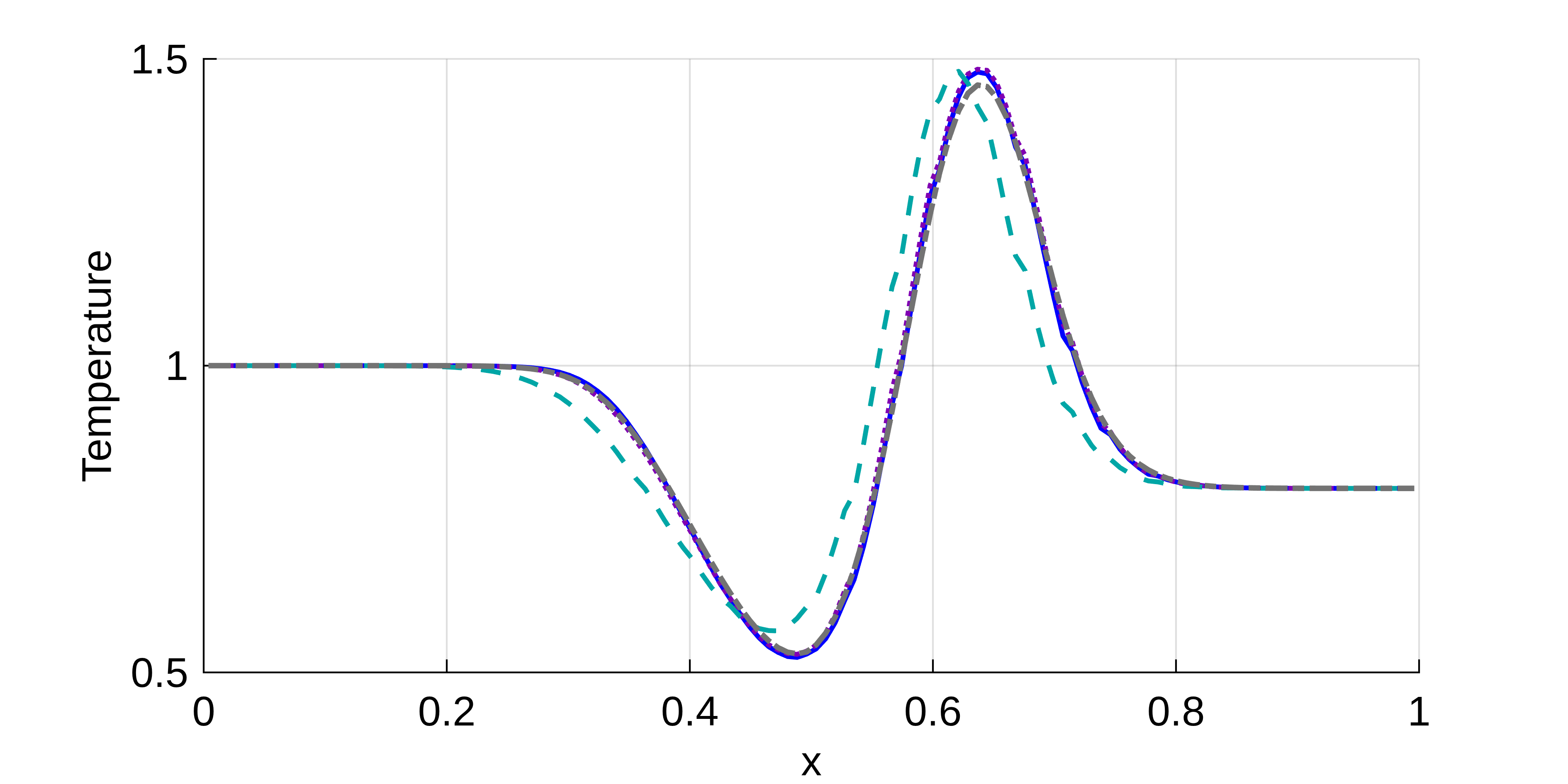}
\subcaption{
\label{fig:shock_trapezoidal_frequency_temperature_Nx128_Nv128}
}
\end{subfigure}
\begin{subfigure}{0.49\textwidth}
\includegraphics[width=0.99\textwidth]{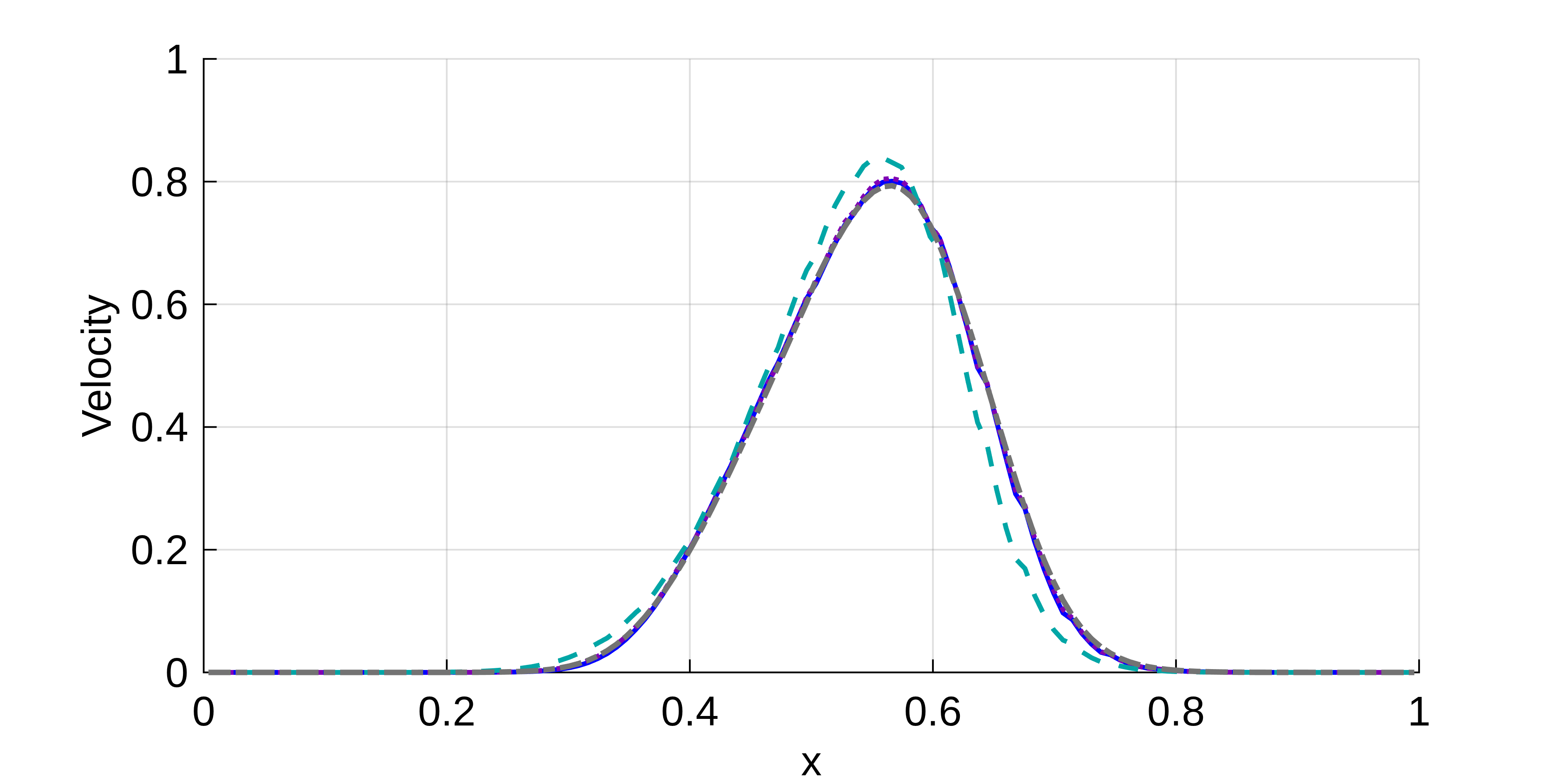}
\subcaption{
\label{fig:shock_trapezoidal_frequency_velocity_Nx128_Nv128}
}
\end{subfigure}
\begin{subfigure}{0.89\textwidth}
\includegraphics[width=0.99\textwidth]{Figures/Shock/shock_legend_time_steps_Nx128_Nv128}
\end{subfigure}
\caption{ \label{fig:shock_trapezoidal_frequency}
Profiles of density (a), pressure (b), temperature (c), and velocity (d) for the Sod shock test case, computed at $t=T_{end}$ using the trapezoidal frequency discretization with different values of the time-step.
}
\end{figure}

For both the right end-point and trapezoidal frequency approximations, see
Figures \ref{fig:shock_right_endpoint} and \ref{fig:shock_trapezoidal_frequency}, we observe that even a single time-step is 
sufficient to obtain a good match to the correct solution. Already with 4 time-steps 
all the curves for the shown moments are visually indistinguishable between
NuFI and DVM, suggesting that here using a time-step that is approximately 40 times larger than that used in DVM still leads to a good match
of the results.

Measuring the errors at $T_{end} = 0.08$, on the one hand, we observe that DVM 
showed a the smallest error for density of about $1.4 \cdot 10^{-3}$ and the 
largest about $9.5 \cdot 10^{-3}$ for velocity. The errors were dominated by 
the spatial discretization error. For NuFI, on the other hand, the errors were
dominated by the time discretization. With $\Delta = 0.08$, i.\,e., after 1
time-step the density error was about $2 \cdot 10^{-2}$ for the trapezoidal 
frequency and $7 \cdot 10^{-3}$ for the right-end point approximation. For 
velocity with the same $\Delta t$ they showed errors of $10^{-1}$ and 
$2\cdot 10^{-2}$ respectively, which is roughly 1 order of magnitude larger 
than the DVM run. To match the errors of the DVM run for velocity a time step 
of $\Delta t = \tfrac{T_{end}}{4} = 0.02$ was sufficient. For density the error
plateaus around $4 \cdot 10^{-3}$ as then it is again dominated by the
velocity discretization error.
Hence the results suggest that a time-step of $\Delta t = \tfrac{T_{end}}{4} 
= 0.02$ is sufficient with NuFI using either the trapezoidal frequency or right 
endpoint approximation to match the DVM result closely. 

The already visually observed tendency that the fully trapezoidal NuFI 
approximation is less accurate is also confirmed quantitatively as the density 
and pressure errors are consistently about 1 order of magnitude larger than for 
the other two approximation approaches. 

\begin{figure}[h!]
\centering
\begin{subfigure}{0.49\textwidth}
\includegraphics[width=0.99\textwidth]{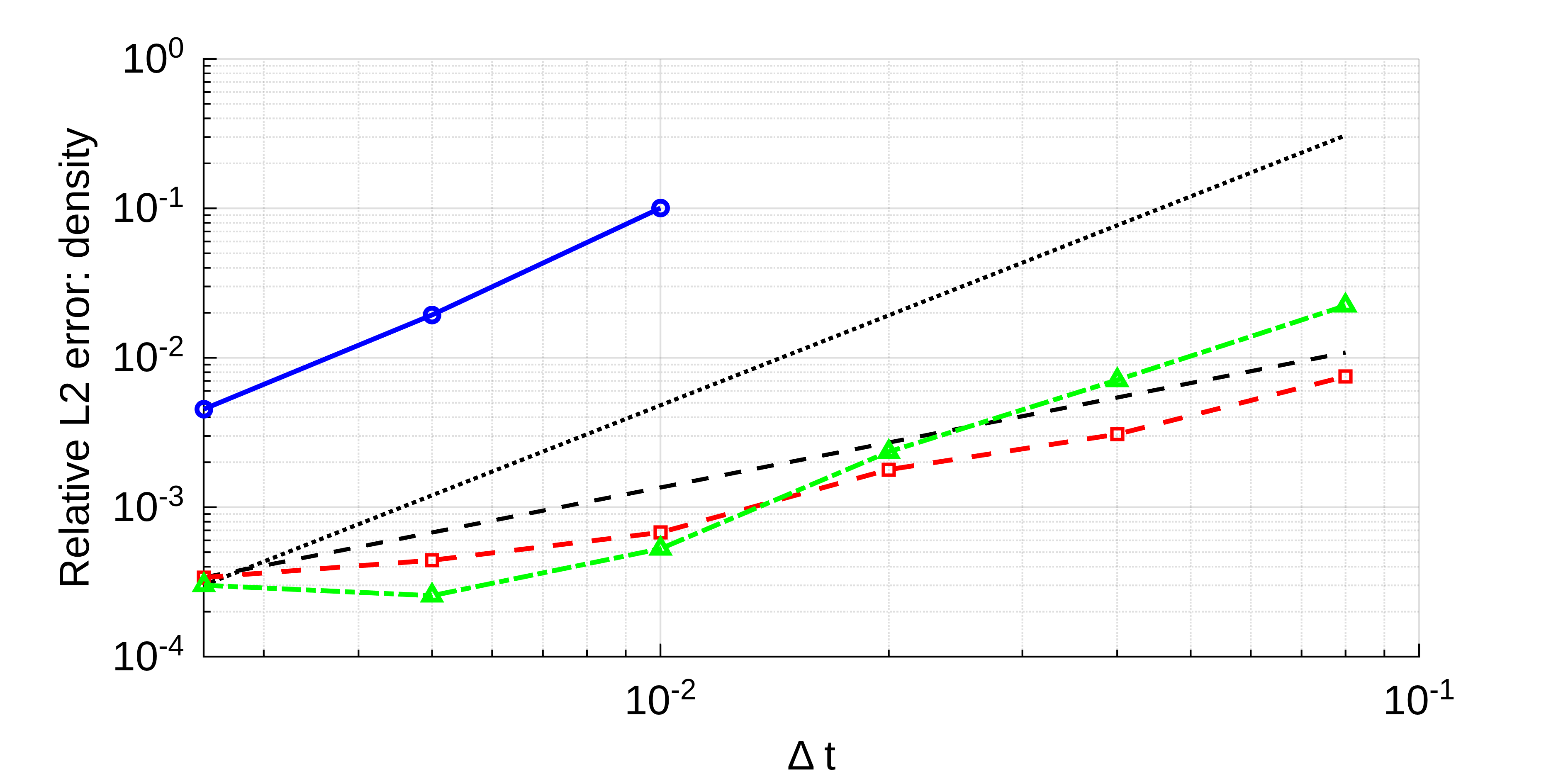}
\subcaption{
\label{fig:shock_convergence_density_Nx128_Nv128}
}
\end{subfigure}
\begin{subfigure}{0.49\textwidth}
\includegraphics[width=0.99\textwidth]{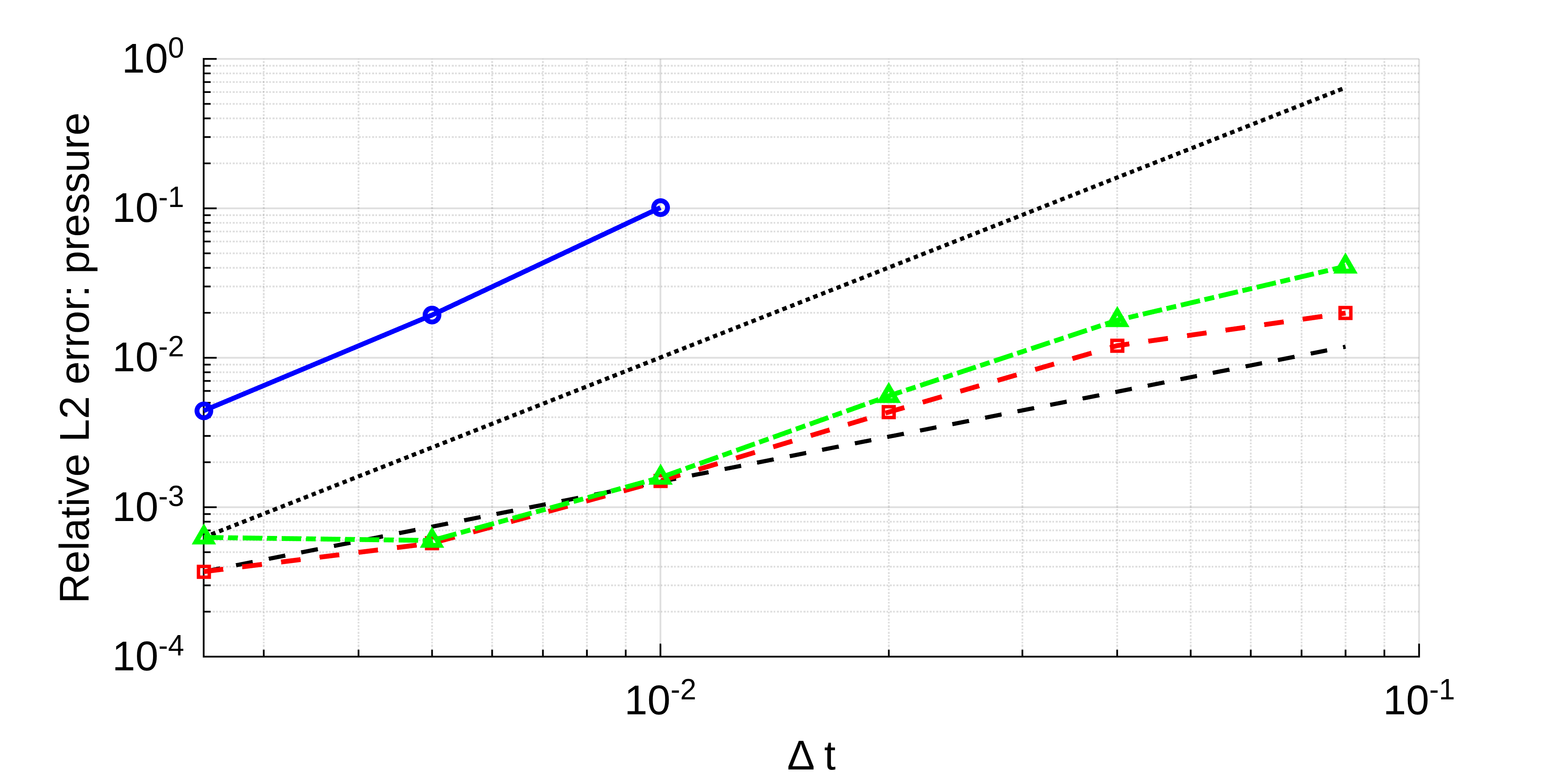}
\subcaption{
\label{fig:shock_convergence_pressure_Nx128_Nv128}
}
\end{subfigure}
\begin{subfigure}{0.49\textwidth}
\includegraphics[width=0.99\textwidth]{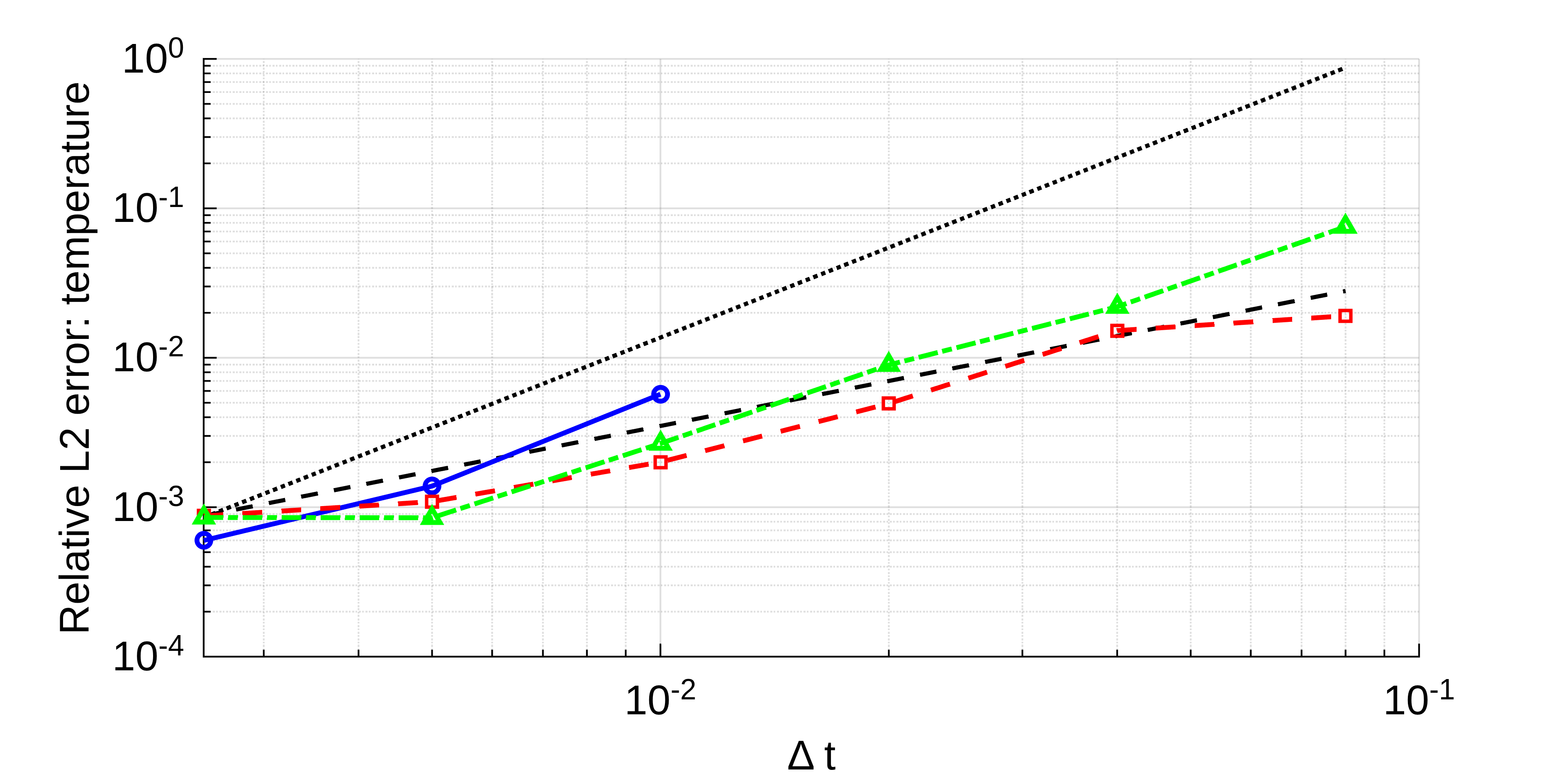}
\subcaption{
\label{fig:shock_convergence_temperature_Nx128_Nv128}
}
\end{subfigure}
\begin{subfigure}{0.49\textwidth}
\includegraphics[width=0.99\textwidth]{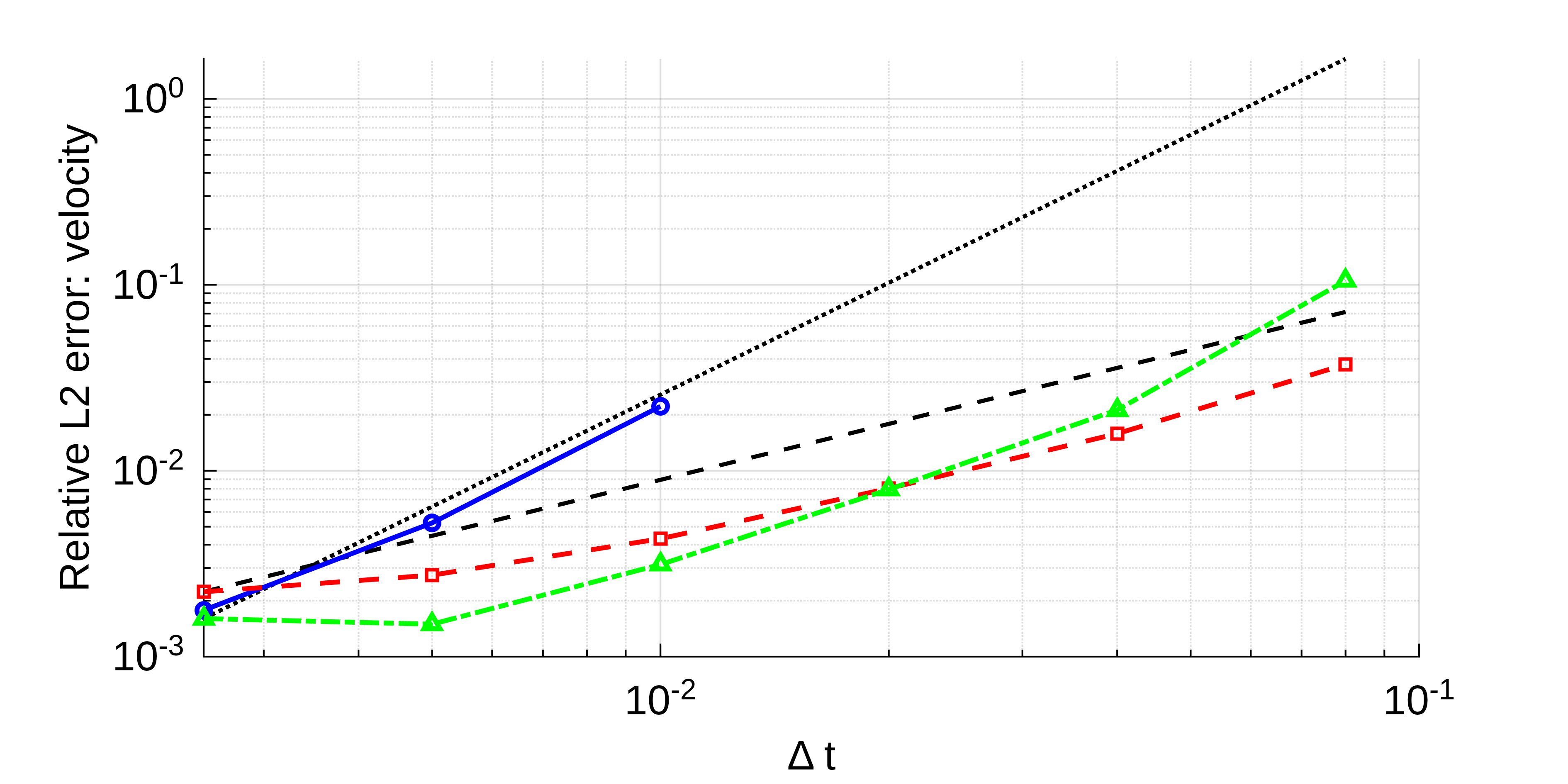}
\subcaption{
\label{fig:shock_convergence_velocity_Nx128_Nv128}
}
\end{subfigure}
\begin{subfigure}{0.99\textwidth}
\includegraphics[width=0.99\textwidth]{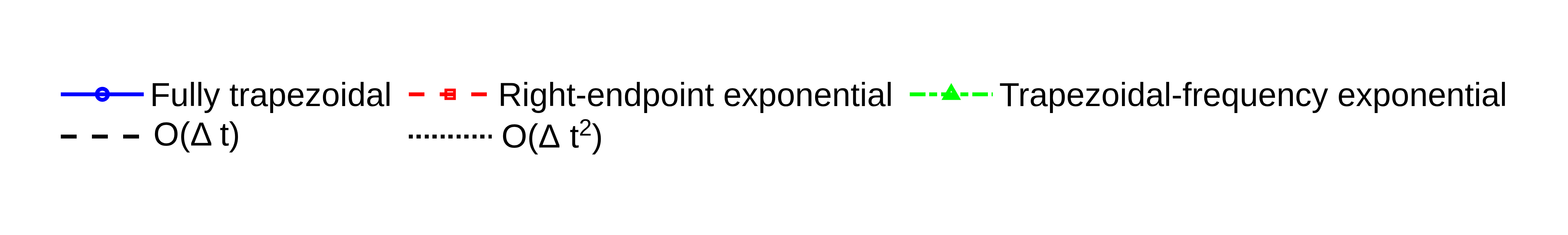}
\end{subfigure}
\caption{\label{fig:shock_nufi_convergence_128x128}
Relative $L_2$ errors of density (a), pressure (b), temperature (c), and velocity (d) for the Sod shock test case computed using different time discretization schemes as a function of the time-step $\Delta t$.
}
\end{figure}

\begin{figure}
\centering
\begin{subfigure}{0.49\textwidth}
\includegraphics[width=0.99\textwidth]{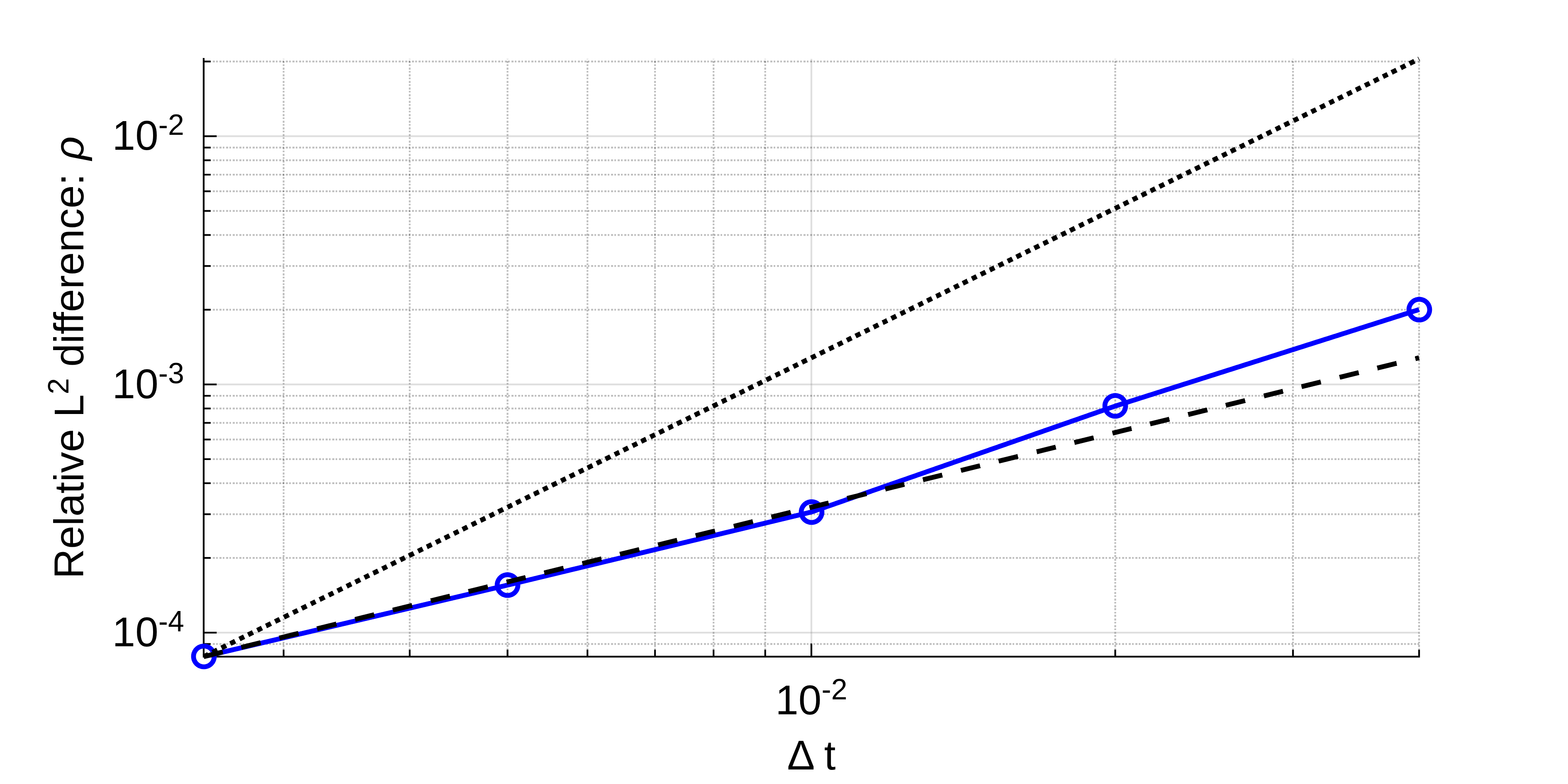}
\subcaption{
\label{fig:right_endpoint_1024}
}
\end{subfigure}
\begin{subfigure}{0.49\textwidth}
\includegraphics[width=0.99\textwidth]{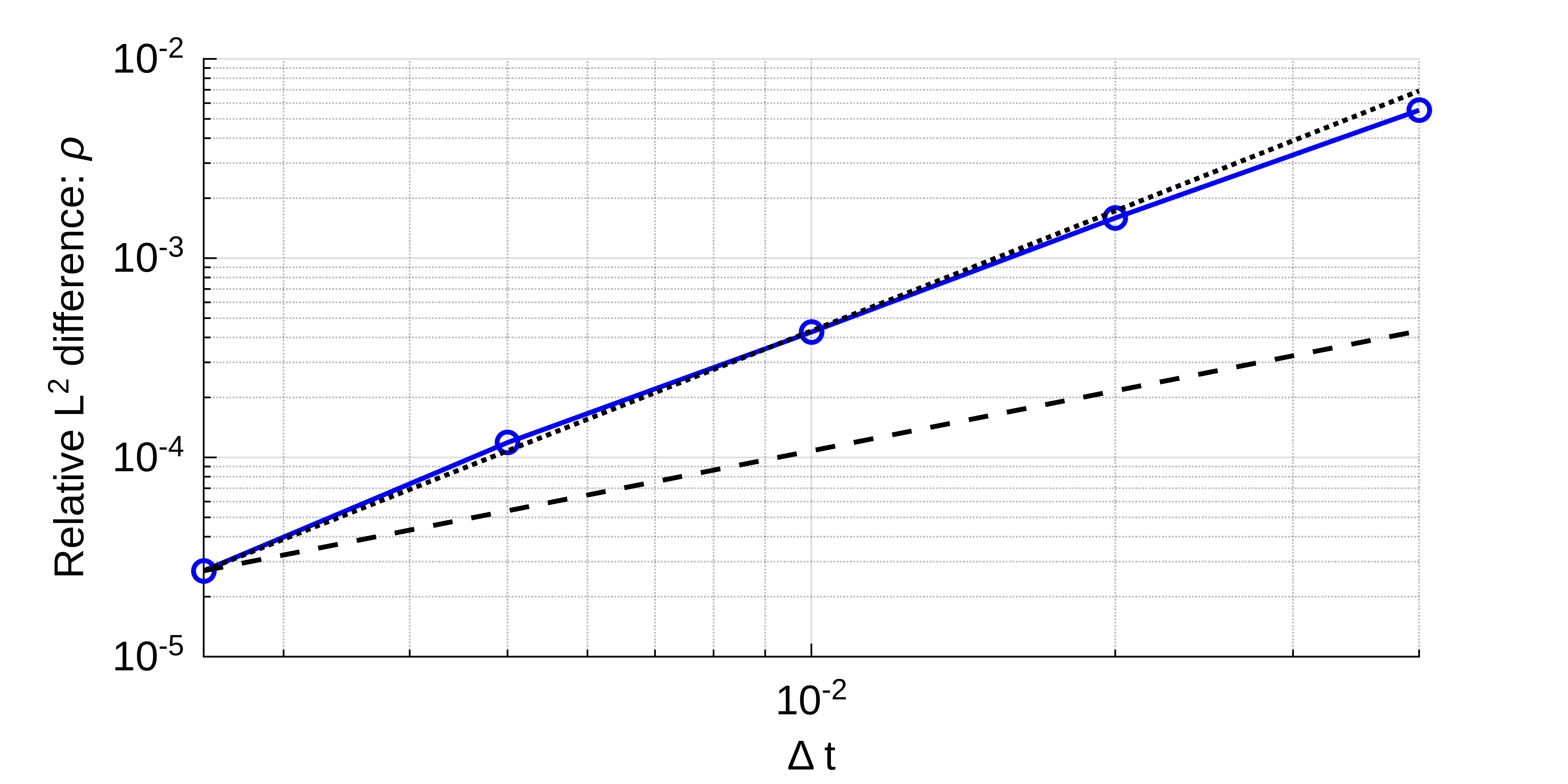}
\subcaption{
\label{fig:right_endpoint_1024}
}
\end{subfigure}
\begin{subfigure}{0.89\textwidth}
\includegraphics[width=0.99\textwidth]{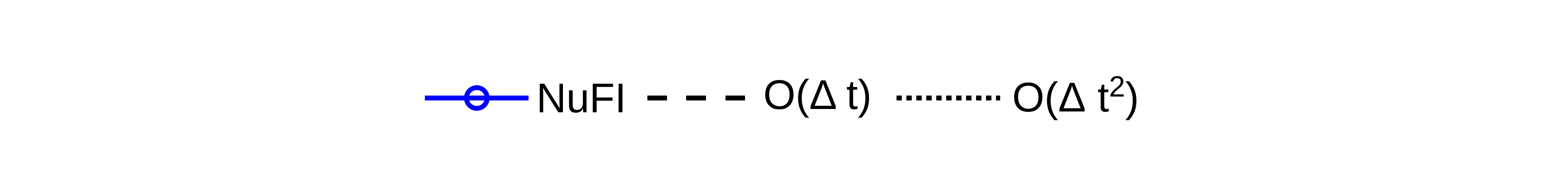}
\subcaption{
\label{fig:legend_shock_1024_convergence}
}
\end{subfigure}
\caption{ \label{fig:shock_1024_convergence}
Relative $L_2$ errors of density with a $128 \times 128$ (a) and a $1024 \times 1024$ (b) phase space resolution for the shock tube problem.
}
\end{figure}

Finally, we want to use this test case to also numerically verify the 
time-convergence rates of our schemes.  In Figure 
\ref{fig:shock_nufi_convergence_128x128} we first look at time-convergence with 
the previous phase-space resolution of $128 \times 128$. For the fully 
trapezoidal rule the expected 2nd order convergence is cleanly observable as is
the case for the 1st order convergence of the right endpoint approximation, 
however, for the trapezoidal frequency approximation the numerically observed 
convergence order does not quite reach 2. Therefore we repeated the
convergence test with a phase-space resolution of $1024 \times 1024$ for both 
the right endpoint and trapezoidal frequency approximation, see Figure
\ref{fig:shock_1024_convergence}(b). Here both expected convergence rates are 
cleanly visible, which in turn indicates that the phase-space resolution 
dominates the error.

\subsection{Couette Flow}

Next we consider a \emph{Couette flow} in a channel of length 1 between two 
parallel plates with a wall temperature $T_w = 1$.~\cite{oblapenko2026} The 
walls are moving in $y$-direction with a velocity of $\pm 1$, which introduces 
further velocity directions compared to the previous test cases hence we run 
this simulation with 3 velocity directions. For the spatial domain it is still 
sufficient to only resolve $x$ because the walls are assumed to be infinitely 
long and therefore the variance along $y$ is negligible. 
The initial condition is 
\begin{equation}
f_0(\vv) = M(\rho_0,0,T_0),
\end{equation}

where $\rho_0 = 1$ and $T_0=0.5$. Further we take $\omega=0.5$ and 
$\mu_{ref} = \tfrac{0.3}{2^{1-\omega}} = \tfrac{0.3}{\sqrt{2}}$. The final time 
is $T_{end}= 8$ and the velocity space is truncated to $\vmax = 6$. The 
phase-space resolution for DVM was chosen as $128 \times 32 \times 
32 \times 32$.

\begin{figure}[h!]
\centering
\begin{subfigure}{0.49\textwidth}
\includegraphics[width=0.99\textwidth]{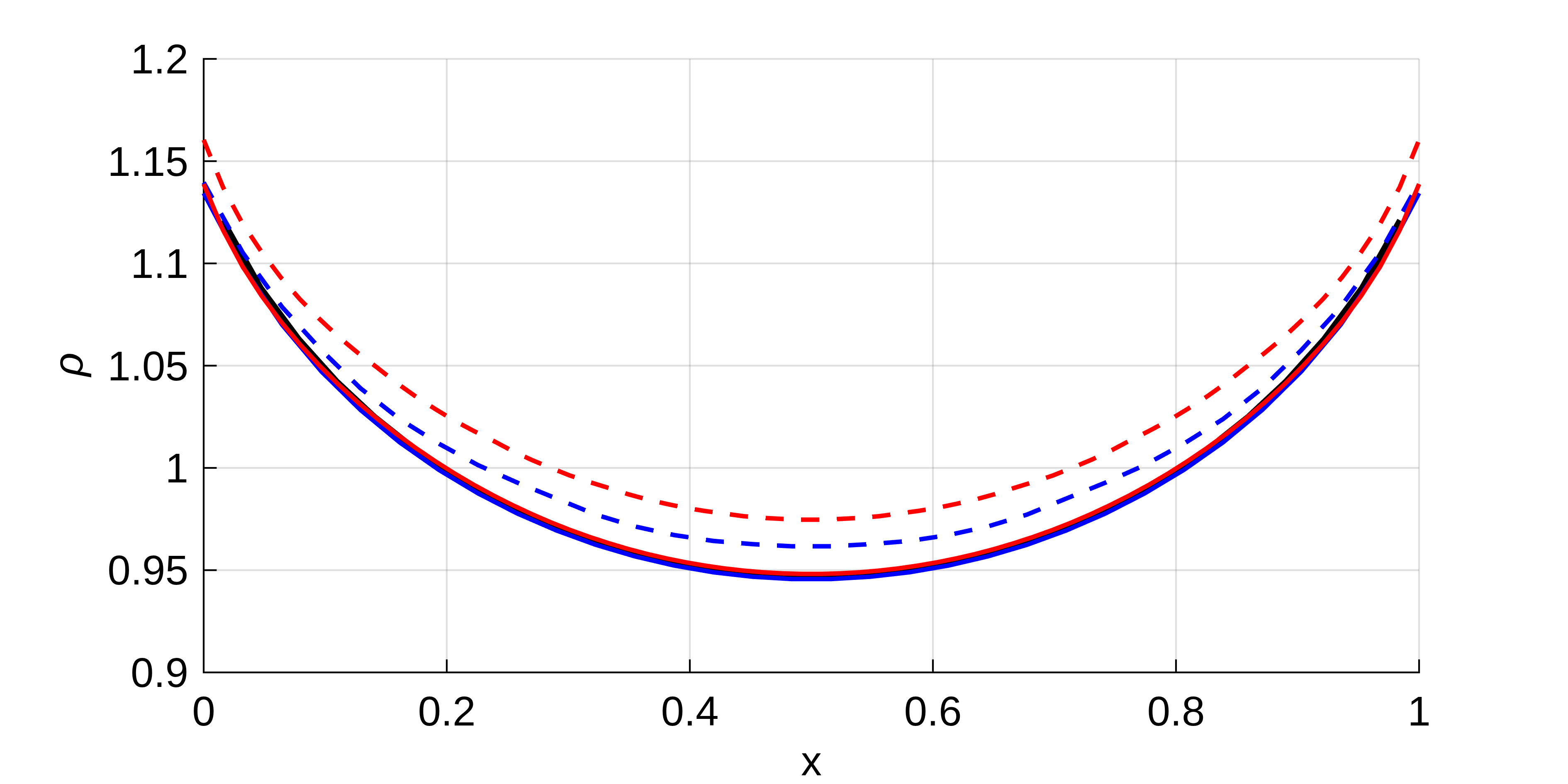}
\subcaption{
\label{fig:couette_density}
}
\end{subfigure}
\begin{subfigure}{0.49\textwidth}
\includegraphics[width=0.99\textwidth]{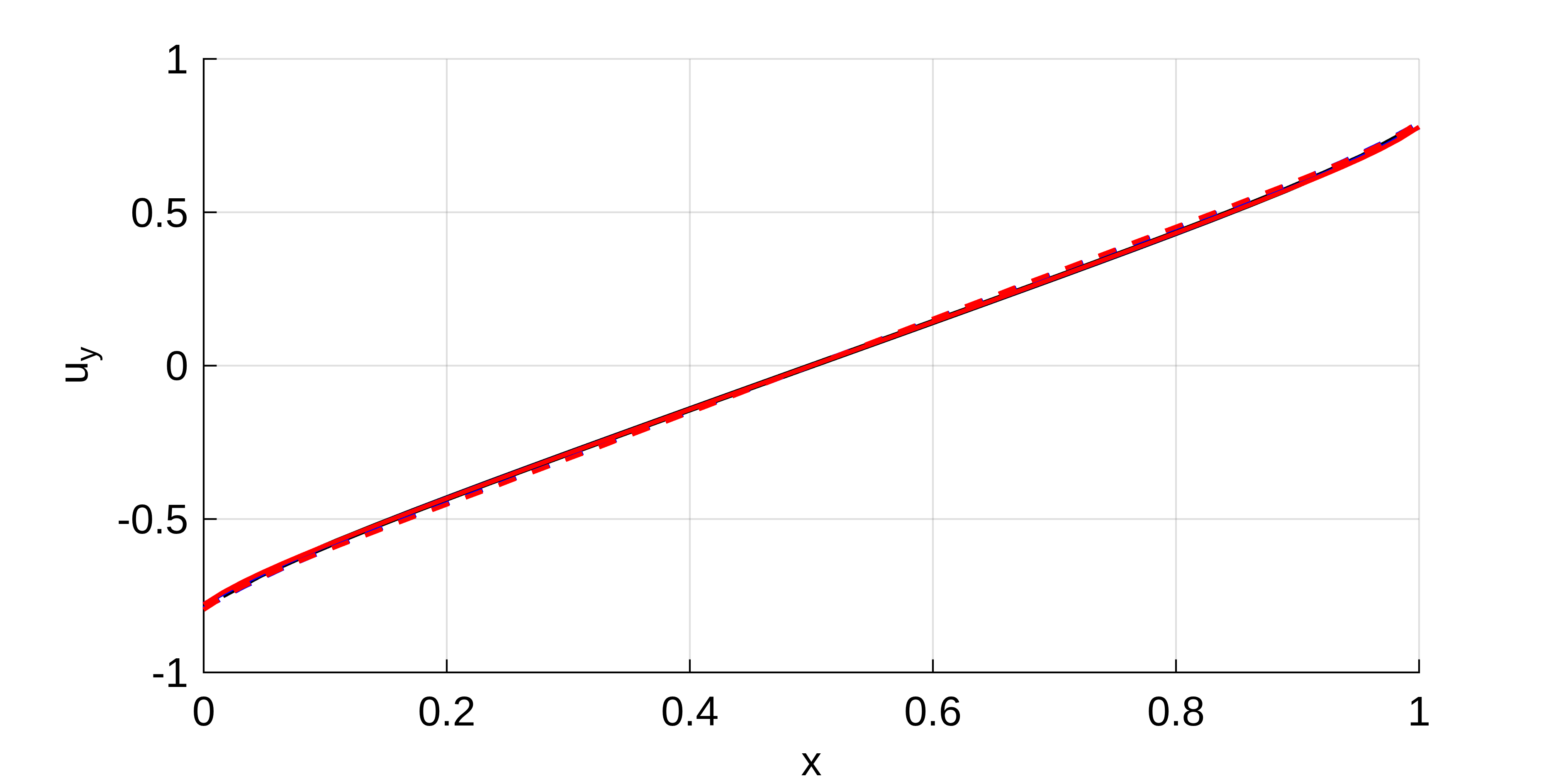}
\subcaption{
\label{fig:couette_velocity}
}
\end{subfigure}
\begin{subfigure}{0.49\textwidth}
\includegraphics[width=0.99\textwidth]{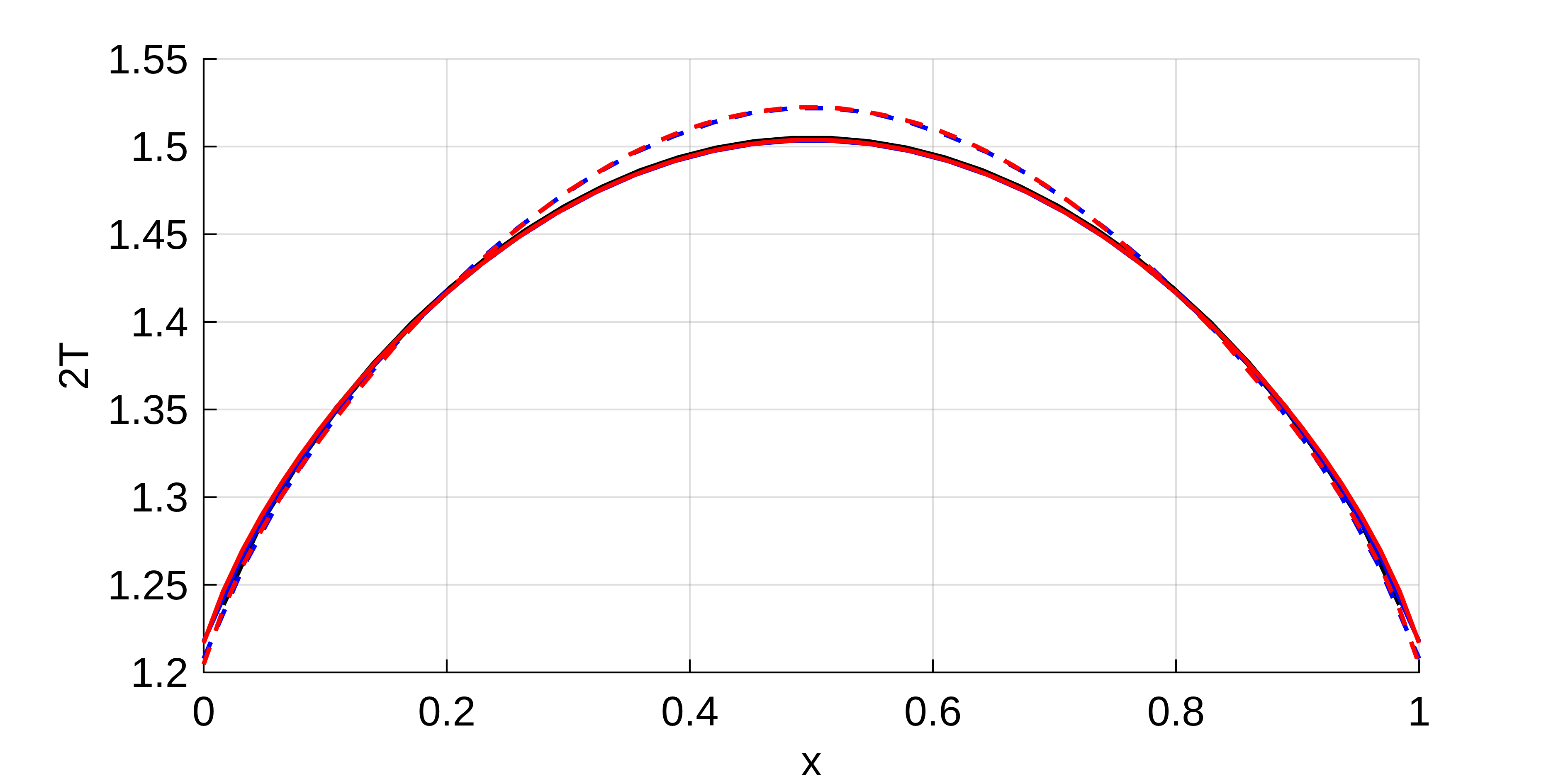}
\subcaption{
\label{fig:couette_temperature}
}
\end{subfigure}
\begin{subfigure}{0.49\textwidth}
\includegraphics[width=0.99\textwidth]{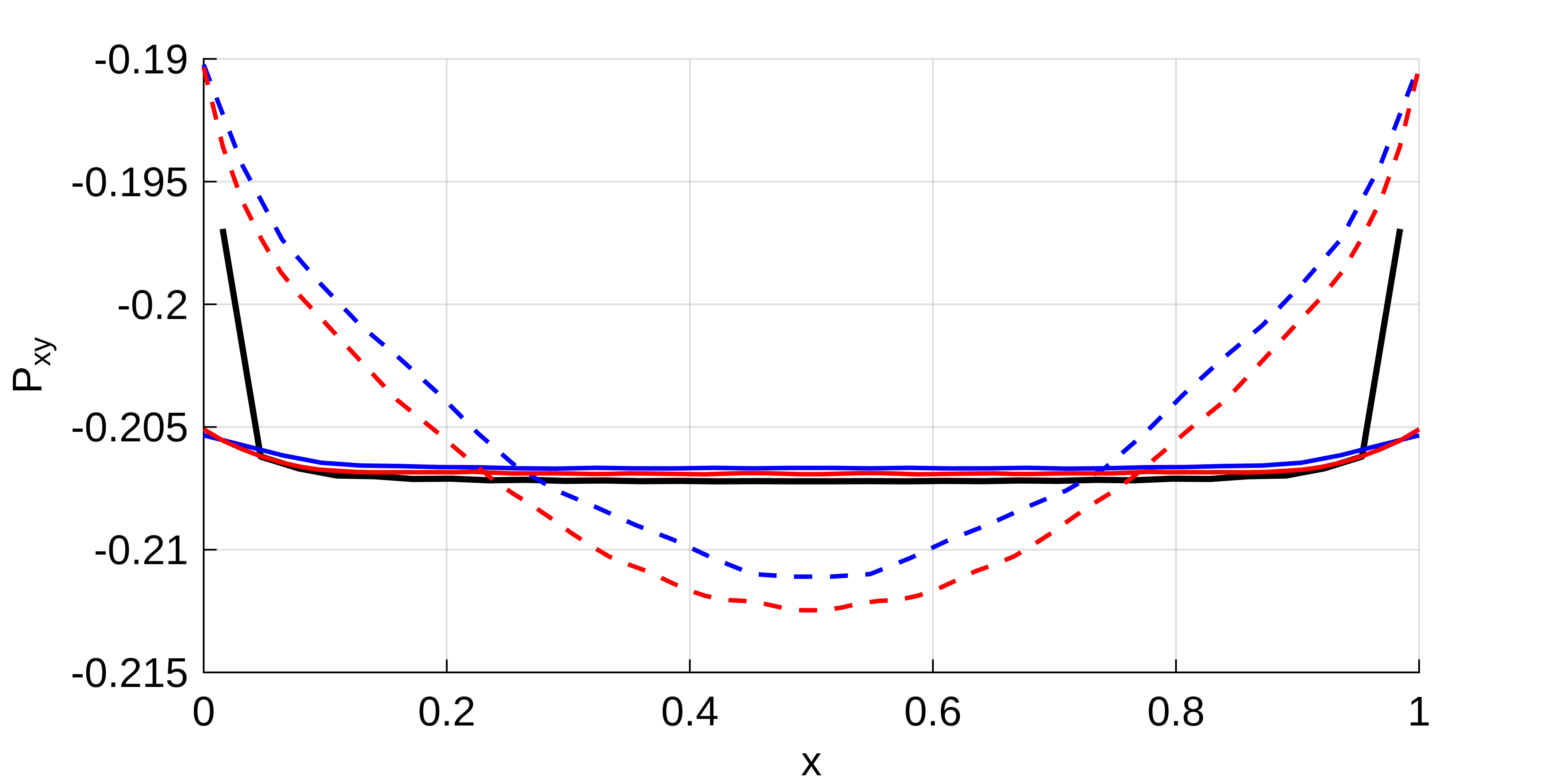}
\subcaption{
\label{fig:couette_shear_stress}
}
\end{subfigure}
\begin{subfigure}{0.99\textwidth}
\includegraphics[width=0.99\textwidth]{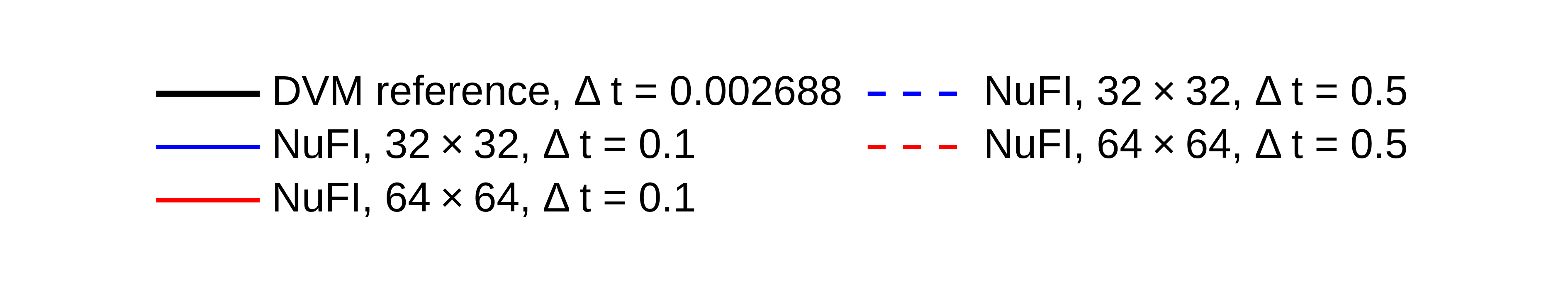}
\end{subfigure}
\caption{ \label{fig:couette}
Steady-state profiles of the density (a), $y$-velocity (b), temperature (c), and shear stress (d), computed using different phase space discretizations and time-steps; the trapezoidal collision frequency discretization was used.
}
\end{figure}

In Figure \ref{fig:couette}, we compare DVM with NuFI using the trapezoidal
frequency approximation. In contrast to the \emph{homogeneous relaxation} and 
\emph{Sod shock tube} cases, here the time step has a larger influence on the
accuracy. With $\Delta t=0.5$ the rough shapes are captured for density, 
velocity and temperature, but for the shear stress one requires a time-step
of $\Delta t = 0.1$. Notably, the phase-space resolution is less important 
in this case. Furthermore, for shear stress both NuFI simulations with 
$\Delta t = 0.1$ are more accurate close to the walls than DVM, which had to 
use a time-step of $\Delta t = 2.7 \times 10^{-3}$ (37 times smaller).

\subsection{Collisional Plasma Instability}

For our final test case, a \emph{filamentation 
instability},~\autocite{wilhelm2026extendingnumericalflowiteration} 
we reintroduce the electro-magnetic fields. The \emph{filamentation 
instability} is a fully electro-magnetic variant of the \emph{beam 
instability}. The initial condition are two beams in the $v_y$ direction, 
i.\,e., perpendicular to the dominant spatial direction:
\begin{equation}
\label{eqn:f0_filamentation}
f_0(x,u,v) = \tfrac{1}{2} \exp\left( -\tfrac{v^2}{2\vth^2}\right) 
\left(  \exp\left( -\tfrac{(u-v_b)^2}{2\vth^2}\right)
+ \exp\left( -\tfrac{(u+v_b)^2}{2\vth^2}\right) \right),
\end{equation}

where the thermal velocity is uniformly set to $\vth = 0.1$ and the beam
velocity to $v_b = 0.4$. The instability is triggered through an initial  
magnetic field
\begin{equation}
\BB_0(x) = \begin{pmatrix}
0 \\ 0 \\ \beta \cos(k x)
\end{pmatrix},
\end{equation}
with perturbation strength $\beta = 10^{-3}$ and mode $k = 2$. The spatial 
domain is $[0,\tfrac{2\pi}{k}]$ and the velocity domain is truncated to 
$[-1,1] \times [-1.2,1.2]$. 

\begin{figure}[h!]
\centering
\begin{subfigure}{0.495\textwidth}
\includegraphics[width=0.99\textwidth]{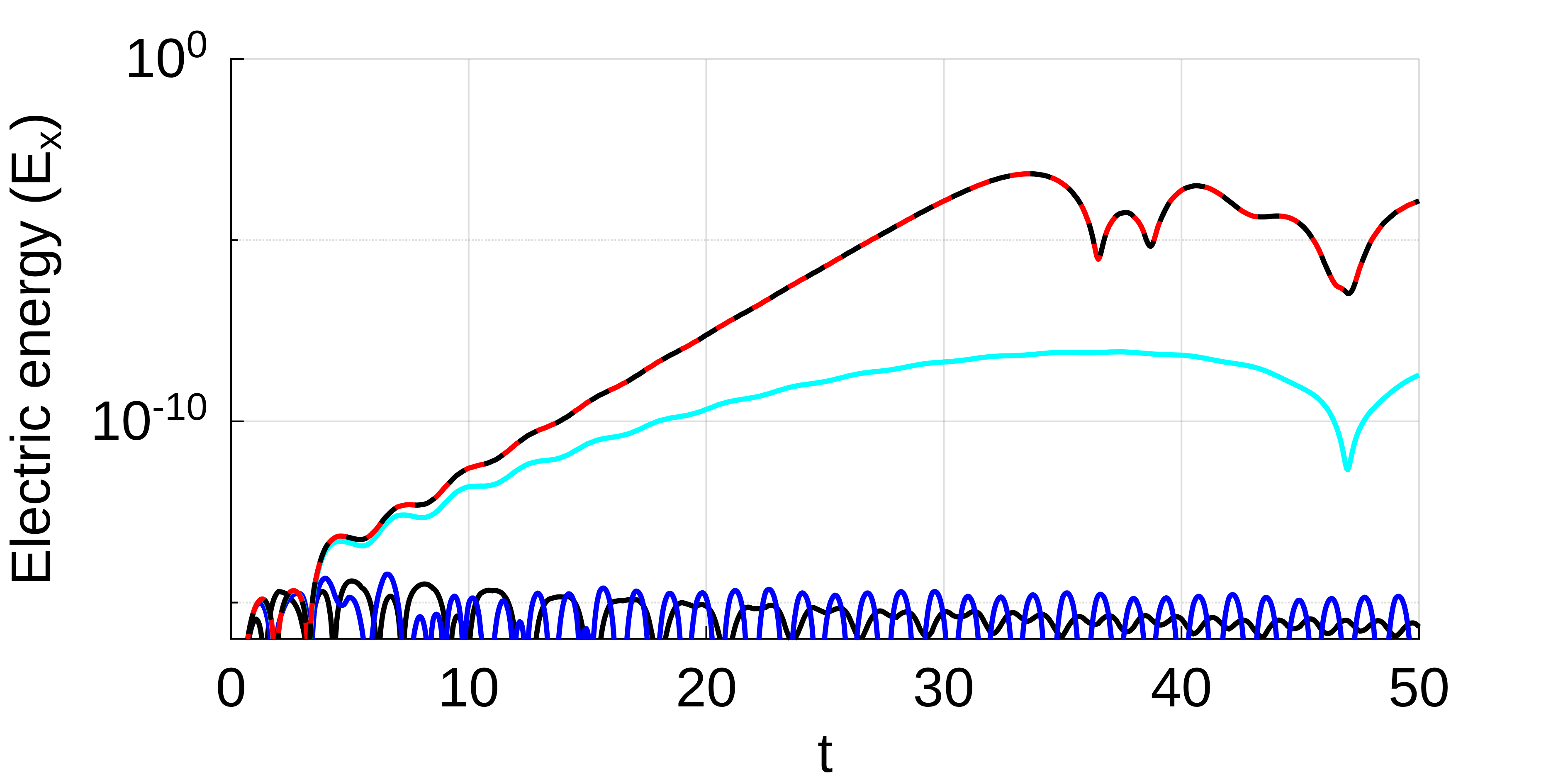}
\subcaption{
\label{fig:filamentation_Ex_energy}
}
\end{subfigure}
\begin{subfigure}{0.495\textwidth}
\includegraphics[width=0.99\textwidth]{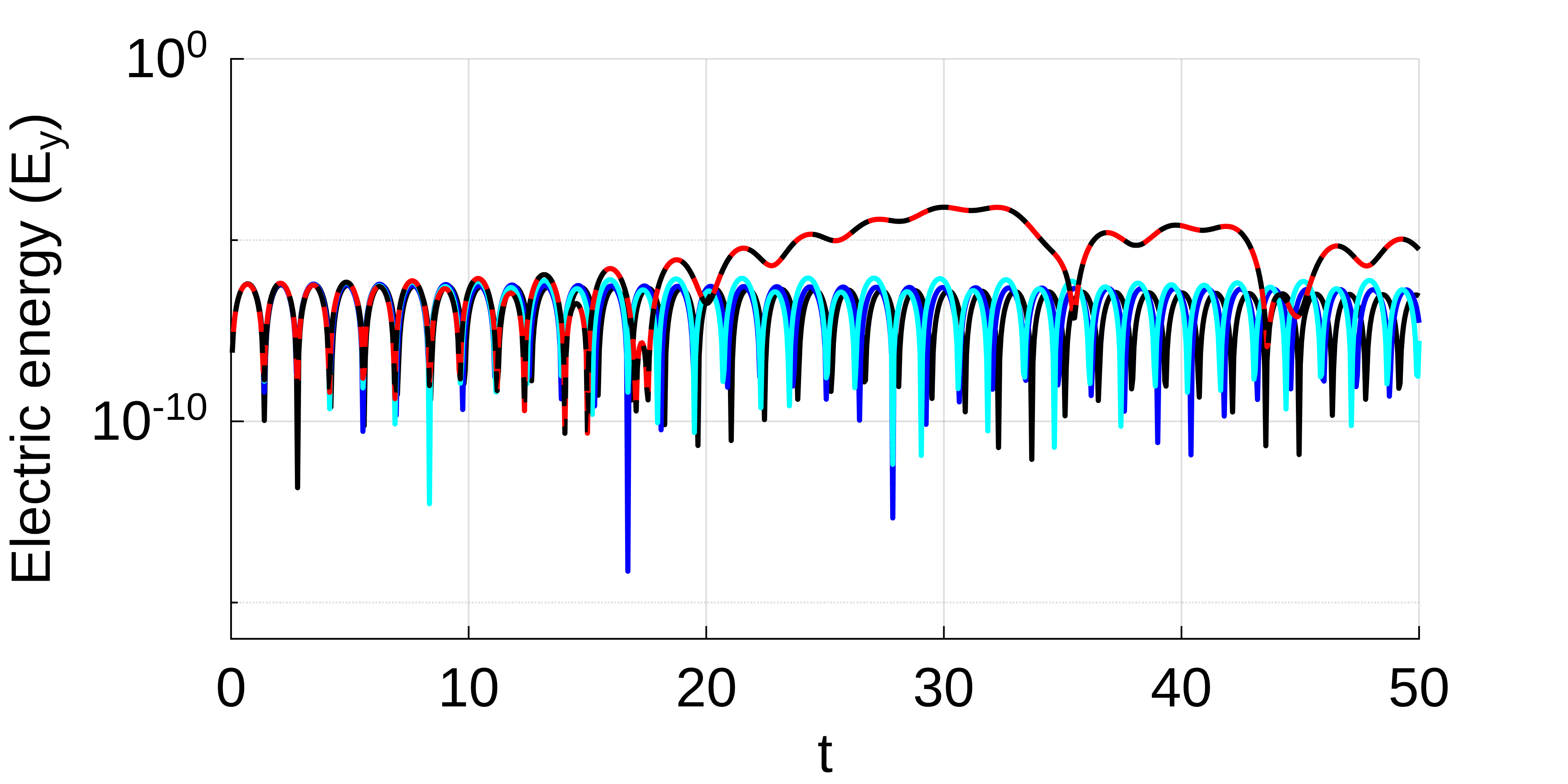}
\subcaption{
\label{fig:filamentation_Ey_energy}
}
\end{subfigure}
\begin{subfigure}{0.495\textwidth}
\includegraphics[width=0.99\textwidth]{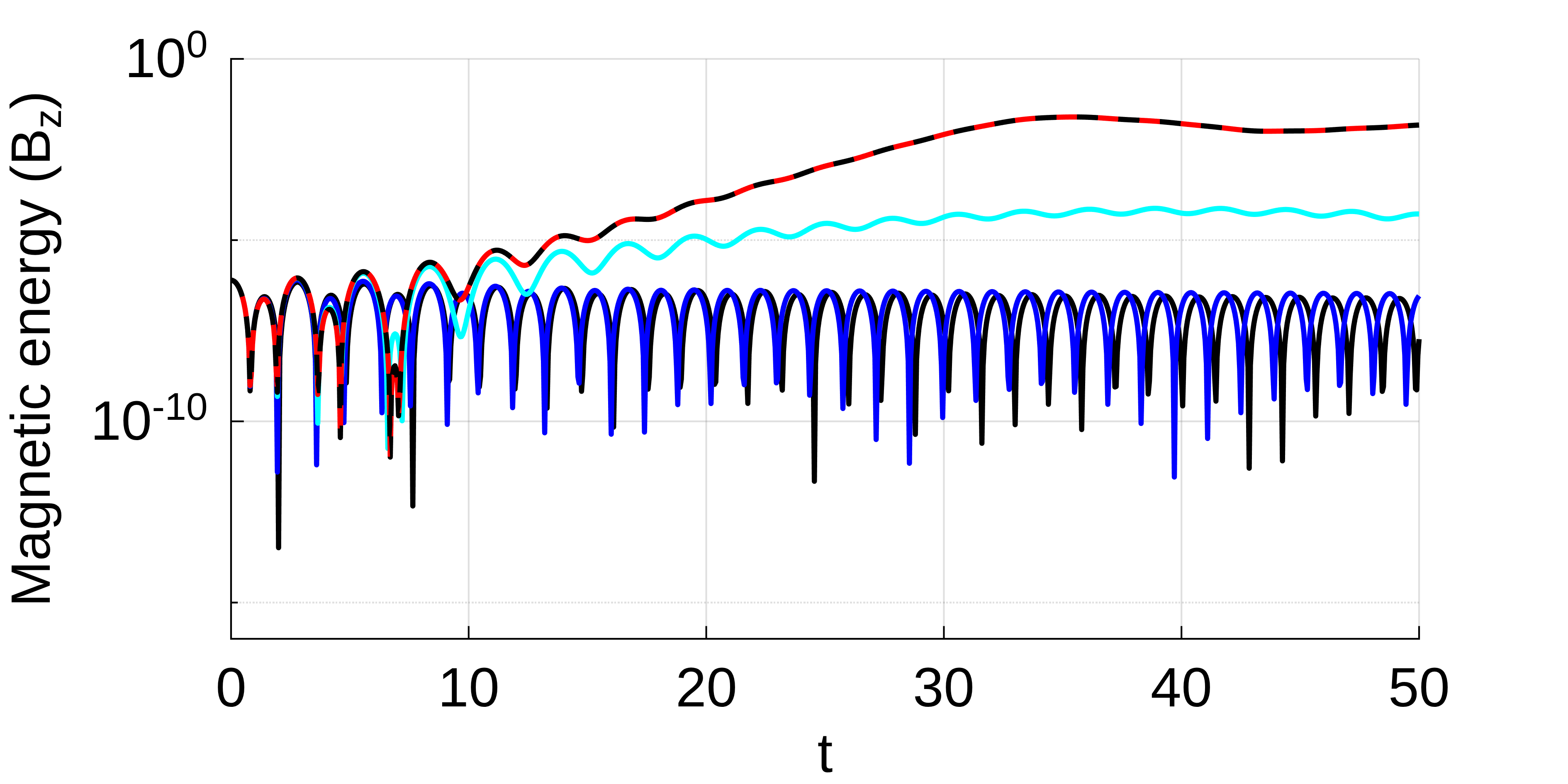}
\subcaption{
\label{fig:filamentation_Bz_energy}
}
\end{subfigure}
\begin{subfigure}{0.995\textwidth}
\includegraphics[width=0.99\textwidth]{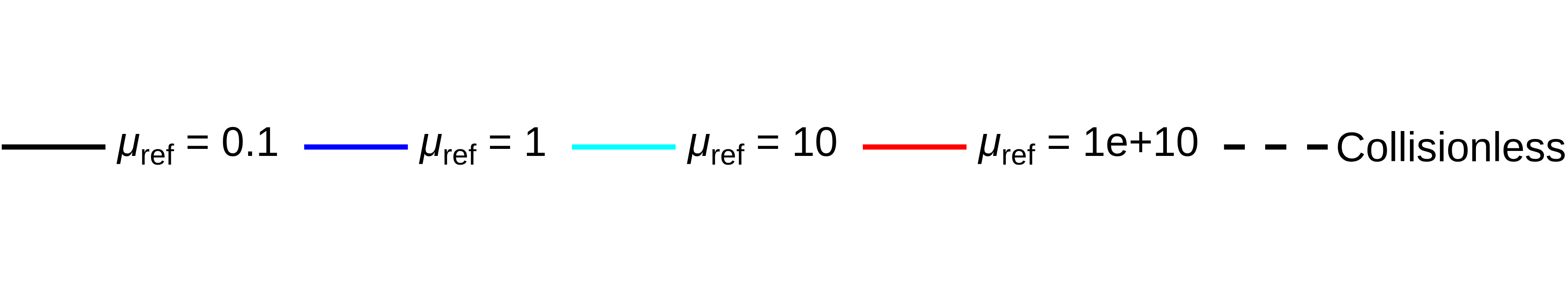}
\end{subfigure}
\caption{ \label{fig:filamentation}
Evolution of the isolated, active components of the electro-magnetic field for 
the \emph{filamentation instability}. The collision frequency is varied to 
show-case the effect of collisions on the present plasma instability.
}
\end{figure}

The simulation is performed with NuFI using 2nd order Strang splitting for the 
electro-magnetic field evolution and the trapezoidal frequency approximation 
for the collisional part. In phase-space we choose a resolution of $16 \times 
32 \times 32$ and a time-step of $\Delta t = 0.05$. Note that the relatively 
small time step is due to the Maxwell's equations reintroducing a CFL 
condition. In Figure \ref{fig:filamentation}, we vary the strength of the 
collisional operator through $\muref$. For the largest value 
$\muref = 10^{10}$, i.\,e., the weakest collisional case, the energy 
evolution is indistinguishable from collisionless dynamics. If we increase the
collisional strength to $\muref=10$ the filamentation instability still 
develops but is strongly damped. The growth is no longer linear and the 
saturation level of all electro-magnetic component energies is several orders 
of magnitude smaller. In particular, the $y$ component of the electric energy 
remains on a almost constant level. 
In the strongly collisional regimes with $\muref=1$ and $\muref=0.1$ the 
development of the kinetic instability is entirely suppressed so that we only
observe and exchange between the $B_z$ and $E_x$ components.
This confirms that both the collisionless and strongly collisional limits 
are captured satisfactory by NuFI.

\section{Discussion and Outlook}

We developed and verified a scheme for incorporating the BGK collision operator 
into the Numerical Flow Iteration method. We proposed three time discretization 
schemes and determined the acceptable time-steps for them.
We show that the exponential-trapezoidal scheme  
performs favorably in terms of error compared to the other two schemes.
Comparisons to DVM show good agreement and second-order convergence in time if 
the phase space discretization error is not dominant. In particular, all present 
schemes allow for significantly larger time-steps than for the DVM scheme. When 
employing the characteristic linearization of the Maxwellian in time, NuFI does 
not require collision-frequency dependent time-steps which in turn allows for 
good approximation even when severely underresolving the collisional time-scales.
In practice, this means that \emph{our approach entirely avoids any time step 
restriction related to the presence of collisions}, allowing for including 
collisional physics in kinetic gas and plasma modeling without influencing the 
choice of numerical parameters.

The present work presented proofs for the well-posedness of the scheme in 
arbitrary dimensions, while the implementations were merely proof-of-concept in 
lower dimensional settings. Hence in future work the authors plan to extend the 
schemes, in particular, the NuFI BGK approximations presented in sections 
\ref{sec:right_endpoint_collision_frequency} and \ref{sec:trapezoidal_frequency}, 
to higher dimensional settings.
Furthermore, future work will focus on extensions of the BGK operator, such as 
the ES-BGK model and multi-species BGK models as well as plasma-specific 
BGK-models. Additionally, the authors plan to investigate whether the underlying
concepts can be also translated to more advanced collisional operators such as 
Fokker--Planck.

\section*{Acknowledgments}

R.P.W. acknowledges financial support from the Research Foundation -- Flanders 
(FWO) under grant no.~12APU27N.
G.O. acknowledges financial support from the German Research Foundation (DFG) under grant no. 578802155.
F.B.\ acknowledges support from the FED-tWIN programme (profile Prf-2020-004, project ``ENERGY'') issued by BELSPO, and from the FWO Junior Research Project G020224N granted by the Research Foundation -- Flanders (FWO).

\section*{Declaration of generative AI use}

During the preparation of this work, the author(s) used ChatGPT 6.2 and Claude Opus 5.6 in order to 
assist in the development of the code (prototyping and debugging) and to verify 
as well as perform some calculations during the process of finding the 
estimates in section \ref{sec:nufi_bgk_force_free}. After using this tool, the 
authors independently reviewed and verified the correctness of both theory and 
implementation. The authors take(s) full responsibility for the content of the 
published article.

\printbibliography

\end{document}